\documentclass[11pt]{article}
\usepackage{fullpage}
\usepackage[T1]{fontenc}
\usepackage{lmodern,amsmath,amssymb,mathtools,amsthm}
\usepackage{booktabs,tabularx}
\usepackage{multicol}
\usepackage[hidelinks,linktoc=all]{hyperref}
\newtheorem{theorem}{Theorem}[section]
\newtheorem{proposition}[theorem]{Proposition}
\newtheorem{lemma}[theorem]{Lemma}
\newtheorem{corollary}[theorem]{Corollary}
\theoremstyle{definition}
\newtheorem{example}[theorem]{Example}

\newtheorem{maintheorem}{Theorem}

\theoremstyle{definition}
\newtheorem{definition}[theorem]{Definition}

\theoremstyle{remark}

\numberwithin{equation}{section}
\newcounter{furtherremark}
\newcommand{\furtherheading}[2]{%
  \noindent\refstepcounter{furtherremark}\label{#1}%
  \textbf{(\thefurtherremark) #2}}
\DeclareMathOperator{\ord}{ord}
\DeclareMathOperator{\rank}{rank}
\DeclareMathOperator{\Tr}{Tr}
\DeclareMathOperator{\tr}{tr}
\DeclareMathOperator{\diag}{diag}
\DeclareMathOperator{\Symb}{Symb}
\newcommand{\Z}{\mathbb Z}
\newcommand{\Q}{\mathbb Q}
\newcommand{\F}{\mathbb F}

\newcommand{\vv}{v_p}
\newcommand{\HH}{\mathcal H}
\newcommand{\BB}{\mathcal B}
\newcommand{\UU}{\mathcal U}
\newcommand{\NN}{\mathcal N}

\newcommand{\eps}{\varepsilon}
\newcommand{\la}{\lambda}
\newcommand{\ka}{\kappa}
\newcommand{\Leg}[2]{\left(\frac{#1}{#2}\right)}
\DeclareMathOperator{\im}{im}

\newcommand{\kk}{\mathbb F}
\newcommand{\A}{\mathsf A}
\newcommand{\Lc}{\mathcal L}
\newcommand{\Cc}{\mathcal C}

\newcommand{\Xa}{\mathcal X}
\newcommand{\Sc}{\mathcal S}
\newcommand{\aaC}{\mathfrak a}

\newcommand{\one}{\mathbf 1}
\newcommand{\dd}{\mathrm d}
\title{Divisibility of Fourier coefficients and the $U_p$-operator on weakly holomorphic modular forms}
\author{Wei Wang}
\date{}

\makeatletter
\renewcommand{\@maketitle}{%
  \begin{center}
    {\LARGE \@title\par}
    \vspace{.9em}
    {\large \@author\par}
  \end{center}}

\renewcommand{\tableofcontents}{%
  \begingroup
  \setlength{\columnsep}{1.8em}%
  \setlength{\multicolsep}{6pt}%
  \renewcommand{\l@section}[2]{%
    \addpenalty{-\@highpenalty}\addvspace{4pt}%
    {\bfseries\def\@dotsep{1000}\@dottedtocline{1}{0pt}{1.6em}{##1}{##2}}}%
  \renewcommand{\l@subsection}{\@dottedtocline{2}{.9em}{2.4em}}%
  {\centering\normalsize\bfseries\contentsname\par}%
  \begin{multicols}{2}
    \raggedcolumns\footnotesize
    \@starttoc{toc}%
    \par\addvspace{.9\baselineskip}%
    \noindent\textbf{\hyperref[table_notation]{Index of notation}}\par
    \@dottedtocline{2}{.9em}{0pt}%
      {\hyperref[table_notation]{Coefficients, traces and slopes}}{\pageref{table_notation}}%
    \@dottedtocline{2}{.9em}{0pt}%
      {\hyperref[table_notation-cont]{Lattices and Hecke operators}}{\pageref{table_notation-cont}}%
  \end{multicols}
  \endgroup}
\makeatother

\newif\ifearlynotation
\earlynotationfalse

\newcommand{\noteentry}[3]{\hyperref[#3]{$#1$} & #2 & \pageref{#3}\\}
\newcommand{\notegroup}[1]{%
  \addlinespace[.72em]\multicolumn{3}{@{}l}{\textbf{#1}}\\[.15em]}
\newenvironment{notationpage}{%
  \small\setlength{\tabcolsep}{4pt}%
  \tabularx{\linewidth}{@{}>{\raggedright\arraybackslash}p{.187\linewidth}>{\raggedright\arraybackslash}Xr@{}}
  \toprule
  \textit{Symbol} & \textit{Meaning} & \textit{Page}\\
  \midrule
}{\bottomrule\endtabularx}

\newcommand{\printnotation}{%
\clearpage
\pdfbookmark[1]{Index of notation}{notation-index}
\section*{Index of notation}\label{table_notation}
\begin{notationpage}
\notegroup{Fourier expansions and coefficients}
\noteentry{N,\ a,\ M}{Level $N=p^aM$ of $F$, with $p\nmid M$}{section_notation}
\noteentry{K,\ R,\ \kk}{Coefficient field, ring of integers and residue field $\kk=R/pR$}{section_notation}
\noteentry{\vv,\ \vv(f)}{Valuation with $\vv(p)=1$ and its infimum over the coefficients of $f$}{section_notation}
\noteentry{g,\ k,\ \nu}{Eta-quotient $g$ of weight $k$ and multiplier $\nu$ of $1/g$ on $\Gamma_0(M)$}{section_notation}
\noteentry{F,\ w}{Form of weight $w$ and multiplier $\nu\chi$ at level $N$}{section_notation}
\noteentry{\chi,\ \epsilon}{Character at $p$, trivial for $\epsilon=0$ and quadratic modulo $p$ for $\epsilon=1$}{section_notation}
\noteentry{h_{\aaC},\ q_{\aaC}}{Cusp width and local parameter $q_{\aaC}=e^{2\pi i\tau/h_{\aaC}}$}{section_notation}
\noteentry{F_{\aaC},\ a_{\aaC}(n)}{Expansion $\sum_n a_{\aaC}(n)q_{\aaC}^{n/24}$ at $\aaC$, with $a_\infty(n)=a(n)$}{section_notation}
\noteentry{\ord_{\aaC}F,\ \rho_{\aaC}}{Order of $F$ at $\aaC$ and $\rho_{\aaC}=\ord_{\aaC}g$}{proposition_cusp-orders}
\noteentry{U_\ell,\ U}{Operator $U_\ell F=\sum_n a(\ell n)q^{n/24}$, with $U=U_p$}{section_intro}
\noteentry{V_p}{Substitution $f(q)\mapsto f(q^p)$}{index_vp}
\noteentry{I(L)}{Index $[\mathrm{SL}_2(\Z):\Gamma_0(L)]$}{equation_stop}
\notegroup{Divisibility and depth}
\noteentry{a_b(F),\ r(s)}{Exponent $\vv(U^bF)$ and least depth $b$ with $a_b\ge s$}{definition_depth}
\noteentry{r_{\rm per}(s)}{First periodic depth modulo $p^s$}{index_first-periodic}
\noteentry{\lambda_p(F)}{Growth rate $\lim_{b\to\infty}a_b(F)/b$}{definition_depth}
\noteentry{\lambda_Q(F)}{Growth rate $\lim_{b\to\infty}e_b(F)/b$ of the recurrence errors}{corollary_recurrence-growth}
\noteentry{A}{Depth $\max\{0,a-1\}$ at which to test whether an iterate of $F$ vanishes}{theorem_period}
\noteentry{B,\ L,\ D}{Starting depth, period and increment in $a_{b+L}=a_b+D$}{equation_period}
\noteentry{\Sigma,\ \beta_0,\ \beta}{Cusps of denominator divisible by $p^a$, polar bound and initial delay}{equation_delay}
\noteentry{C(p,M)}{Coefficient of $s$ in the depth bound $\beta+C(p,M)s$}{equation_stop}
\notegroup{Katz expansions and the alternating trace}
\noteentry{E,\ X(c)}{Lift of the Hasse invariant and region of Hodge height at most $c$}{definition_hodge}
\noteentry{u_i,\ K_i}{Auxiliary weights $4\le u_i<p+3$ and $K_i=u_i+p^ik$}{equation_weights}
\noteentry{D_{i,\aaC}}{Lower bound $\lceil p^i\rho_{\aaC}\rceil$ on $\ord_{\aaC}(g^{p^i}f)$ for $f$ holomorphic at $\aaC$}{index_cusp}
\noteentry{\Lc_i(n),\ \Cc_i(n)}{Bundle of weight $K_i+n(p-1)$ with cusp bounds $D_{i,\aaC}$ and its lattice of sections}{index_bundle}
\noteentry{W_{i,n}}{$W_{i,0}=\Cc_i(0)$ and $\Cc_i(n)=E\Cc_i(n-1)\oplus W_{i,n}$ for $n>0$}{equation_split}
\noteentry{z_i,\ A_i}{Exponent $(u_i-w)/(p-1)$ and normalizing factor $E^{z_i}g^{p^i}$}{equation_frame}
\noteentry{\Phi_i,\ S_i}{Trace factor and normalized trace from weight $K_i$ to $K_{1-i}$}{equation_trace}
\noteentry{S,\ X_b}{Alternating trace and orbit $X_b=S^bX_0$}{definition_alternating-trace}
\noteentry{\mathcal E_i,\ \mathcal E}{Fourier map $x\mapsto x_\infty/A_i$ and the pair of these maps}{definition_alternating-trace}
\noteentry{\ell_j,\ L_j(r,n)}{Parameter and entrywise valuation bound for block $(r,n)$ of $S_i$, with $j=1-i$}{equation_matrix}
\noteentry{\Lambda_i(m),\ \Lambda}{Lattices in Katz coordinates and $\Lambda=\Lambda_0(0)\oplus\Lambda_1(0)$}{definition_trace-lattices}
\noteentry{\BB_i,\ \BB}{Banach spaces of sections at level $M$ and $\BB=\BB_0\oplus\BB_1$}{section_trace-space}
\notegroup{Finite slopes and Fredholm determinants}
\noteentry{\BB,\ D_S(Z)}{Banach space $c_0(I,K)$ and Fredholm determinant $\det(1-ZS)$}{theorem_serre}
\noteentry{P_\alpha,\ P_{\le h},\ \NN_S}{Slope projection, sum $\sum_{\alpha\le h}P_\alpha$ and common kernel $\bigcap_\alpha\ker P_\alpha$}{definition_slope}
\noteentry{\HH_S(s),\ x_+}{Logarithm $\log_p\|D_S\|_{p^s}$ of the Gauss norm and $x_+=\max\{x,0\}$}{equation_sum}
\noteentry{n_i,\ \rho,\ \gamma}{Block index of $e_i$, average block size and decay constant}{equation_matrix-bound}
\end{notationpage}
\clearpage
\pdfbookmark[2]{Lattices and Hecke operators}{notation-second}
\section*{Index of notation \textnormal{\large\itshape (continued)}}\label{table_notation-cont}
\begin{notationpage}
\notegroup{The ordinary lattice}
\noteentry{V_i,\ V_i^\circ,\ d_i}{Forms and cusp forms mod $p$ of weight $u_i$ and multiplier $\nu^{p^i}$, $d_i=\dim_{\kk}V_i^\circ$}{equation_trace-reduction}
\noteentry{V,\ V^\circ}{Sums $V_0\oplus V_1$ and $V_0^\circ\oplus V_1^\circ$ with $U(f_0,f_1)=(Uf_1,Uf_0)$}{equation_trace-reduction}
\noteentry{\delta}{Least $j\ge0$ for which $U^jV^\circ=U^{j+1}V^\circ$}{equation_delta-index}
\noteentry{V_{\rm nil},\ V_{\rm ord}}{Nilpotent part $\ker(U^\delta|_V)$ and stable image $U^\delta V$}{section_periodicity}
\noteentry{V_{i,\rm ord}^\circ,\ m}{Stable summands $U^\delta V^\circ\cap V_i^\circ$ and ordinary cuspidal dimension}{equation_delta-index}
\noteentry{c_\nu}{Number of cusps of $\Gamma_0(M)$ at which $\ord_{\aaC}g$ is integral}{index_integral-cusps}
\noteentry{e_T}{Ordinary projector $\lim_{n\to\infty}T^{n!}$ associated with $T$}{lemma_ordinary-projector}
\noteentry{e,\ \Lambda_{\rm ord},\ \Lambda'}{Ordinary projector $e=e_S$, its image and its kernel}{definition_ordinary-lattice}
\noteentry{\Lambda_{i,\rm ord},\ \Lambda'_i}{Summands $e\Lambda_i(0)$ and $(1-e)\Lambda_i(0)$ of $\Lambda_i(0)$}{definition_ordinary-lattice}
\noteentry{F_{\rm ord},\ e_b(F)}{Ordinary part of $F$ and exponent $\vv(U^b(F-F_{\rm ord}))$}{definition_ordinary-part}
\noteentry{\Lambda_i^\circ,\ \Lambda_{i,\rm ord}^\circ}{Cusp lattice in $\Lambda_i(0)$ and its ordinary part $e\Lambda_i^\circ$}{index_cusp-lattice}
\noteentry{Q,\ Q^\circ}{Characteristic polynomials of $S^2$ on $\Lambda_{i,\rm ord}$ and $\Lambda_{i,\rm ord}^\circ$}{equation_recurrence-polynomial}
\noteentry{W_F,\ Q_F}{Cyclic space $K[U^2]F_{\rm ord}$ and minimal polynomial of $U^2$ on it}{proposition_individual-recurrence}
\notegroup{Positive slopes}
\noteentry{x_F}{Component $(1-e)X_{\beta+1}$ in $\Lambda'$}{index_positive-entry}
\noteentry{L,\ Z}{$S$-stable summand of $\Lambda$ and submodule $SL\subseteq Z\subseteq L$}{equation_shifted-bound}
\noteentry{h,\ T,\ C_h}{Slope bound $h=\mu/q$, normalized power $T=p^{-\mu}S^q$ and lattice $C_h=e_TL$}{equation_slope-operator}
\noteentry{r,\ c,\ D}{Integers $r,c$ with $1\le r\le q$ and $\mu r+1=q(c+1)$, and $D=p^{c+1-\mu}S^{q-r}$}{equation_slope-residue}
\noteentry{H_h,\ \Theta_h,\ \delta(h)}{Reduction of $p^{-c}S^{r-1}Z$, induced action of $T$ and its stabilization index}{index_slope-action}
\noteentry{h',\ \mu',\ q'}{Next lower bound $h'=\mu'/q'$ on the remaining summand}{equation_next-slope}
\noteentry{v_M(x),\ \ord_D(x)}{Orders for the filtrations $p^jM$ and $D^jM$, with $\hyperref[index_sorder]{\ord_S}$ taken on $\Lambda_{\rm init}$}{index_orders}
\noteentry{J}{$\ord_D(y)-\mu(\beta+1)$ in Corollary~\ref{corollary_positive-floor} and $\ord_S(y)-\beta-1$ in Theorem~\ref{theorem_initial-period}}{corollary_positive-floor}
\noteentry{\widetilde S,\ P_{\rm init}}{Normalized operator $p^{-1}S^{\delta+1}$ on $\Lambda'$ and ordinary projector for $\widetilde S$}{index_initial-projector}
\noteentry{\Lambda_{\rm init}}{Lattice $C_{1/(\delta+1)}=P_{\rm init}\Lambda'$ at the initial slope bound}{index_initial-lattice}
\noteentry{V_i^+,\ d_i^+}{Cusp space modulo $p$ in weight $u_i+p-1$ with multiplier $\nu^{p^i}$, and its dimension}{equation_raised-dimension}
\notegroup{Auxiliary level and Hecke operators}
\noteentry{F_{24}}{Series $F(24\tau)=\sum_n a(n)q^n$ with integral Fourier indices}{equation_change}
\noteentry{L,\ \psi}{Auxiliary level $L=576M$ for $F$ and character of the classical spaces}{section_aux-level}
\noteentry{\widetilde g,\ \widetilde\nu}{Auxiliary eta-quotient and multiplier of $1/\widetilde g$ at level $L$}{equation_theta-aux}
\noteentry{C_{i,j},\ W_{i,j}}{Lattice of weight $u_i+j(p-1)$ at level $L$ and chosen complement}{equation_layers}
\noteentry{\iota_i,\ \UU}{Fourier map and trace on $\BB=\bigoplus_{i=0}^{r-1}\BB_i$ at level $L$}{equation_read}
\noteentry{r,\ c_L}{Denominator of $w$ in lowest terms and $c_L=(p+1)I(L)/24$}{index_cm}
\noteentry{v,\ J}{Classical weight $v=w+(p-1)J$}{section_limit}
\noteentry{T(p),\ \widetilde T(p^2)}{Hecke operators denoted by $\mathcal T(p)$ in the two weight cases}{equation_hecke-error}
\noteentry{C,\ \Delta_C^0}{Cusps of even denominator, including $\infty$, and degree-zero divisors on $C$}{section_symbols}
\noteentry{\Symb_k,\ \ka}{Partial modular symbols on $C$ for $\Gamma_0(Lp)$ with values in $\Q_p[z]_{\le\ka}$, $\ka=k-2$}{section_symbols}
\noteentry{r_L,\ d_L}{Divisor basis sizes $I(L)/6$ and $(p+1)r_L$ at levels $L$ and $Lp$}{section_symbols}
\noteentry{U_p',\ W_p}{Hecke operator for the indicated double coset and Atkin--Lehner operator at $p$}{equation_cosets}
\noteentry{L_b,\ W_{b^2},\ \Lambda_b}{Level, Atkin--Lehner involution and coefficient in the trace formula}{proposition_square-trace}
\end{notationpage}
\clearpage}

\begin{document}
\maketitle
\begin{abstract}
We give a unified approach to partition congruences modulo prime powers by studying the $p$-adic divisibility of the iterates $U_p^bF$ of a weakly holomorphic modular form $F$ with an eta-quotient multiplier. Let $p\ge5$ be a prime, possibly dividing the level of $F$. Under suitable $p$-adic hypotheses on the Fourier expansions of $F$ at the cusps, we prove that $v_p(U_p^bF)$ is a linear function of $b$ up to an eventually periodic error unless some iterate vanishes. We give an explicit bound, linear in $s$, for the least $b$ such that $v_p(U_p^bF)\ge s$, whenever such a $b$ exists. We also obtain a common linear recurrence for the iterates modulo each $p^s$ beyond an explicit depth. Our proofs are based on a geometric interpretation of Watson's method in terms of two alternating trace operators on spaces of overconvergent modular forms.


\end{abstract}

\tableofcontents
\clearpage

\section{Introduction}\label{section_intro}

Let $p(n)$ denote the number of partitions of $n$, with $p(0)=1$. For each positive integer $m$ prime to $24$, let $\delta_m$ be the least nonnegative solution of $24\delta_m\equiv1\pmod m$. The Ramanujan congruences for powers of $5$, $7$ and $11$ state that for $b\ge1$ and $n\ge0$,
\begin{equation}\label{equation_ramanujan}
\begin{aligned}
p(5^b n+\delta_{5^b})   &\equiv 0 \pmod{5^b},\\
p(7^b n+\delta_{7^b})   &\equiv 0 \pmod{7^{1+\lfloor b/2\rfloor}},\\
p(11^b n+\delta_{11^b}) &\equiv 0 \pmod{11^b}.
\end{aligned}
\end{equation}
Ramanujan \cite{ramanujan1919some} originally conjectured that the three congruences hold modulo $5^b$, $7^b$ and $11^b$, respectively, but Chowla \cite{chowla1934congruence} pointed out that the exponent requires a correction at $7$. Watson \cite{watson1938ramanujans} proved the first two congruences. For the prime $11$, Lehner \cite{lehner1950proof} proved the case $b=3$ and Atkin \cite{atkin1967proof} proved the general case. The proofs of Watson and Atkin also show that the exponents in \eqref{equation_ramanujan} are best possible on the indicated progressions. On certain subprogressions, however, these exponents can be increased by one, as shown by Lovejoy and Ono \cite{lovejoy2002extension} for $5$ and by Jameson \cite{jameson2012refinement} for $7$ and $11$. For congruences modulo prime powers on more general arithmetic progressions, see \cite{ahlgren2000distribution,ahlgren2001congruence,ono2000distribution,yang2011congruences}. For related results on other partition functions, see \cite{belmont2014elladic,boylan2026congruence,elguindy2024elladic,garvan2012congruences} and the references therein.

Recall that the generating function for $p(n)$ can be written as
\[
\frac{1}{\eta(\tau)}=\sum_{n\ge0}p(n)q^{(24n-1)/24},
\]
where $\eta(\tau)=q^{1/24}\prod_{n\ge1}(1-q^n)$ is the Dedekind eta-function and $q=e^{2\pi i\tau}$. For a prime $\ell\ge5$, the condition $n\equiv\delta_{\ell^b}\pmod{\ell^b}$ is equivalent to $\ell^b\mid24n-1$. Thus the generating functions associated with these progressions arise from successive applications of the operator
\[
U_\ell\left(\sum_n a(n)q^{n/24}\right) \coloneqq \sum_n a(\ell n)q^{n/24}.
\]
For $\ell=5,7$, Watson used modular equations to relate successive applications of $U_\ell$ and establish the required divisibility by induction. The case $\ell=11$ was considerably more difficult. The modular curves $X_0(5)$ and $X_0(7)$ have genus zero, whereas $X_0(11)$ has genus one. As Atkin observed, a direct extension of Watson's method of modular equations to $11$ was impractical. In our approach, the cases $\ell=5$ and $11$ admit the same proof. For $\ell=7$ the two parities of $b$ play different roles.

This distinction is already apparent in the exponents in \eqref{equation_ramanujan}. As $b$ increases from $1$, the exponent increases by one at each step for $\ell=5,11$, whereas for $\ell=7$ the successive differences alternate between $1$ and $0$. Since these exponents are best possible, they describe the exact rate at which $U_\ell^b(1/\eta)$
tends to zero $\ell$-adically. We shall see that the periodicity of these differences admits a natural explanation in terms of the slopes of a compact operator associated with $U_\ell$.

For any prime $\ell\ge5$, the iterates $U_\ell^b(1/\eta)$ are eventually periodic modulo each power of $\ell$, as shown by Folsom, Kent and Ono \cite{folsom2012elladic}. Boylan and Webb \cite{boylan2013partition} obtained sharper bounds for the onset of periodicity under an additional hypothesis on $\ell$. In Appendix~A of~\cite{folsom2012elladic}, Ramsey presented an argument of Calegari explaining these results in terms of the ordinary projection on spaces of overconvergent modular forms of half-integral weight. Calegari \cite[\S\S4.6--4.7]{calegari2013congruences} also discussed the relation between the slopes of $U_\ell^2$ and the classical partition congruences. Motivated by this connection, we study the largest power of $\ell$ dividing every Fourier coefficient of $U_\ell^b F$,
where $F$ is a weakly holomorphic modular form of integral or half-integral weight with an eta-quotient multiplier. We determine when an iterate vanishes and show that otherwise the exponent of this power is a linear function of $b$ plus an eventually periodic term, even when $\ell$ divides the level of $F$. For each $s\ge1$, we give an explicit upper bound, linear in $s$, for the least $b$ such that $U_\ell^b F\equiv0\pmod{\ell^s}$, whenever such a $b$ exists.

Even when the iterates do not tend to zero, there may be congruences between them. We construct a linear recurrence with fixed coefficients and study its optimality at every depth.

\subsection{Notation and hypotheses}\label{section_notation}
Fix a positive integer $N$ and a prime $p\ge5$. Write $N=p^aM$ with $p\nmid M$. We fix an embedding $\overline{\Q}\hookrightarrow\overline{\Q}_p$ and let $K$ be a finite unramified extension of $\Q_p$ containing all $24M$th roots of unity.
Let $R$ be its ring of integers. For fixed bounds on the pole orders at the cusps, we allow extension of scalars to $K$ in the corresponding spaces of weakly holomorphic modular forms.

We write $\kk$ for the residue field $R/pR$ and normalize the $p$-adic valuation $\vv$ on $K$ by $\vv(p)=1$, with $\vv(0)=+\infty$. For a Fourier series we take the infimum of the valuations of its coefficients. We write $[q^x]f$ for the coefficient of $q^x$ in $f$ and $\bar f$ for the reduction of an integral series $f$ modulo $p$. An \hyperref[table_notation]{index of notation} is provided at the end of the paper.

For integers $c(d)$ indexed by the positive divisors of $M$, let
\[
g(\tau) = \prod_{d\mid M}\eta(d\tau)^{c(d)}, \qquad k = \frac12\sum_{d\mid M}c(d).
\]
Let $\nu$ be the multiplier of $1/g$ on $\Gamma_0(M)$. Let $\chi=\Leg{\cdot}{p}^{\epsilon}$, where $\epsilon\in\{0,1\}$ and $\epsilon=0$ if $a=0$.

Let $w\in\tfrac12\Z$ satisfy $w+k\in\Z$ and $(-1)^{w+k}=\chi(-1)$, and let $F$ be a nonzero weakly holomorphic modular form
\[
F(\tau)=\sum_{n\gg-\infty}a(n)q^{n/24}\in M_w^!(\Gamma_0(N),\nu\chi).
\]
Thus $gF$ has integral weight $w+k$ and character $\chi$. At each cusp $\aaC$ of width $h_{\aaC}$, we write the Fourier expansion of $F$ in the form
\[
F_{\aaC}=\sum_{n\gg-\infty}a_{\aaC}(n)q_{\aaC}^{n/24},
\qquad q_{\aaC}=e^{2\pi i\tau/h_{\aaC}},
\]
with $a_\infty(n)=a(n)$. We assume that $a(n)\in R$ for every $n$ and that the coefficients at all other cusps are integral, allowing a finite extension of $K$ at these cusps. From now on we write $U$ for $U_p$.

\begin{definition}\label{definition_depth}
For an integer $b\ge0$, define the \emph{divisibility exponent} at depth $b$ as
\[
a_b=a_b(F) \coloneqq \vv(U^bF)=\inf_{n\in\Z}\vv\bigl(a(p^bn)\bigr).
\]
If $U^bF\ne0$, then $p^{a_b}$ is the largest power of $p$ dividing every Fourier coefficient of $U^bF$. The sequence $(a_b)_{b\ge0}$ is nondecreasing.

For an integer $s\ge1$, we say that $F$ \emph{attains precision $s$ at depth $b$} if $U^bF\equiv0\pmod{p^s}$. The \emph{minimum depth} at this precision is
\[
r(s) \coloneqq \min\{b\ge0:a_b\ge s\},
\]
where we set $r(s)=+\infty$ if no such $b$ exists.

The \emph{growth rate} of the divisibility exponents is
\[
\lambda_p(F) \coloneqq \lim_{b\to\infty}\frac{a_b(F)}{b}
\]
whenever the limit exists, allowing the value $+\infty$.
\end{definition}

We illustrate these definitions with a few classical examples.

\begin{example}\label{example_partition}
Let $F(\tau)=1/\eta(\tau)$. The Ramanujan congruences \eqref{equation_ramanujan} and the optimality of their exponents give, for $b\ge1$,
\[
a_b(F)=
\begin{cases}
b, & p=5,11,\\
1+\lfloor b/2\rfloor, & p=7.
\end{cases}
\]
In particular,
\[
\lambda_5(F)=\lambda_{11}(F)=1,
\qquad
\lambda_7(F)=\frac12.
\]
For $p=7$, the difference $a_b(F)-b/2$ has least period $2$
for $b\ge1$.
\end{example}

\begin{example}
Let $f=\sum_{n\ge1}c(n)q^n\in S_k(\Gamma_0(N))$ be a normalized Hecke eigenform of weight $k\ge2$. For $p\nmid N$, the local Hecke polynomial of $f$ at $p$ is $X^2-c(p)X+p^{k-1}$. The growth rate $\lambda_p(f)$ is the smaller of the $p$-adic valuations of its roots. Thus
\[
\lambda_p(f)=\min\left\{v_p(c(p)),\frac{k-1}{2}\right\}.
\]
In particular, $\lambda_p(f)=0$ if and only if $f$ is ordinary at $p$.

If $f_E$ is the newform associated with an elliptic curve $E/\Q$, then $\lambda_p(f_E)$ is either $0$ or $1/2$ at every prime $p\ge5$ of good reduction. The latter occurs if and only if $E$ has supersingular reduction at $p$.
\end{example}

\begin{example}\label{example_modular-invariant}
The modular invariant $j$ has Fourier expansion
$j(\tau)=q^{-1}+744+O(q)$.
Since the constant term $744$ is a $5$-adic unit and is preserved by $U_5$, we have
\[
a_b(j)=0,
\qquad
\lambda_5(j)=0.
\]
On removing the constant term, the classical congruences of Aas \cite[(1.7)]{aas1964congruences} give
\[
a_b(j-744)=b+1\quad(b\ge1),
\qquad
\lambda_5(j-744)=1.
\]
\end{example}

\subsection{Main results}\label{section_main-results}
Our first theorem determines when an iterate of $F$ vanishes. In all other cases the growth rate $\lambda_p(F)$ is rational and the sequence $(a_b-b\lambda_p(F))_{b\ge0}$ is eventually periodic.

\begin{maintheorem}\label{theorem_period}
Set $A=\max\{0,a-1\}$. The Fourier series $U^bF$ is nonzero for every integer $b\ge0$ if and only if $U^AF\ne0$. In this case, there exist integers $B\ge0$, $L\ge1$ and $D\ge0$ such that for every $b\geq B$,
\begin{equation}\label{equation_period}
a_{b+L}=a_b+D.
\end{equation}
The growth rate is $\lambda_p(F)=D/L$.
\end{maintheorem}
Thus $\lambda_p(F)=+\infty$ if and only if $U^A F=0$. In particular, if $p^2\nmid N$, every $U^bF$ is nonzero and \eqref{equation_period} holds for every $F$ as in Section~\ref{section_notation}.

The periodicity in Theorem~\ref{theorem_period} extends to the normalized Fourier expansions $p^{-a_b}U^bF$ modulo each power of $p$.

\begin{corollary}\label{corollary_normalized-period}
Suppose $\lambda_p(F)<+\infty$. We may choose $B,L,D$ in Theorem~\ref{theorem_period} with $L$ even so that for some integer $C\ge1$ we have
\[
a(p^{b+Lj}n)\equiv p^{Dj}a(p^bn)\pmod{p^{a_b+Dj+s}}
\]
for all $s\ge1$, $b\ge B+Cs$ and $n\in\Z$, where $j=p^{s-1}$.
\end{corollary}
For $F=1/\eta$, Corollary~\ref{corollary_normalized-period} recovers the periodicity of the partition function modulo prime powers proved by Boylan and Webb \cite[Corollary~1.3]{boylan2013partition}.

Suppose that $\lambda_p(F)<+\infty$. If $D=0$, the sequence $a_b$ stabilizes at $a_B$, so $r(s)=+\infty$ for $s>a_B$.  If $D>0$, every precision is attained and Corollary~\ref{corollary_depth} shows that for $s>a_B$,
\[
r(s+D)=r(s)+L.
\]
The next theorem bounds the search for $r(s)$ without prior knowledge of $B$, $L$ or $D$. Let $\Sigma$ consist of the cusps of $\Gamma_0(N)$ whose reduced denominators are divisible by $p^a$, including infinity. Thus $\Sigma$ consists of all the cusps if $p\nmid N$.
\begin{maintheorem}\label{theorem_stop}
Set
\[
\beta_0 \coloneqq \max\bigl(\{0\}\cup \{\vv(n):n<0,\ a_{\aaC}(n)\ne0\text{ for some }\aaC\in\Sigma\}\bigr),
\]
and
\begin{equation}\label{equation_delay}
t = \max\left\{0,\left\lfloor\frac{w-4}{p-1}+\frac{\epsilon}{2}\right\rfloor\right\},\qquad
\beta \coloneqq \max\{\beta_0,\lceil\log_p(1+t+2ap^a)\rceil\}.
\end{equation}
For every integer $s\ge1$ we have
\begin{equation}\label{equation_stop}
r(s)=\min\{0\le b\le \beta+C(p,M)s:a_b\ge s\},
\end{equation}
where
\[
C(p,M) = 1+2\left\lceil\frac{(p+3)I(M)}{12}\right\rceil,
\qquad
I(M) = [\mathrm{SL}_2(\Z):\Gamma_0(M)].
\]
\end{maintheorem}

Even when $\lambda_p(F)=0$, there may be congruences modulo arbitrarily high powers of $p$ between different iterates of $F$. A classical example is provided by the partition function at $p=13$. Atkin and O'Brien \cite[Theorem~2]{atkin1967some} proved that for every $b\ge1$ there exists an integer $\kappa_b$ prime to $13$ such that
\begin{equation}\label{equation_AOcon}
p(169n-7)\equiv\kappa_b p(n)\pmod{13^b}
\end{equation}
for all $n\ge1$ satisfying $13^b\mid24n-1$. They also observed that the exponent $b$ is best possible. A related conjecture of Atkin and O'Brien on Hecke congruences modulo powers of $13$ was recently proved by Garvan and Shomanov \cite{garvan2026simple}. In terms of $F=1/\eta$, \eqref{equation_AOcon} reads
\[
U^{b+2}F\equiv\kappa_b U^bF\pmod{13^b}.
\]
We shall see that the $\kappa_b$ may be taken to be the reductions of a single $13$-adic unit.

More generally, our third theorem gives a monic polynomial $Q\in R[T]$ such that
\[
U^bQ(U^2)F\longrightarrow0
\]
$p$-adically as $b\to\infty$. The same polynomial applies to all $F$ with fixed $p,M,w,\nu$ and $\chi$. Its degree is determined by the action of $U$ on two spaces of cusp forms modulo $p$ and by the cusps at which a constant term can occur.

Choose $u_0,u_1\in[4,p+3)$ such that
\[
u_0\equiv w+\epsilon\frac{p-1}{2},\qquad
u_1\equiv pu_0\pmod{(p-1)\Z}.
\]
Since $\nu^{24}=1$ and $p^2\equiv1\pmod{24}$, we have $\nu^{p^2}=\nu$. For $i=0,1$, write
\[
d_i = \dim S_{u_i}(\Gamma_0(M),\nu^{p^i}).
\]
See \eqref{equation_dim} for an explicit formula for $d_i$.

Let $V_i^\circ$ be the reduction modulo $p$ of the lattice $S_{u_i}(\Gamma_0(M),\nu^{p^i};R)$ of cusp forms with coefficients in $R$. Thus $\dim_{\kk}V_i^\circ=d_i$. By Section~\ref{section_initial-weight}, $U$ maps $V_i^\circ$ into $V_{1-i}^\circ$. On $V^\circ = V_0^\circ\oplus V_1^\circ$ we let $U$ act by
\[
(f_0,f_1)\longmapsto (Uf_1,Uf_0).
\]
Define the stabilization index by
\begin{equation}\label{equation_delta-index}
\delta \coloneqq \min\{j\ge0:U^jV^\circ=U^{j+1}V^\circ\}.
\end{equation}
The stable image decomposes as
\[
V_{\rm ord}^\circ = U^\delta V^\circ=V_{0,\rm ord}^\circ\oplus V_{1,\rm ord}^\circ,
\qquad V_{i,\rm ord}^\circ = U^\delta V^\circ\cap V_i^\circ .
\]
The operator $U$ interchanges these two summands isomorphically. We call their common dimension $m$ the \emph{ordinary cuspidal dimension}.

\phantomsection\label{index_integral-cusps}%
Let $c_\nu$ denote the number of cusps $\aaC$ of $\Gamma_0(M)$ at which $\ord_{\aaC}g\in\Z$, with orders measured in powers of the local parameter at level $M$. This number depends only on $M$ and $\nu$, since the quotient of two eta-quotients with the same multiplier has integral order at every cusp.

\begin{maintheorem}\label{theorem_recurrence}
There exist monic polynomials $Q^\circ,Q\in R[T]$, depending only on $p,M,w,\nu$ and $\chi$, such that
\[
 Q^\circ\mid Q,\qquad \deg Q^\circ=m,\qquad
 \deg Q=m+c_\nu,\qquad Q(0)\in R^\times.
\]
For every $F$ as in Section~\ref{section_notation}, we have
\begin{equation}\label{equation_ordinary-recurrence}
 U^bQ(U^2)F\equiv0\pmod{p^s}
\end{equation}
for all $s\ge1$ and $b\ge\beta+(\delta+1)s$. If the constant term of $F$ vanishes at every cusp in $\Sigma$, then \eqref{equation_ordinary-recurrence} also holds with $Q^\circ$ in place of $Q$.
\end{maintheorem}

Here $\beta$ may depend on $F$. The recurrence is optimal under the normalization $P(0)=1$. More precisely, by Corollary~\ref{corollary_recurrence-growth}, for every $b\ge0$ we have
\[
\vv\bigl(U^bQ(U^2)F\bigr)
=\max_{\substack{P\in R[T]\\ P(0)=1}}
\vv\bigl(U^bP(U^2)F\bigr).
\]
The polynomial $Q/Q(0)$ attains this maximum at every depth, as does $Q^\circ/Q^\circ(0)$ if the constant term of $F$ vanishes at every cusp in $\Sigma$. For fixed $F$, Proposition~\ref{proposition_individual-recurrence} identifies the unique $P$ of least degree with $P(0)=1$ attaining the maximum at every depth.

Suppose further that $U^AF$ has a pole at some cusp. By Proposition~\ref{proposition_exact-recurrence}, no nonzero polynomial in $U$ annihilates $F$. By Proposition~\ref{proposition_polynomial-growth}, the optimal exponents $\vv\bigl(U^bQ(U^2)F\bigr)$ also satisfy a relation of the form \eqref{equation_period}. They coincide with $a_b(F)$ at every depth if $\lambda_p(F)>0$ and grow linearly even if
$\lambda_p(F)=0$.

For any $F$ as in Section~\ref{section_notation}, the proof of Theorem~\ref{theorem_stop} yields the sharper bound
\[
r(s)\le\beta+(\delta+1)s\le\beta+C(p,M)s
\qquad\text{whenever }r(s)<\infty.
\]
If $\lambda_p(F)>0$, then every precision is attained, so $a_{\beta+(\delta+1)s}\ge s$ for every $s\ge1$. Hence
\[
\lambda_p(F)\ge\frac{1}{\delta+1}\ge\frac{1}{C(p,M)}.
\]
We call $1/(\delta+1)$ the \emph{initial slope bound}. This bound is attained in all three classical Ramanujan congruences in \eqref{equation_ramanujan}, for which $\delta=0,1,0$ at $p=5,7,11$, respectively. 

When $\lambda_p(F)=1/(\delta+1)$, we can describe the periodic error in Theorem~\ref{theorem_period} almost completely. If $\delta\ge1$ or $u_0\ne4$, then by Theorem~\ref{theorem_initial-period}, there exists an integer $J$
such that
\[
a_b=\left\lfloor\frac{b+J}{\delta+1}\right\rfloor,\qquad
r(s)=(\delta+1)s-J
\]
for all sufficiently large $b$ and $s$. The least eventual period of $a_b-b\lambda_p(F)$ is then $\delta+1$. In the remaining case $\delta=0$ and $u_0=4$, the difference $a_b-b$ eventually takes at most two consecutive integer values.

A natural question is how to determine whether a given form $F$ attains the initial slope bound. For $u_0\ne4$, we give a sufficient condition in Proposition~\ref{proposition_dimension-test}. When this condition is satisfied, we also obtain an explicit depth from which the formula for $a_b$ holds. This dimension criterion covers the case $\delta=0$ and applies also to the recurrence errors in Theorem~\ref{theorem_recurrence}.

For applications to partition functions, write
\[
F=q^{-\kappa/24}\sum_{n\ge0}P(n)q^n,\qquad Q(T)=\sum_{j=0}^{\deg Q} c_jT^j,
\]
where $\kappa\in\Z$ and $P(n)=0$ for $n<0$. For $s\ge1$ and $b\ge\beta+(\delta+1)s$, \eqref{equation_ordinary-recurrence} takes the form
\[
\sum_{j=0}^{\deg Q} c_j P\left(p^{2j}n-
\frac{(p^{2j}-1)\kappa}{24}\right)
\equiv0\pmod{p^s}
\]
for every integer $n$ satisfying $p^b\mid24n-\kappa$.

We now return to the Ramanujan congruences \eqref{equation_ramanujan}. For $F=1/\eta$ and $g=\eta$ we have $\beta=c_\nu=0$, so $Q=Q^\circ$. At $p=5,11$, the dimension formula \eqref{equation_dim} gives $d_0=d_1=0$. Thus $m=\delta=0$ and $Q=1$, so both congruences follow immediately from Theorem~\ref{theorem_recurrence}.

At $p=7$ we have $(d_0,d_1)=(0,1)$, so $m=0$ and $\delta=1$.
Theorem~\ref{theorem_recurrence} therefore gives $a_b(F)\ge\lfloor b/2\rfloor$. To obtain the additional factor of $7$, observe that $UF$ reduces into $V_1^\circ$ by Section~\ref{section_initial-weight}. This space is spanned by the reduction of $\eta^{17}=q^{17/24}(1+O(q))$.
Since
\[
[q^{17/24}]UF=p(5)=7,
\]
we have $a_1(F)=1$. As $V_0^\circ=0$, the trace from the odd cusp lattice to the even one vanishes modulo $7$ by Section~\ref{section_cusp-lattice}. Thus $a_b(F)\ge1+\lfloor b/2\rfloor$ for $b\ge1$.

At $p=13$ we have $d_0=d_1=1$. The reduction of $UF$ lies in $V_1^\circ$, and
\[
[q^{11/24}]U^3F=p(1007)\equiv1\pmod{13}.
\]
Thus $U^2$ is nonzero on $V_1^\circ$. Since both summands are one-dimensional, $U$ acts invertibly on $V^\circ$. It follows that $m=1$, $\delta=0$ and $a_b(F)=0$ for every $b\ge0$. Theorem~\ref{theorem_recurrence} now gives the congruence of Atkin and O'Brien with $\kappa_b\equiv-Q(0)\pmod{13^b}$.

For all four primes we have $d_0=m$ and $d_1^+=m+1$, where $d_1^+$ is defined in \eqref{equation_raised-dimension}. Taking $b_0=1$ in Corollary~\ref{corollary_dimension-one} and using Corollary~\ref{corollary_recurrence-growth}, we reduce the optimality of the four exponents to verifying
\[
\vv\bigl(U^3Q(U^2)F\bigr)=3-\delta
\]
at each prime.

\subsection{Method of proof}\label{section_method}

Our approach is motivated by the classical method of modular equations, originating in Watson's proofs of the Ramanujan congruences for powers of $5$ and $7$ \cite{watson1938ramanujans}. Variants of this method have been used to establish infinite families of congruences for a wide range of partition functions \cite{atkin1968ramanujan,banerjee2025localization,gordon1983ramanujan,hughes1991ramanujan,paule2012andrews,xiong2011number}. For a survey of these methods, see \cite{smoot2024divisibility}.

To illustrate their common features, consider first the case $F=1/g$. A frequently used normalization is
\[
L_{2m}=g(\tau)U^{2m}F,\qquad
L_{2m+1}=g(p\tau)U^{2m+1}F.
\]
With $\Phi(\tau)=g(p^2\tau)/g(\tau)$, define the two operators
\[
 U^{(0)}(f) = U(\Phi f),\qquad U^{(1)}(f) = U(f).
\]
Then $L_0=1$ and $L_{b+1}=U^{(i)}(L_b)$ for $b\equiv i\pmod2$, $i=0,1$.

The next step is to express the $L_b$ in terms of suitable modular functions. In the simplest cases, each $L_b$ is a polynomial in a single modular function $x$, and one studies the expansions
\[
U^{(i)}(x^n)=\sum_{r\ge0}c^{(i)}_{r,n}x^r.
\]
More generally, several generators may be needed, and the expansions may involve denominators.

A modular equation often provides recurrences for the coefficients $c^{(i)}_{r,n}$. The proof then proceeds by two inductions. The first, on $n$, establishes lower bounds for the $p$-adic valuations of these coefficients. The second, on $b$, uses these bounds to establish the required divisibility of the coefficients of $L_b$.

In his lectures on congruences between modular forms, Calegari \cite[\S\S4.7--4.8]{calegari2013congruences} discusses the partition congruences modulo powers of $5$ from two
perspectives, one using the slopes of $U_{25}$ on overconvergent modular forms and the other following Watson's method of modular equations. In Sections~\ref{section_prelim} and~\ref{section_extraction}, we bring these two approaches together by giving a geometric interpretation of the alternating operators in the setting of weakly holomorphic modular forms of arbitrary integral or half-integral weight with eta-quotient multipliers.

First, we replace the normalizing factors $g(\tau)$ and $g(p\tau)$ by
\[
A_i=E^{(u_i-w)/(p-1)}g^{p^i},\qquad i=0,1,
\]
where $E=E_{p-1}$ is the normalized Eisenstein series of weight $p-1$. Since $E\equiv1\pmod p$ and $g(\tau)^p\equiv g(p\tau)\pmod p$, we have
\[
A_0\equiv g(\tau)\pmod p,\qquad A_1\equiv g(p\tau)\pmod p.
\]
With this choice we can work with forms of even integral weight and trivial character at level $M$. The use of this level is important both for the bound in Theorem~\ref{theorem_stop} and for the dimensions of the classical spaces in Section~\ref{section_initial-weight}. For $b\equiv i\pmod2$ and $j=1-i$, the recurrence takes the form
\[
A_jU^{b+1}F=U\left(\frac{V_p(A_j)}{A_i}\,A_iU^bF\right).
\]
We realize each step as a normalized trace at level $M$. The two traces together define an operator $S$ on a direct sum of two spaces of sections. The section $X_b$ in the $i$th summand has Fourier expansion $A_iU^bF$ at infinity, and $X_{b+1}=SX_b$. When $a>0$, we use the canonical subgroup of order $p^a$ to construct $X_0$ from $F$. Thus for fixed $p,M,w,g$ and $\chi$ we can study all the forms $F$ in Section~\ref{section_notation} by varying the initial section $X_0$ and keeping $S$ fixed.

Next, after treating the principal parts at the cusps separately, we replace the expansions in modular functions by Katz expansions of the form
\[
\sum_{n\ge0}\frac{f_n}{E^n},
\]
where the numerators $f_n$ belong to finite-dimensional spaces of classical modular forms. The analogue of $c^{(i)}_{r,n}$ is now the matrix describing the contribution of the $n$th term to the $r$th term under the trace.

We use the canonical subgroup theorem to estimate all these matrices simultaneously. At a point where $E$ has sufficiently small positive valuation $h$,
its valuation on each of the $p$ quotients occurring in the trace is $h/p$. Comparing the valuations of the denominators before and after taking the trace yields Proposition~\ref{proposition_matrix}. This replaces the first induction and avoids the
need for an explicit modular equation.

For the second induction, we impose divisibility conditions on the numerators $f_n$ in each of the two weights. This defines two lattices, each of which the trace maps
into the other. Once the poles, the initial weight and the first $a$ steps have been accounted for, $X_{\beta+1}$ lies in their direct sum $\Lambda$, and its reduction modulo $p\Lambda$ is supported in the zeroth Katz coordinate. This finite-dimensional reduction is the starting point for the proofs of Theorems~\ref{theorem_stop} and~\ref{theorem_recurrence}.

To prove \eqref{equation_period} when $U^A F\ne0$, we also need an upper bound for the divisibility exponents. In Section~\ref{section_spectral} we use Serre's theory of completely continuous operators to describe the growth of an orbit in terms of the least slope occurring in it. The matrix estimate of Proposition~\ref{proposition_matrix} gives the complete continuity of $S$ on a suitable Banach space. Applying Lemma~\ref{lemma_orbit} to the Fourier expansions of the iterates, we show in Section~\ref{section_linear-bound} that it suffices to prove
\[
a_b(F)=O_F(b+1).
\]
This bound rules out the possibility that every finite-slope projection of the orbit vanishes.

In Section~\ref{section_reduction} we prove the bound by passing to $F(24\tau)$ at level $Lp^a$, where $L=576M$. This leaves the divisibility exponents unchanged and allows us to use the theory of classical Hecke operators. After $A$ applications of $U_p$ we may work at level $Lp$, where $U_p$ is injective. We study the iterates by means of an auxiliary operator $\UU$ at level $L$ constructed in Section~\ref{section_det-reduction}. The key quantity in our argument is
\[
\HH_{\UU}(s)=\sum_{\alpha<s}(s-\alpha),
\]
where $\alpha$ runs over the slopes of $\UU$, counted with multiplicity. Equivalently, $\HH_{\UU}$ is the Legendre transform of the Newton polygon of the Fredholm determinant
of $\UU$ (see Definition~\ref{definition_area}). This interpretation allows us to estimate $\HH_{\UU}(s)$ from the matrix entries of $\UU$.

The matrix estimates of Section~\ref{section_extraction} now serve a second purpose. They yield a quadratic upper bound for $\HH_{\UU}(s)$. Proposition~\ref{proposition_sharp} shows that this bound is sharp up to a linear error along a sequence tending to infinity. More precisely,
\[
\HH_{\UU}(s)=\frac{(p+1)rI(L)}{24}s^2+O_{p,L,w}(s),
\]
where $r$ is the denominator of $w$ in lowest terms. In half-integral weight or when $\chi=1$, we take $s=p^j/r$ with $j\to\infty$.

The linear error term is crucial here. The key observation in Proposition~\ref{proposition_kernel} is that passing to the quotient by the common kernel of the finite-slope projections leaves the Fredholm determinant unchanged, but sharpens
the upper bound obtained from the matrix entries. If the kernel were infinite-dimensional, the improvement would exceed any linear error term. Consequently, $\UU$ acts nilpotently on this kernel. If $U^A F\ne0$, no iterate of $F$ vanishes by Lemma~\ref{lemma_survive}, so the orbit of $F$ must have a nonzero finite-slope component. The required linear bound follows.

To obtain the matching lower bound for $\HH_{\UU}(s)$, we approximate the Fredholm determinant of $\UU$ by those of classical Hecke operators in varying weights. In half-integral weight, we use Ueda's trace formulas and the Atkin--Lehner involutions to reduce the problem to integral weight. In integral weight, we first pass from the action of $T(p)$ on cusp forms of level $L$ to that of $U_p$ at level $Lp$. We then use the Eichler--Shimura isomorphism to compare the latter with the action of a Hecke operator on the partial modular symbols introduced in Section~\ref{section_partial-symbols}. The advantage of this description is that we can choose a basis indexed by polynomial degree in which every row of degree $i$ is divisible by $p^i$. The main difficulty is to show that the resulting upper bound is sharp up to a linear error along a suitable sequence. In integral weight a nontrivial $\chi$ introduces a quadratic twist in the limiting matrices. We treat this case in Appendix~\ref{appendix_quadratic}.

The proofs of Theorems~\ref{theorem_stop} and~\ref{theorem_recurrence} use only the integral structure of the alternating trace at level $M$. For these proofs one may pass directly from Section~\ref{section_initial-weight} to Section~\ref{section_recurrences}. The ordinary projector decomposes $\Lambda$ into two $S$-stable summands. On the ordinary summand $S$ is invertible, while on the other $S^{\delta+1}$ is divisible by $p$. This gives the depth bound in Theorem~\ref{theorem_stop}. For Theorem~\ref{theorem_recurrence}, we apply the Cayley--Hamilton theorem to $S^2$ on either component of the ordinary lattice. When the constant terms at the cusps in $\Sigma$ vanish, we may restrict $S^2$ to the corresponding ordinary cusp lattice.

In Section~\ref{section_positive-slopes}, we apply the same construction to suitably normalized powers of $S$ to isolate successive slope subspaces. The key step is to compare divisibility in the resulting lattices with divisibility of the Fourier coefficients. When the initial slope bound is attained, this yields the exact formulas and the dimension criterion of Section~\ref{section_main-results}.

\ifearlynotation\printnotation\fi

\section{Preliminaries}\label{section_prelim}
The first four subsections prepare for the construction of the alternating trace in Section~\ref{section_extraction}. Section~\ref{section_spectral} gives the spectral results needed for Theorem~\ref{theorem_period}. The partial modular symbols of Section~\ref{section_partial-symbols} will first be needed in Section~\ref{section_classical}.

\subsection{Eta-quotients}\label{section_multipliers}
We shall use the eta-quotient
\[
C(\tau)=\frac{\eta(\tau)^p}{\eta(p\tau)},
\]
which has weight $(p-1)/2$ and character $\Leg{\cdot}{p}$ on $\Gamma_0(p)$ by \cite[Theorem~1.64]{ono2004web}. Its Fourier expansion at infinity satisfies $C\equiv1\pmod p$. The identity $\eta(pd\tau)=\eta(d\tau)^p/C(d\tau)$ shows
that the multiplier of any eta-quotient of level $N$ is of the form considered in Section~\ref{section_notation}.

Let $g$ be the eta-quotient of Section~\ref{section_notation}. Since
\[
g(\tau)^{24}=\prod_{d\mid M}\Delta(d\tau)^{c(d)},\qquad \Delta=\eta^{24},
\]
we have $\nu^{24}=1$. Multiplication by a power of $\Delta$ does not change the multiplier. Thus, replacing $g$ by $g\Delta^m$ if necessary, we may assume throughout the rest of the paper that $g$ is holomorphic of positive weight. We measure orders at each cusp $\aaC$ in powers of the local parameter $q_{\aaC}$.

\begin{proposition}\label{proposition_cusp-orders}
Let $\aaC=x/y$ be a cusp of $\Gamma_0(M)$, with $(x,y)=1$ and $y=0$ at infinity. Its width and local parameter are
\[
h_{\aaC}=\frac{M}{(y^2,M)},\qquad q_{\aaC}=e^{2\pi i\tau/h_{\aaC}}.
\]
The order of $g$ at $\aaC$ is
\[
\rho_{\aaC} = \ord_{\aaC}g =\frac{h_{\aaC}}{24}\sum_{d\mid M}c(d)\frac{(y,d)^2}{d},
\]
and its Fourier expansion satisfies
\[
g_{\aaC}\in q_{\aaC}^{\rho_{\aaC}}R[[q_{\aaC}]]^\times.
\]
If $p^a\mid y$, the width and the order of $g$ are unchanged at level $N$, and $a_{\aaC}(n)=0$ unless $n\equiv-24\rho_{\aaC}\pmod{24}$.
\end{proposition}
\begin{proof}
See Ligozat \cite{ligozat1975courbes} for the width of $\aaC$ and the order of $g$ there. By \cite[(3.2)]{ryan2021congruences} and our choice of $K$, the expansion of each factor $\eta(d\tau)$ at $\aaC$ has coefficients in $R$ and leading coefficient in $R^\times$.

If $p^a\mid y$, then $N/(y^2,N)=h_{\aaC}$. For $\gamma\in\mathrm{SL}_2(\Z)$ with first column $(x,y)^{\rm t}$, the lower right entry of $\gamma\left(\begin{smallmatrix}1&h_{\aaC}\\0&1\end{smallmatrix}\right)\gamma^{-1}$ is $1+xyh_{\aaC}\equiv1\pmod{p^a}$. Thus $gF$ has integral exponents in $q_{\aaC}$, which gives the last assertion.
\end{proof}

\subsection{The \texorpdfstring{$q$}{q}-expansion principle}\label{section_integral-models}
We first recall the $q$-expansion principle of Katz at full level.

\begin{theorem}[{Katz \cite[Theorem~1.6.1 and Corollary~1.6.2]{katz1973padic}}]\label{theorem_qexp}
Let $m\ge3$ be prime to $p$ and suppose that $R$ contains a primitive $m$th root of unity. At full level $m$, the expansions at one cusp on each component of fixed Weil pairing determine any holomorphic form of integral weight over $R$, $R/p^sR$ or $K$. A form over $K$ is defined over $R$ if these expansions are integral.
\end{theorem}

When working at a level $L$ prime to $p$, we assume, after a finite unramified extension if necessary, that $K$ contains all $L$th roots of unity. Applying Theorem~\ref{theorem_qexp} at a suitable full level after clearing the cusp poles with a power of $\Delta$ gives the following corollary.

\begin{corollary}\label{corollary_qexp}
Suppose that $p\nmid L$ and let $f$ be a weakly holomorphic modular form of even integral weight and trivial character on $\Gamma_0(L)$ over $K$. If the Fourier coefficients of $f$ at infinity lie in $R$, then so do its Fourier coefficients at every cusp.
\end{corollary}

Applying Corollary~\ref{corollary_qexp} to $gf$ and using Proposition~\ref{proposition_cusp-orders}, we obtain the same conclusion for $f\in M_v^!(\Gamma_0(M),\nu)$ over $K$ with $v+k$ even.

For $p\nmid L$, let $\Xa_0(L)$ denote the compactified modular stack over $R$. It is smooth and proper over $R$ with geometrically irreducible fibres. For background on integral models of modular curves, see \cite{cesnavicius2017modular,katz1973padic}. Denote by $\omega$ the Hodge bundle and, in this subsection, by $C$ the reduced cusp divisor on $\Xa_0(L)$. At each cusp the stabilizer $\{\pm1\}$ acts trivially on the local parameter and on even powers of $\omega$. For $v$ even and $D=\sum_{\aaC}m_{\aaC}[\aaC]$ with $m_{\aaC}\in\Z$, by the $q$-expansion principle, we have
\[
H^0(\Xa_0(L),\omega^v(-D))=\{f\in M_v^!(\Gamma_0(L);R):\ord_{\aaC}f\ge m_{\aaC}\ \text{at every cusp}\}.
\]
Here $M_v^!(\Gamma_0(L);R)$ denotes the $R$-module of weakly holomorphic forms with integral Fourier coefficients at infinity.

Since $p\nmid M$, the isogenies of degree $d$ for $d\mid M$ induce isomorphisms on invariant differentials. Thus each $\Delta(d\tau)$ is a unit in integral frames away from the cusps, even on the special fibre. By Proposition~\ref{proposition_cusp-orders}, the divisor of $g^{24}$ on $\Xa_0(M)$ is
\[
24\sum_{\aaC}\rho_{\aaC}[\aaC].
\]

The Kodaira--Spencer isomorphism (see \cite[Proposition~5.6]{cesnavicius2024manin}) identifies $\Omega^1_{\Xa_0(L)/R}$ with $\omega^2(-C)$. Since $p\ge5$, the stack $\Xa_0(L)$ is tame. By Serre duality \cite[Theorem~1]{levchenko2022serre}, on either geometric fibre $X$ we have
\begin{equation}\label{equation_duality}
H^1(X,\omega^v(-D))^\vee \simeq H^0(X,\omega^{2-v}(D-C)).
\end{equation}
The right-hand side consists of weakly holomorphic modular forms $f$ of weight $2-v$ satisfying $\ord_{\aaC}f\ge1-m_{\aaC}$ at every cusp $\aaC$.

\subsection{Katz expansions}\label{section_katz}

Fix a positive integer $L$ prime to $p$ and an even integer $v$. Let $D$ be an integral divisor supported on the cusps of $\Xa_0(L)$. Its coefficients may be negative. Let $\Lc = \omega^v(-D)$ be a line bundle on $\Xa_0(L)$. For $n\ge0$, let
\[
\Lc(n) = \Lc\otimes\omega^{n(p-1)}=\omega^{v+n(p-1)}(-D)
\]
be its twist by $\omega^{n(p-1)}$, and denote by $\Cc(n) = H^0(\Xa_0(L),\Lc(n))$ the $R$-module of global sections of $\Lc(n)$.

Let $E$ be an integral lift of the Hasse invariant $\A$ of weight $p-1$ and trivial character. At level $M$ we take $E=E_{p-1}$. Since $\A$ has expansion $1$ at every cusp, multiplication by $E$ preserves cusp orders. For $b\in \Cc(n)$, the fraction $b/E^n$ has weight $v$ and satisfies the same cusp conditions as $b$. The same term can occur with different denominators since
$b/E^n=Eb/E^{n+1}$.
To make the numerators unique, we choose complements as in \cite[Lemma~2.6.1]{katz1973padic}.

\begin{lemma}\label{lemma_katz-splitting}
There are free $R$-submodules $W_n\subseteq \Cc(n)$ such that
\[
W_0=\Cc(0),\qquad \Cc(n)=E\Cc(n-1)\oplus W_n\quad(n\ge1).
\]
\end{lemma}
\begin{proof}
The $\Cc(n)$ are finite free over $R$. If $b\in \Cc(n-1)$ and $Eb\in p\Cc(n)$, then $b/p$ has integral Fourier coefficients at infinity since $E_\infty$ is a unit in $R[[q]]$.
By Corollary~\ref{corollary_qexp}, $b/p\in \Cc(n-1)$. Thus $E\Cc(n-1)$ is saturated in $\Cc(n)$.
\end{proof}

Fix such complements. Iterating the splitting, we obtain for every $J\ge0$
\begin{equation}\label{equation_katz-finite}
\Cc(J)=\bigoplus_{n=0}^J E^{J-n}W_n,\qquad E^{-J}\Cc(J)=\bigoplus_{n=0}^J E^{-n}W_n.
\end{equation}
We read the second equality in terms of Fourier expansions at infinity. Let $K'/K$ be a finite extension. For $b\in W_n\otimes_R K'$, write $\vv(b)$ for the minimum valuation of its coordinates in any $R$-basis of $W_n$, with $\vv(0)=+\infty$.

\begin{definition}
A \emph{Katz expansion} with respect to these complements is a series
\[
f=\sum_{n\ge0}\frac{b_n}{E^n},
\]
where $b_n\in W_n\otimes_R K'$ with $\vv(b_n)\longrightarrow+\infty$. We write $f_\infty$ for the sum of the Fourier expansions at infinity, taken in the coefficient supremum norm.
\end{definition}

The following lemma is a variant of \cite[Proposition~2.7.1]{katz1973padic} allowing prescribed cusp orders.

\begin{lemma}\label{lemma_fourier-norm}
For every Katz expansion $f=\sum_{n\ge0}b_n/E^n$, we have
\[
\vv(f_\infty)=\min_{n\ge0}\vv(b_n).
\]
\end{lemma}
\begin{proof}
We may assume that not all $b_n$ vanish and scale so that $\min_n\vv(b_n)=0$. Let $J$ be the largest index with $\vv(b_J)=0$. Modulo the maximal ideal of the ring of integers of $K'$, the expansion of $E^Jf$ agrees with that of
\[
\sum_{n=0}^J E^{J-n}b_n.
\]
By \eqref{equation_katz-finite}, this sum has nonzero reduction. By Corollary~\ref{corollary_qexp}, the $q$-expansion map on $\Cc(J)/p\Cc(J)$ is injective, even after extending the residue
field. Thus $\vv(f_\infty)=0$, since $E_\infty$ is a unit.
\end{proof}

To describe the domains of convergence of Katz expansions, we use the Hodge height.

\begin{definition}\label{definition_hodge}
For a geometric point $x$ of the rigid generic fibre of $\Xa_0(L)$, the \emph{Hodge height} of $x$ is
\[
\operatorname{Hdg}(x) = \min\{1,\vv(E(x))\},
\]
where $E$ is evaluated in an integral differential frame. For rational $0\le c<1$, set
\[
X(c) = \{x:\operatorname{Hdg}(x)\le c\}.
\]
\end{definition}

The Hodge height is independent of the choice of frame and of the lift of the Hasse invariant. The domain $X(0)$ is the ordinary locus, and for $c>0$ the domains $X(c)$ are strict neighbourhoods of $X(0)$.

Recall that an overconvergent modular form of weight $v$ is a section of $\omega^v$ on $X(c)$ for some $c>0$. For the rigid analytic interpretation of overconvergent
modular forms, see Coleman \cite[\S\S1--2]{coleman1996classical}. Here we consider more generally sections of $\Lc=\omega^v(-D)$, allowing prescribed orders at the cusps. We write $\|\cdot\|_c$ for the supremum norm on $X(c)$ with respect to integral frames of $\Lc$. At a cusp $\aaC$, this amounts to dividing the local expansion by $q_{\aaC}^{m_{\aaC}}$ before taking the norm.

We shall use the following version of Katz's expansion theorem \cite[Theorem~2.5.1 and Proposition~2.6.2]{katz1973padic}, with $\omega^v$ replaced by $\omega^v(-D)$.

\begin{proposition}\label{proposition_katz}
Suppose that $H^1(\Xa_0(L)_{\kk},\Lc(n))=0$ for every $n\ge0$. Let $0<c<1$ be rational. The sections of $\Lc$ on $X(c)$ over $K'$ are precisely the Katz expansions
\[
f=\sum_{n\ge0}\frac{b_n}{E^n},
\]
with $\vv(b_n)-nc\longrightarrow+\infty$. The expansion is unique, and
\begin{equation}\label{equation_katz-norm}
\|f\|_c=\max_{n\ge0}p^{nc-\vv(b_n)}.
\end{equation}
Restriction to $X(c')$ for $0<c'<c$ leaves the coefficients $b_n$ unchanged.
\end{proposition}
\begin{proof}
After a finite Galois extension of $K'$, choose $\xi$ with $\vv(\xi)=c$. Following \cite[\S2.9]{katz1973padic}, we use the formal model $EY=\xi$ in the total space of $\omega^{1-p}$ and pull back $\Lc$ to this model. This model is flat with reduced special fibre $\A Y=0$, since $\A$ has only simple zeros by Igusa's theorem \cite{igusa1958class}.

We use bars to denote reduction modulo the maximal ideal. The degree-zero part of the space of sections on the special fibre is $\overline W_0$. For $n>0$, the relation $\A Y=0$
identifies the coefficients of $Y^n$ with
\[
H^0\!\left(\overline{\Xa}_0(L),
\overline{\Lc(n)}/\A\overline{\Lc(n-1)}\right)
\simeq
\overline{\Cc(n)}/\A\overline{\Cc(n-1)}
\simeq \overline W_n,
\]
where the first isomorphism follows from the vanishing of $H^1$ and cohomology and base change.

By \cite[Lemma~3.11.5]{katz1973padic}, applied in local frames, the integral sections form the unit ball. A section with nonzero reduction has norm one, since it is nonzero at some smooth geometric point of the special fibre, which lifts. Thus, by \cite[\S1, Lemma~1]{serre1962endomorphismes}, the sections $Y^n b$, with $b$ running through an $R$-basis of each $W_n$, form an orthonormal basis. Hence there is a unique sequence $(a_n)$ with $\vv(a_n)\to+\infty$ such that
\[
f=\sum_{n\ge0}a_nY^n,\qquad
\|f\|_c=\max_{n\ge0}p^{-\vv(a_n)}.
\]
Substituting $Y=\xi/E$ and $b_n=\xi^na_n$ proves the assertions. Uniqueness gives descent to $K'$ and compatibility with restriction.
\end{proof}

\subsection{The canonical subgroup}

Let $A$ represent a geometric point of $X(c)$ away from the cusps, and put $h=\operatorname{Hdg}(A)$. For each of the $p+1$ subgroups $D\subset A[p]$ of order $p$, let $\pi_D\colon A\to A/D$ be the quotient isogeny. We suppress the tame cyclic subgroup, which we transport by $\pi_D$.

Take integral generators $\omega_A$ and $\omega_{A/D}$ of the invariant differentials and write
$\pi_D^*\omega_{A/D}=u_D\,\omega_A$.
We define the degree of $D$ by $\deg D\coloneqq\vv(u_D)$. This is independent of the choice of generators. In these integral frames, pullback in weight $v\in\Z$ adds $v\deg D$ to the valuation.

We recall Lubin's description of the canonical subgroup and the quotient heights \cite[Theorems~3.1 and~3.10.7]{katz1973padic}. For the degree formulas, see Pilloni \cite[Appendix~A.2, Example~4]{pilloni2011prolongement}.

\begin{theorem}\label{theorem_canonical}
For $0\le c<p/(p+1)$ the canonical subgroup $D_{\rm can}$ of order $p$ exists over $X(c)$. At a point of height $h$ as above,
\[
\deg D_{\rm can}=1-h,\qquad \deg D=h/p\quad(D\ne D_{\rm can}).
\]
The quotient heights in the ranges we need are
\[
\begin{aligned}
\operatorname{Hdg}(A/D_{\rm can})&=ph
&&\text{if }h<1/(p+1),\\
\operatorname{Hdg}(A/D)&=h/p
&&\text{if }D\ne D_{\rm can}\text{ and }h<p/(p+1).
\end{aligned}
\]
\end{theorem}

Since $1-h>h/p$, the canonical subgroup is the unique subgroup of order $p$ of largest degree. If $D\ne D_{\rm can}$, the dual isogeny has kernel $A[p]/D$ of degree $1-h/p$, since its composite with $\pi_D$ is multiplication by $p$. Thus $A[p]/D$ is the canonical subgroup of $A/D$.

Fix a rational $0<\alpha<1/(p+1)$. The canonical quotient takes $X(\alpha)$ into $X(p\alpha)$. For a section $f$ of integral weight $v$ on $X(p\alpha)$, define $V_p f$ on $X(\alpha)$ by
\[
(V_p f)(A) = p^{-v}\pi_{D_{\rm can}}^* f(A/D_{\rm can}).
\]
\phantomsection\label{index_vp}%
On the Tate curve the canonical subgroup is $\mu_p$, and the quotient map $z\mapsto z^p$ pulls $\dd z/z$ back to $p\,\dd z/z$. Thus the factor $p^{-v}$ gives $(V_p f)(q)=f(q^p)$ at infinity. At a point of height $h\le\alpha$ we have
\[
\vv((V_p f)(A))=\vv(f(A/D_{\rm can}))+v(1-h)-v=\vv(f(A/D_{\rm can}))-vh.
\]
In particular, $\vv((V_p E)(A))=ph-(p-1)h=h$.

If $A$ lies in $X(p\alpha)$ away from the cusps, its $p$ noncanonical quotients lie in $X(\alpha)$. For a section $f$ of integral weight $v$ on $X(\alpha)$, each of these pullbacks satisfies
\[
\vv\bigl(\pi_D^* f(A/D)\bigr)=\vv(f(A/D))+vh/p.
\]

\subsection{\texorpdfstring{$p$}{p}-adic Banach spaces}\label{section_spectral}

We recall some results of Serre \cite[\S\S1--3]{serre1962endomorphismes} on $p$-adic Banach spaces. For a finite or countably infinite index set $I$, let
\[
c_0(I,K) = \{(x_i)_{i\in I}:x_i\in K,\ x_i\to0\},
\qquad \|x\| = \sup_i|x_i|_p.
\]
Here $x_i\to0$ means that for every $\epsilon>0$ only finitely many $i$ satisfy $|x_i|_p\ge\epsilon$. We call a Banach space over $K$ isometrically isomorphic to some $c_0(I,K)$ a \emph{$c_0$-space}.  The coordinate vectors $e_i$ form an \emph{orthonormal basis} in the sense that every $x$ has a unique convergent expansion
$x=\sum_i x_i e_i$ with $\|x\|=\sup_i|x_i|_p$. For example, the orthonormal basis constructed in the proof of Proposition~\ref{proposition_katz} identifies the space of sections of $\Lc$ on $X(c)$, after a finite scalar extension if necessary, isometrically with a $c_0$-space.  The results below hold over any finite extension of $\Q_p$.

Let $\BB$ be a $c_0$-space over $K$ with an orthonormal basis $(e_i)_{i\in I}$. For a bounded linear operator $S$ on $\BB$, write $Se_j=\sum_i s_{ij}e_i$. Its operator norm is $\|S\|=\sup_{i,j}|s_{ij}|_p$. The operator $S$ is \emph{completely continuous} if it is a limit of bounded finite-rank operators in this norm. By Serre \cite[\S3, Corollary to Proposition~4]{serre1962endomorphismes}, this is equivalent to
\[
\sup_j |s_{ij}|_p\longrightarrow0\qquad(i\to\infty).
\]
After indexing the basis by consecutive positive integers, write $S_m=(s_{ij})_{1\le i,j\le m}$ for the leading principal submatrix of $S$. If $\BB$ is finite-dimensional, we take $S_m=S$ for $m\ge\dim\BB$.

\begin{theorem}[{Serre \cite[\S\S5--7, Propositions~7--8 and~10--12]{serre1962endomorphismes}}]\label{theorem_serre}
Let $S$ be completely continuous on $\BB$ and let $Z$ be an indeterminate.
All discs and zeros are considered in $\overline{\Q}_p$.
\begin{enumerate}
\item The \emph{Fredholm determinant}
\[
D_S(Z) = \det(1-ZS)=\lim_{m\to\infty}\det(1-ZS_m)=\sum_{k\ge0}c_kZ^k
\]
is an entire power series over $K$, independent of the orthonormal basis. Its constant term is $1$, and $(-1)^kc_k$ is the sum of the principal minors of order $k$. If completely continuous operators converge to $S$ in operator norm, their Fredholm determinants converge to $D_S$ uniformly on every bounded disc.
\item The operator-valued power series
\[
D_S(Z)(1-ZS)^{-1}=D_S(Z)\sum_{b\ge0}S^bZ^b
\]
is entire. Thus the series for $(1-ZS)^{-1}$ converges on every disc about zero on which $D_S$ has no zeros.
\item For $a\ne0$ in a finite extension of $K$, $D_S(a)=0$ if and only if $a^{-1}$ is an eigenvalue of $S$ after scalar extension. If $a$ is a zero of order $d$, the space decomposes uniquely as a topological direct sum of two closed $S$-invariant subspaces. On the first, $1-aS$ is nilpotent, and on the second it is invertible. The first is the generalized eigenspace for $a^{-1}$
and has dimension $d$.
\end{enumerate}
\end{theorem}

\begin{definition}\label{definition_slope}
Let $S$ be a completely continuous operator on $\BB$. The \emph{slope} of a nonzero eigenvalue $\lambda$ of $S$ is $\vv(\lambda)$. Following Coleman \cite[\S6]{coleman1996classical},
the \emph{slope-$\alpha$ subspace} is the sum, after scalar extension, of the generalized eigenspaces corresponding to eigenvalues of slope $\alpha$.

For each nonzero eigenvalue $\lambda$, the decomposition in Theorem~\ref{theorem_serre}\textup{(3)} with $a=\lambda^{-1}$ defines a projection onto the generalized eigenspace for $\lambda$ along the second summand. We denote by $P_\alpha$ the sum of these projections over all eigenvalues of slope $\alpha$ and set
\[
P_{\le h} = \sum_{\alpha\le h}P_\alpha
\quad(h\in\mathbb R),\qquad
\NN_S \coloneqq \bigcap_\alpha\ker P_\alpha.
\]
\end{definition}

There are only finitely many eigenvalues of slope at most $h$, since their reciprocals are zeros of $D_S$ in $|Z|_p\le p^h$. By uniqueness of the decompositions in Theorem~\ref{theorem_serre} and Galois invariance, each $P_\alpha$ is a bounded projection
defined over $K$ and commuting with $S$. In particular, $\NN_S$ is a closed $S$-invariant subspace of $\BB$.

Let $Y$ be a closed subspace of $\BB$. Extend a basis of the reduction of its unit ball modulo a uniformizer to a basis of the corresponding reduction for $\BB$. Lifting the original vectors in $Y$ and the others in $\BB$ gives an orthonormal basis of $\BB$ extending one of $Y$ by Serre's criterion \cite[\S1, Lemma~1]{serre1962endomorphismes}. The associated coordinate projection $P:\BB\to Y$ has norm at most one. If $S$ is completely continuous and preserves $Y$, then $S|_Y$ is completely continuous as well, since any finite-rank approximations $T_n\to S$ in operator norm give $(PT_n)|_Y\to S|_Y$.

\begin{lemma}\label{lemma_spectral-decay}
Let $S$ be a completely continuous operator on $\BB$. Then
\begin{equation}\label{equation_detone}
\det(1-ZS\mid\NN_S)=1.
\end{equation}
Let $Y$ be a closed $S$-invariant subspace of $\BB$ and $h\in\mathbb R$. If every nonzero eigenvalue of $S|_Y$ after scalar extension has slope greater than $h$, then
\[
p^{hb}\|S^b|_Y\|\longrightarrow0\qquad(b\to\infty).
\]
In particular, for every real $h$, the estimate holds for $Y=\ker P_{\le h}$ and hence also for $Y=\NN_S$.
\end{lemma}
\begin{proof}
Every eigenvector of slope $\alpha$ is fixed by $P_\alpha$. Hence $S|_{\NN_S}$ has no nonzero eigenvalues even after scalar extension. By Theorem~\ref{theorem_serre}, its Fredholm determinant has no zeros. Since its constant term is $1$, \eqref{equation_detone} follows from the Newton polygon theorem.

Since there are only finitely many slopes below any given bound, Theorem~\ref{theorem_serre} shows that the series $\sum_{b\ge0}Z^b(S|_Y)^b$ has radius of convergence strictly greater than $p^h$. Thus $p^{hb}\|S^b|_Y\|\to0$.
\end{proof}

We next consider the growth of an orbit under a completely continuous operator. On a single slope subspace a suitable power of the operator, after normalization, preserves any given ultrametric norm.

\begin{lemma}\label{lemma_unit-isometry}
Let $W$ be a finite-dimensional vector space over a finite extension $K$ of $\Q_p$, endowed with an ultrametric norm. If all eigenvalues of $T\in\operatorname{End}_K(W)$ are units, then some positive power of $T$ is an isometry.
\end{lemma}
\begin{proof}
Let $R$ be the ring of integers of $K$. Since the characteristic polynomial of $T$ lies in $R[X]$ and has unit constant term, the Cayley--Hamilton theorem shows that $M=R[T]M_0$ is a lattice with $TM=M$ for any
lattice $M_0$ in $W$. By compactness of $\mathrm{GL}_R(M)$, some positive power
$T^P$ satisfies $\|T^P-1\|<1$, which means $\|T^Px\|=\|x\|$ for every $x\in W$.
\end{proof}

We shall measure the size of the iterates after applying a bounded injective linear map. In Sections~\ref{section_linear-bound} and~\ref{section_det-reduction} this map will be given by Fourier expansion.

\begin{lemma}\label{lemma_orbit}
Let $S$ be a completely continuous operator on a $c_0$-space $\BB$ over a finite extension $K$ of $\Q_p$. Let $J:\BB\to\mathcal V$ be a bounded injective linear map into a $K$-space with an ultrametric norm. Write $v(y)=-\log_p\|y\|$ on $\mathcal V$, with $v(0)=+\infty$. For $x\in\BB$ the following assertions hold.
\begin{enumerate}
\item If $x\in\NN_S$, then
\[
\lim_{b\to\infty}\frac{v(JS^b x)}{b}=+\infty.
\]
\item Otherwise, let $\alpha$ be the least slope with $P_\alpha x\ne0$. There exists an integer $L\ge1$ with $L\alpha\in\Z$ such that
\[
v(JS^{b+L}x)=v(JS^b x)+L\alpha
\qquad\text{for all sufficiently large }b.
\]
\end{enumerate}
\end{lemma}
\begin{proof}
\textup{(1)} By Lemma~\ref{lemma_spectral-decay} and boundedness of $J$, we have $p^{hb}\|JS^b x\|\to0$ for every $h>0$.

\textup{(2)} Write $x=y+z$, where $y=P_\alpha x\ne0$ and $z\in\ker P_{\le\alpha}$. Choose $m\ge1$ with $m\alpha\in\Z$. Applying Lemma~\ref{lemma_unit-isometry} to $p^{-m\alpha}S^m$ on $P_\alpha\BB$ with the norm $u\mapsto\|Ju\|$, we obtain a positive multiple $L$ of $m$ such that
\[
\|JS^{b+L}y\|=p^{-L\alpha}\|JS^by\|\qquad(b\ge0).
\]
Since $S$ is invertible on $P_\alpha\BB$, the sequence $p^{b\alpha}\|JS^by\|$ is positive and periodic. On the other hand, $p^{b\alpha}\|JS^bz\|\to0$ by Lemma~\ref{lemma_spectral-decay}. Thus $\|JS^bx\|=\|JS^by\|$ for all sufficiently large $b$.
\end{proof}

The first alternative in Lemma~\ref{lemma_orbit} can occur even when $S$ is injective. For example, define $S$ on $c_0(\Z_{\ge1},K)$ by $Se_i=p^i e_{i+1}$. This operator is completely continuous, and $D_S(Z)=1$ since every leading principal submatrix is strictly triangular. Yet
\[
S^b e_1=p^{b(b+1)/2}e_{b+1}
\]
is nonzero for every $b\ge0$.

\subsection{Partial modular symbols}\label{section_partial-symbols}

To compare Hecke operators in different weights in Section~\ref{section_classical}, we shall use a fixed set of divisors on which the values of a modular symbol can be prescribed freely. We obtain such a set by restricting the choice of cusps.

Let $G$ be a subgroup of finite index in $\mathrm{PSL}_2(\Z)$ and $C$ a nonempty $G$-invariant subset of $\mathbb P^1(\Q)$. We write $\Delta_C^0$ for the group of integral divisors of degree zero supported on $C$, with right action $D|\gamma=\gamma^{-1}D$. For a right $\Z[G]$-module $V$, a \emph{partial modular symbol} on $C$ with values in $V$ is a $G$-equivariant homomorphism $\Delta_C^0\to V$ \cite[Definition~2.1]{bellaiche2015padic}. When $C=\mathbb P^1(\Q)$, we call such homomorphisms \emph{full modular symbols}.

The following proposition answers a question of Diao and Yao \cite[Question~2.11]{diao2023halo}. We give a direct proof that exhibits a basis.

\begin{proposition}\label{proposition_partial-free}
Suppose that $G$ is torsion-free and $C\ne\mathbb P^1(\Q)$. Then $\Delta_C^0$ is a free right $\Z[G]$-module of rank $[\mathrm{PSL}_2(\Z):G]/6$.
\end{proposition}
\begin{proof}
Let $g$ and $c$ be the genus and the number of cusps of $G\backslash\mathbb H$. For suitable representatives $x_1,\ldots,x_c$ of the cusp orbits, $G$ has the standard
presentation
\[
G=\left\langle a_1,b_1,\ldots,a_g,b_g,u_1,\ldots,u_c
 \ \middle|\ \prod_{j=1}^g[a_j,b_j]\,u_1\cdots u_c=1\right\rangle,
\]
where $u_i$ generates the stabilizer of $x_i$. We may assume that $x_1,\ldots,x_m$ represent the orbits in $C$. Since $m<c$, we can eliminate $u_c$ from the single relation and obtain a free basis $X$ of $G$ containing $u_1,\ldots,u_m$.

The map $F=\bigoplus_{i=1}^m e_i\Z[G]\to\Z[C]$ defined by $e_i\mapsto[x_i]$ is surjective. Since the orbit of $x_i$ is isomorphic to $\langle u_i\rangle\backslash G$ as a right $G$-set, the kernel is generated by $e_i(u_i-1)$ for $1\le i\le m$. Thus $\Delta_C^0$ is the quotient of the kernel of the total augmentation $F\to\Z$ by these relations.

By the boundary map of the Cayley tree of $G$, the augmentation ideal of $\Z[G]$ is free as a right $\Z[G]$-module with basis $\{\gamma-1:\gamma\in X\}$. It follows that the kernel of the total augmentation has basis
\[
e_i-e_1\quad(2\le i\le m),\qquad
e_1(\gamma-1)\quad(\gamma\in X).
\]
For $1\le i\le m$ we may replace $e_1(u_i-1)$ in this basis by
\[
e_i(u_i-1)=e_1(u_i-1)+(e_i-e_1)(u_i-1).
\]
The relations now form part of the basis, so the divisors
\[
[x_i]-[x_1]\quad(2\le i\le m),\qquad
[x_1]|\gamma-[x_1]\quad(\gamma\in X\setminus\{u_1,\ldots,u_m\})
\]
form a basis of $\Delta_C^0$. Its cardinality is $(m-1)+|X|-m=2g+c-2$, which equals $[\mathrm{PSL}_2(\Z):G]/6$ by the hyperbolic area formula.
\end{proof}

\subsection{Endomorphisms of \texorpdfstring{$p$}{p}-adic modules}\label{section_module-endomorphisms}

We adapt Hida's construction of the ordinary projector \cite[\S4, (4.3)]{hida1985padic}. We apply it first to the alternating trace in Section~\ref{section_recurrences} and then to normalized powers of its restrictions in Section~\ref{section_positive-slopes}.

\begin{lemma}\label{lemma_ordinary-projector}
Let $T$ be an endomorphism of a $p$-adically complete and separated torsion-free $R$-module $M$. Suppose that $\bar T$ has finite image on $\bar M=M/pM$. Then
\[
e_T \coloneqq \lim_{n\to\infty}T^{n!}
\]
exists uniformly on $M$ and is a projection commuting with every endomorphism that commutes with $T$. Moreover, $e_{T^a}=e_T$ for every $a\ge1$.

Write $M_{\rm ord} = e_TM$ and $M' = (1-e_T)M$. The module $M_{\rm ord}$ is finite free over $R$ and reduces to the stable image of $\bar T$. The operator $T$ acts invertibly on $M_{\rm ord}$. If $\bar T^d\bar M=\bar T^{d+1}\bar M$, then $T^dM'\subseteq pM'$.
\end{lemma}
\begin{proof}
Choose a finite set $A\subset M$ with $TM\subseteq A+pM$. Iterating this inclusion, we obtain
\[
T^sM\subseteq\sum_{j=0}^{s-1}p^jT^{s-1-j}A+p^sM\qquad(s\ge1).
\]
On $M/p^sM$ the image of $T^s$ is finite, so the images of the powers of $T$ stabilize. Since $T$ has finite order on the stable image, both $T^{n!}$ and $(T^a)^{n!}$ eventually equal the projection onto it along the stable kernel. Completeness and separatedness give the asserted uniform limit.

Taking $s=1$ identifies $M_{\rm ord}/pM_{\rm ord}$ with the stable image of $\bar T$ and gives $\bar T^d(1-\bar e_T)=0$ under the stated hypothesis. The topological Nakayama lemma shows that $M_{\rm ord}$ is finitely generated, hence finite free. Since $T$ is invertible on its reduction, it is invertible on $M_{\rm ord}$.
\end{proof}

We identify the reductions of $M_{\rm ord}$ and $M'$ with subspaces of $\bar M$. Let $W\subseteq\bar M$ be $\bar T$-stable and set $\Theta=\bar T|_W$. If $\Theta^jW=\Theta^{j+1}W$, then the restriction of $\bar e_T$ to $W$ is the projection onto $\Theta^jW$ along $\ker\Theta^j$. Thus
\begin{equation}\label{equation_projector-restriction}
W\cap\overline{M_{\rm ord}}=\bar e_T W=\Theta^j W,\qquad
W\cap\overline{M'}=\ker\Theta^j .
\end{equation}

Suppose now that $S$ is an endomorphism of $M$ commuting with $T$ and that a submodule $Z$ of $M$ satisfies
\[
TZ\subseteq SM\subseteq Z.
\]
Applying $e_T$ to these inclusions, we obtain
\[
T e_TZ\subseteq SM_{\rm ord}\subseteq e_TZ.
\]
Since $T$ acts invertibly on $M_{\rm ord}$ and commutes with $S$, we have
\begin{equation}\label{equation_projector-entry}
e_TZ=SM_{\rm ord}.
\end{equation}

We shall use two elementary estimates. Suppose that $T^dM'\subseteq pM'$ and that $T^a x\in pM'$ for some $x\in M'$ and $a\ge0$. It follows by iteration that for every $s\ge1$,
\begin{equation}\label{equation_module-decay}
T^{a+d(s-1)}x\in p^sM'.
\end{equation}
If $T$ is an endomorphism of an $R$-module such that $T^L\equiv1\pmod p$, then for every $s\ge1$, 
\begin{equation}\label{equation_module-period}
T^{Lp^{s-1}}\equiv1\pmod{p^s},
\end{equation}
by the binomial theorem.

\phantomsection\label{index_orders}%
For a finite free $R$-module $M$ and an endomorphism $D$ of $M$, define
\[
v_M(x) = \sup\{j\ge0:x\in p^jM\},\qquad
\ord_D(x) = \sup\{j\ge0:x\in D^jM\},
\]
where $j$ ranges over the integers and both orders are $+\infty$ at zero. If $D^qM=pM$, the filtration by the images of $D^j$ refines the $p$-adic filtration.

\begin{lemma}\label{lemma_lattice-filtration}
Let $M$ be a finite free $R$-module and $D$ an endomorphism such that $D^qM=pM$ for some $q\ge1$. Then for every $x\in M$ and $n\ge0$ we have
\[
v_M(D^nx)=\left\lfloor\frac{n+\ord_D(x)}{q}\right\rfloor.
\]
On $\bar M=M/pM$ we have $\ker\bar D^j=\bar D^{q-j}\bar M$ for $0\le j\le q$. Every Jordan block of $\bar D$ has length $q$, and $\rank_R M=q\dim_{\kk}\ker\bar D$.
\end{lemma}
\begin{proof}
Since $D^qM=pM$, the operator $D$ is invertible on $M[1/p]$. Thus $\ord_D(Dx)=\ord_D(x)+1$, and the first assertion follows from $D^{qs}M=p^sM$. For $0\le j\le q$, we have $D^jx\in pM$ precisely when $x\in D^{q-j}M$, which proves the kernel formula. Since $\bar D^q=0$ and $\ker\bar D=\im\bar D^{q-1}$, every Jordan block has length $q$.
\end{proof}

For $\mu>1$ the relation $S^qC=p^\mu C$ alone need not determine the valuations of the intermediate iterates. Under the following bounds we can apply Lemma~\ref{lemma_lattice-filtration} to a normalized power of $S$.

\begin{corollary}\label{corollary_rational-filtration}
Let $S$ be an endomorphism of a finite free $R$-module $C$. Let $h=\mu/q\ge0$ be in lowest terms, with $q\ge1$. Suppose that
\[
S^qC=p^\mu C,\qquad S^nC\subseteq p^{\lfloor nh\rfloor}C\quad(1\le n<q).
\]
Let $r,c$ be the unique integers satisfying
\begin{equation}\label{equation_slope-residue}
1\le r\le q,\qquad \mu r+1=q(c+1).
\end{equation}
The map $D=p^{c+1-\mu}S^{q-r}$ preserves $C$ and satisfies $D^qC=pC$. For $y\in C$ and $n\ge0$ we have
\begin{equation}\label{equation_rational-order}
v_C(S^ny)=\left\lfloor\frac{\mu n+\ord_D(y)}q\right\rfloor.
\end{equation}
On reduction modulo $p$ we have
\begin{equation}\label{equation_rational-kernel}
\ker\bar D=\overline{p^{-c}S^rC},\qquad
\rank_R C=q\dim_{\kk}\ker\bar D ,
\end{equation}
where the bar on a submodule denotes its image in $C/pC$. If $2\mu\le q$, then $\ker\bar S\subseteq\im\bar S$.
\end{corollary}
\begin{proof}
The operator $T=p^{-\mu}S^q$ is an automorphism of $C$. Since $(q-r)h=\mu-c-1+1/q$, the bound on $S^{q-r}C$ shows that $D$ preserves $C$. By \eqref{equation_slope-residue},
\[
D^q=pT^{q-r},\qquad S=D^\mu T^{c+1-\mu}.
\]
Since $T$ commutes with $D$ and maps each $D^jC$ onto itself, we have $\ord_D(S^ny)=\mu n+\ord_D(y)$. Now \eqref{equation_rational-order} follows from Lemma~\ref{lemma_lattice-filtration}. Also, $D(p^{-c}S^r)=pT$, so $p^{-c}S^rC=D^{q-1}C$. The kernel and rank formulas of the same lemma give \eqref{equation_rational-kernel}. Finally, if $2\mu\le q$, then
\[
\ker\bar S=\bar D^{q-\mu}\bar C\subseteq\bar D^\mu\bar C=\im\bar S .
\]
\end{proof}

\section{The alternating trace and its lattices}\label{section_extraction}

In this section, we construct an operator $S$ at level $M$ whose two components represent the successive applications of $U$ at even and odd depths. Its matrix in Katz expansions controls both the integrality of the iterates and the decay of the higher
coordinates. The first property gives the finite-dimensional reduction used in Section~\ref{section_recurrences}. The second gives the complete continuity needed to apply Lemma~\ref{lemma_orbit} to $S$.

\subsection{Interpolation at the cusps}\label{section_interpolation}

The auxiliary weights $u_0,u_1$ of Section~\ref{section_main-results} are characterized by
\begin{equation}\label{equation_weights}
4\le u_0,u_1<p+3,\qquad u_0\equiv w+\epsilon\frac{p-1}{2},\quad u_1\equiv pu_0\pmod{(p-1)\Z}.
\end{equation}
Thus $u_i\equiv p^iw+\epsilon(p-1)/2\pmod{(p-1)\Z}$ for $i=0,1$. Since $(-1)^{w+k}=\chi(-1)$, we have $u_i+p^ik\in2\Z$ for both $i$.
Multiplication by $g^{p^i}$ takes a form $f$ of weight $u_i$ and multiplier $\nu^{p^i}$ to a form of trivial character and even integral weight
$K_i=u_i+p^ik$.
At each cusp $\aaC$ we have
\[
\ord_{\aaC}(g^{p^i}f)=p^i\rho_{\aaC}+\ord_{\aaC}f.
\]
\phantomsection\label{index_cusp}%
Since the order on the left is integral, $f$ is holomorphic at $\aaC$ if and only if
\[
\ord_{\aaC}(g^{p^i}f)\ge D_{i,\aaC} \coloneqq \lceil p^i\rho_{\aaC}\rceil.
\]
For $f$ to vanish at $\aaC$ we require $\ord_{\aaC}(g^{p^i}f)>p^i\rho_{\aaC}$. The two conditions differ only when $\rho_{\aaC}\in\Z$, since $\rho_{\aaC}\in\tfrac1{24}\Z$ and $p\nmid24$.

\phantomsection\label{index_bundle}%
For $n\ge0$, define
\[
\Lc_i(n) = \omega^{K_i+n(p-1)} \Bigl(-\sum_{\aaC}D_{i,\aaC}[\aaC]\Bigr),\qquad
\Cc_i(n) = H^0(\Xa_0(M),\Lc_i(n)).
\]
In terms of classical modular forms, we have
\[
\Cc_i(n)=g^{p^i}M_{u_i+n(p-1)}(\Gamma_0(M),\nu^{p^i};R).
\]

\begin{lemma}\label{lemma_lift}
For $n\ge0$, the bundle $\Lc_i(n)$ has vanishing $H^1$ on both geometric fibres, and formation of $\Cc_i(n)$ commutes with reduction modulo every $p^s$. These assertions remain valid if we replace $D_{i,\aaC}$ at each cusp by any integer $m_{\aaC}\le 1+\lfloor p^i\rho_{\aaC}\rfloor$.

In weight $K_i$ we may prescribe independently at all cusps the coefficients in $R$ of $q_{\aaC}^j$ for $m_{\aaC}\le j\le\lfloor p^i\rho_{\aaC}\rfloor$, with no terms below $m_{\aaC}$.
\end{lemma}
\begin{proof}
By Serre duality \eqref{equation_duality}, the dual of $H^1$ on either geometric fibre consists of forms $h$ of weight $2-K_i-n(p-1)$ satisfying
\[
\ord_{\aaC}h\ge 1-m_{\aaC}\ge-\lfloor p^i\rho_{\aaC}\rfloor
\]
at every cusp. Thus $(hg^{p^i})^{24}$ is holomorphic of weight $24(2-u_i-n(p-1))<0$, so $h=0$. The assertion on reduction follows from cohomology and base change.

For $n=0$, the vanishing of $H^1$ with the bounds $1+\lfloor p^i\rho_{\aaC}\rfloor$ gives the required surjectivity by the long exact sequence in cohomology.
\end{proof}

For $v\in\tfrac12\Z$ with $v>2$ and $v+p^i k\in2\Z$, the same argument applies with $v$ in place of $u_i$. On $S_{v+p^i k}(\Gamma_0(M);R)$ the map recording the coefficients of $q_{\aaC}^j$ for $1\le j\le\lfloor p^i\rho_{\aaC}\rfloor$ at every cusp is surjective. By the same order calculation, its kernel is $g^{p^i}S_v(\Gamma_0(M),\nu^{p^i};R)$. Consequently
\begin{equation}\label{equation_dim}
\dim S_v(\Gamma_0(M),\nu^{p^i})=\dim S_{v+p^i k}(\Gamma_0(M))-\sum_{\aaC}\lfloor p^i\rho_{\aaC}\rfloor .
\end{equation}

By Lemma~\ref{lemma_katz-splitting} we may choose free complements
\begin{equation}\label{equation_split}
W_{i,0}=\Cc_i(0),\qquad \Cc_i(n)=E\Cc_i(n-1)\oplus W_{i,n}\quad(n>0).
\end{equation}
For $n>0$ we choose $W_{i,n}$ so that $g^{-p^i}W_{i,n}$ consists of cusp forms. Indeed, taking $m_{\aaC}=D_{i,\aaC}$ in Lemma~\ref{lemma_lift}, we can prescribe the constant terms of $g^{-p^i}b$ for $b\in\Cc_i(0)$ at all cusps with $\rho_{\aaC}\in\Z$. At the other cusps these constants vanish automatically. Since $E$ has constant term $1$ at every cusp, we can subtract from each basis element of the complement a suitable $E^n b$ to make all constant terms vanish after division by $g^{p^i}$.

By Lemma~\ref{lemma_lift} and Proposition~\ref{proposition_katz}, every section of $\Lc_i(0)$ on $X(c)$, for rational $0<c<1$, has a unique expansion
\begin{equation}\label{equation_katz}
\sum_{n\ge0} \frac{b_n}{E^n},\qquad b_n\in W_{i,n}\otimes_R K,
\end{equation}
with $\lim_n\bigl(\vv(b_n)-nc\bigr)=+\infty$. The same holds after scalar extension, and the coordinate maps are continuous by \eqref{equation_katz-norm}. After division by $g^{p^i}$, the constant terms at the cusps come entirely from $b_0$.

\subsection{The alternating trace}\label{section_trace}
The aim in this subsection is to realize successive applications of $U_p$ by two alternating trace operators at level $M$ and to describe their action on Fourier expansions at every cusp. The interpretation of Atkin's $U_p$-operator as a normalized trace along the canonical lift of Frobenius goes back to Katz \cite[\S3.11]{katz1973padic}. For modular forms of integral weight, see also Coleman \cite[\S3]{coleman1996classical}. In half-integral weight, Ramsey \cite[\S5]{ramsey2008half} constructed $U_{p^2}$ by incorporating a suitable factor into the trace.

By allowing the multiplier to alternate, we can treat each application of $U_p$ separately, even in half-integral weight. In this subsection and the next, we allow any integral lift $E$ of the Hasse invariant as in Section~\ref{section_katz} and any choice of complements in \eqref{equation_split}.

Let $i\in\{0,1\}$ and $j=1-i$. For $b\equiv i\pmod2$, Proposition~\ref{proposition_cusp-orders} and $p^2\equiv1\pmod{24}$ show that every Fourier index of $U^bF$ is congruent to $-24p^i\rho_\infty$ modulo $24$. Thus $g^{p^i}U^bF$ involves only integral powers of $q$. To account also for the change from weight $w$ to $u_i$, set
\begin{equation}\label{equation_frame}
A_i \coloneqq E^{z_i}g^{p^i},\qquad z_i = \frac{u_i-w}{p-1}.
\end{equation}
Here $z_0\in\Z+\epsilon/2$ and $z_1\in\tfrac12\Z$. At each cusp we define $E^{z_i}$ by the binomial expansion in $E-1$, which converges since $E\equiv1\pmod p$.

Fix a rational $0<\alpha<1/(p+1)$. In place of the modular functions $L_b$ of Section~\ref{section_method}, we seek, for sufficiently small $\alpha$, sections $X_b$ of weight $K_i$ on $X(\alpha)$, allowing poles at the cusps, with Fourier expansion $A_iU^bF$ at infinity.
From the identity $U((V_p h)f)=h\,Uf$, we have
\[
A_jU^{b+1}F=U\left(\frac{V_p(A_j)}{A_i}\,A_iU^bF\right).
\]
With the classical factors $g(\tau)$ and $g(p\tau)$, this quotient is $\Phi$ for $i=0$ and $1$ for $i=1$.

We need a section $\Phi_i$ of weight $K_j-K_i$ on $X(\alpha)$ whose expansion at infinity is $V_p(A_j)/A_i$. Since $A_i\equiv g(p^i\tau)\pmod p$, we then have $(\Phi_0)_\infty\equiv\Phi$ and $(\Phi_1)_\infty\equiv1\pmod p$. So far we have defined the fractional powers in $A_i$ only at the cusps. To take the required roots on all of $X(\alpha)$, we introduce two functions of weight zero,
\[
G = \frac{E}{V_pE},\qquad
B_{\rm tr} = \frac{E^{24k}V_p(g^{24})}{g^{24p}}.
\]
\begin{lemma}\label{lemma_roots}
The functions $G$ and $B_{\rm tr}$ are units on $X(\alpha)$ and satisfy
\[
\|G-1\|_\alpha<1,\qquad \|B_{\rm tr}-1\|_\alpha<1.
\]
\end{lemma}
\begin{proof}
At a point of Hodge height $c$ away from the cusp discs, we have $\vv(V_p E)=pc-(p-1)c=c$ and $\vv(V_p(g^{24}))=-24kc$. Thus $G$ and $B_{\rm tr}$ have valuation zero. On a Tate disc the canonical quotient raises the parameter to its $p$th power up to a root of unity. It preserves the width and $\rho_{\aaC}$ by the Tate curve calculation in the proof of Lemma~\ref{lemma_cusps}. The orders in $B_{\rm tr}$ cancel and the remaining factors are integral units.

After a finite extension choose $\xi$ with $\vv(\xi)=\alpha$. On the model $EY=\xi$ both functions and their inverses are integral by \cite[Lemma~3.11.5]{katz1973padic},
as in the proof of Proposition~\ref{proposition_katz}. On the irreducible component $Y=0$ both functions reduce to $1$ by their expansions at infinity, since $\bar E(q)=1$ and
$V_p(g^{24})\equiv g^{24p}\bmod p$. On a fine tame cover the remaining components of the geometric special fibre are affine lines over the supersingular points. Each regular unit on such a line is constant, with value determined by its intersection with $Y=0$. Thus both functions reduce to $1$ on the entire reduced special fibre, giving the strict norm bounds.
\end{proof}

\begin{lemma}\label{lemma_trace-factor}
The expression
\begin{equation}\label{equation_kernel}
\Phi_i \coloneqq g^{p^{j+1}-p^i}E^{z_j-z_i-p^j k}B_{\rm tr}^{p^j/24}G^{-z_j}
\end{equation}
defines a section of weight $K_j-K_i$ and trivial character on $X(\alpha)$ with Fourier expansion
\[
(\Phi_i)_\infty=\frac{V_p(A_j)}{A_i}.
\]
\end{lemma}
\begin{proof}
By Lemma~\ref{lemma_roots}, the binomial series defining the fractional powers in \eqref{equation_kernel} converge on $X(\alpha)$. From $u_j-pu_i\in(p-1)\Z$ we have
\[
z_j-z_i-p^jk=\frac{u_j-pu_i}{p-1}+u_i-p^jk\in\Z.
\]
Since $24\mid(p^{j+1}-p^i)$, the remaining factors have trivial character and total weight $K_j-K_i$. Negative powers of $E$ are allowed since $E$ is invertible on $X(\alpha)$. In the expansions at infinity,
\[
V_pE=EG^{-1},\qquad V_pg=g^pE^{-k}B_{\rm tr}^{1/24}.
\]
The second identity follows since both sides have the same $24$th power and reduce to $g^p$ modulo $p$, with $p\nmid24$.
\end{proof}

Let $f$ be a section of weight $K_i$ on $X(\alpha)$, meromorphic at the cusps. For a point $A$ of $X(p\alpha)$ away from the cusps, the $p$ noncanonical quotients $A/D$ lie in $X(\alpha)$ by Theorem~\ref{theorem_canonical}. Define
\begin{equation}\label{equation_trace}
(S_i f)(A) \coloneqq \frac1p\sum_{D\ {\rm noncanonical}}\pi_D^*\bigl((\Phi_i f)(A/D)\bigr).
\end{equation}
The pullback is taken in weight $K_j$, where $j=1-i$. This is the normalized trace along the finite \'etale correspondence of degree $p$ given by the noncanonical subgroups.

For $\gamma\in\mathrm{SL}_2(\Z)$, we write $f_\gamma$ for the Fourier expansion of $f$ at $\aaC=\gamma\infty$ with respect to $\gamma$, and similarly for $A_i$. We let $U$ act on these expansions by the same rule as at infinity, with $q$ replaced by $q_{\aaC}$.
\begin{lemma}\label{lemma_cusps}
The trace $S_i f$ extends meromorphically across the cusps
of $X(p\alpha)$ and satisfies
\begin{equation}\label{equation_trace-infinity}
(S_i f)_\infty=A_jU(f_\infty/A_i).
\end{equation}
More generally, for each $\gamma\in\mathrm{SL}_2(\Z)$ there exist $\gamma'\in\mathrm{SL}_2(\Z)$ and a $24$th root of unity $\epsilon_\gamma$ such that
\[
\frac{(S_i f)_\gamma}{A_{j,\gamma}}=\epsilon_\gamma U\left(\frac{f_{\gamma'}}{A_{i,\gamma'}}\right).
\]
The induced permutation of cusps preserves the widths and the orders of $g$. If $f/A_i$ is holomorphic at every cusp, so is $(S_i f)/A_j$. The same holds for vanishing at
every cusp.
\end{lemma}
\begin{proof}
Choose a full level $L$ divisible by $24M$ and prime to $p$, and work on a component of fixed Weil pairing. At the cusp $\aaC=\gamma\infty$, let $x$ be the local parameter at level $L$, so that
\[
q_{\aaC}^{1/24}=x^{L/(24h_{\aaC})}.
\]
Since $p\nmid L$, the exponent $L/(24h_{\aaC})$ is prime to $p$. For $\gamma=\left(\begin{smallmatrix}a&b\\c&d'\end{smallmatrix}\right)$ the cyclic subgroup on $\operatorname{Tate}(x^L)$ is generated by $(\zeta_L^{d'}x^c)^{L/M}$. The $p$ noncanonical quotients are $\operatorname{Tate}(y^L)$ for $y^p=x$, via the identity on the multiplicative coordinate, with differential factor $1$. The transported subgroup is generated by $(\zeta_L^{d'}y^{pc})^{L/M}$. Thus we may use the same matrix $\gamma'$ on every branch, with
\[
\gamma'\equiv
\begin{pmatrix}1&0\\0&p\end{pmatrix}
\gamma
\begin{pmatrix}1&0\\0&p\end{pmatrix}^{-1}
\pmod L.
\]
This conjugation preserves the upper triangular subgroup modulo $M$ and the translation subgroup at infinity modulo $L$. It induces a permutation of cusps and preserves $(c,M)$, hence also the width and the order of $g$ by Proposition~\ref{proposition_cusp-orders}.

The canonical isogeny back to $\operatorname{Tate}(x^L)$ raises the multiplicative coordinate to the $p$th power. It takes the transported generator to the $p$th power of the original generator and has normalized differential factor $1$. Hence
\[
\Phi_{i,\gamma'}(y)^{24}=\bigl(A_{j,\gamma}(y^p)/A_{i,\gamma'}(y)\bigr)^{24}.
\]
Thus $\Phi_{i,\gamma'}(y)A_{i,\gamma'}(y)/A_{j,\gamma}(y^p)$ is a constant $24$th root of unity $\epsilon_\gamma$ in a single Laurent series ring in $y$, independent of the branch. Since $p\nmid L/(24h_{\aaC})$, averaging over the roots of $y^p=x$ acts on the Fourier indices by $U$.

Taking $\gamma=\gamma'=I$, we obtain \eqref{equation_trace-infinity} from Lemma~\ref{lemma_trace-factor}.
\end{proof}

\begin{definition}\label{definition_alternating-trace}
Restrict $S_0$ and $S_1$ to $X(\alpha)$. On pairs of sections of weights $K_0$ and $K_1$, respectively, meromorphic at the cusps, we define the \emph{alternating trace} by
\begin{equation}\label{equation_alternating-trace}
S \coloneqq \begin{pmatrix}0&S_1\\ S_0&0\end{pmatrix}.
\end{equation}
The associated Fourier maps are
\[
\mathcal E_i x = \frac{x_\infty}{A_i},\qquad
\mathcal E(x_0,x_1) = (\mathcal E_0x_0,\mathcal E_1x_1).
\]
\end{definition}

By \eqref{equation_trace-infinity},
\[
\mathcal E_{1-i}S_i=U\mathcal E_i.
\]
It remains to construct an initial section $X_0$ with $\mathcal E_0X_0=F$. For $b\ge0$, set
\[
c_b=\frac{1}{2}p^{-\max\{a-b,0\}}.
\]
We form the iterates on a common domain $X(\alpha)$ with $\alpha\le c_0$. The construction does not require integrality of the cusp expansions of $F$.

\begin{proposition}\label{proposition_orbit-sections}
There exists a section $X_0$ of weight $K_0$ on $X(c_0)$, meromorphic at the cusps, with the following properties. For $b\ge0$ and $i=b\bmod 2$, identify $X_b= S^bX_0$ with its component in the $i$th summand. Then $X_b$ extends to a section of weight $K_i$ on $X(c_b)$, meromorphic at the cusps, and
\begin{equation}\label{equation_orbit-sections}
X_{b,\infty}=A_iU^bF.
\end{equation}
More generally, for each $\gamma\in\mathrm{SL}_2(\Z)$ we have
\[
\frac{X_{b,\gamma}}{A_{i,\gamma}}=\xi U^bF_{\gamma'}
\]
for some $24$th root of unity $\xi$ and some $\gamma'\in\mathrm{SL}_2(\Z)$ representing a cusp in $\Sigma$. For each $b$, the correspondence $\gamma\infty\mapsto\gamma'\infty$ is a bijection from the
cusps of level $M$ to $\Sigma$ preserving cusp widths.
\end{proposition}

\begin{proof}
We first treat $b=0$. If $a=0$, then $z_0\in\Z$ and $X_0= E^{z_0}gF$ has the required expansions.

Suppose $a>0$. Starting on $X(c_0)$, we take $a$ successive canonical quotients. By Theorem~\ref{theorem_canonical}, the height before each quotient is at most $1/(2p)<1/(p+1)$. The composite has cyclic kernel of order $p^a$. Indeed, after a quotient at height $h$, the kernel of the dual isogeny has degree $h$, whereas the next canonical subgroup has degree $1-ph>h$. If the kernel of the composite so far is cyclic, the image of the original $p$-torsion has order $p$ and equals the kernel of the last dual isogeny. Thus the enlarged kernel does not contain the full $p$-torsion and is still cyclic.

Adjoining this kernel to the subgroup of order $M$ gives a section $\iota\colon X(c_0)\to X_0(N)$ of the forgetful map. On the Tate curve we adjoin $\mu_{p^a}$. For a matrix in $\mathrm{SL}_2(\Z)$ with bottom row $(c,d)$, the subgroup of order $p^a$ is generated by $\zeta_{p^a}^d q^{c/p^a}$, so it is $\mu_{p^a}$ precisely when $p^a\mid c$. Thus $\iota$ identifies the cusps of level $M$ with $\Sigma$, preserving widths since $N/(c^2,N)=M/(c^2,M)$ when $p^a\mid c$.

To remove the character $\chi$, set $f= gC^\epsilon F$. By Section~\ref{section_multipliers}, $f$ has trivial character and even integral weight $w+k+\epsilon(p-1)/2$ on $\Gamma_0(N)$. By Lemma~\ref{lemma_roots} with $g=\eta$, the binomial series about $1$ defines a unit
\[
\Psi=\left(\frac{E^{12}V_p\Delta}{\Delta^p}\right)^{1/24}
\quad\text{on }X(c_0),\qquad \|\Psi-1\|_{c_0}<1.
\]
Since $z_0=\lfloor z_0\rfloor+\epsilon/2$, the section
\[
X_0= E^{\lfloor z_0\rfloor}\Psi^\epsilon\iota^*f
\]
has weight $K_0$, where $\iota^*f$ denotes the pullback of $f$ to $X(c_0)$
along $\iota$.

Given $\gamma\in\mathrm{SL}_2(\Z)$, choose $\gamma'\equiv\gamma\pmod M$ with $\gamma'\equiv I\pmod{p^a}$. Such a lift exists since the reduction map
$\mathrm{SL}_2(\Z)\to\mathrm{SL}_2(\Z/N\Z)$ is surjective. By the transformation law of $C$, we have $C_{\gamma'}=C$. Since $\Delta$ has level one, the canonical quotient on the Tate curve gives $(V_p\Delta)_{\gamma'}=\Delta(q^p)$. Hence
\[
\Psi_{\gamma'}^{24}
=\frac{E_{\gamma'}^{12}\Delta(q^p)}{\Delta(q)^p}
=\left(\frac{E_{\gamma'}^{1/2}}{C}\right)^{24}.
\]
Both roots reduce to $1$ at the cusp and $p\nmid24$, so $\Psi_{\gamma'}=E_{\gamma'}^{1/2}/C$. It follows that $X_{0,\gamma'}=A_{0,\gamma'}F_{\gamma'}$. Replacing $\gamma'$ by $\gamma$ at level $M$ affects $X_0/A_0$ only by a $24$th root of unity, since $g^{24}$ has trivial character. At infinity we take $\gamma=\gamma'=I$.

Finally, $c_{b+1}/p\le c_b$ and $c_{b+1}/p<1/(p+1)$. Restricting $X_b$ to $X(c_{b+1}/p)$ and applying the trace \eqref{equation_trace} gives $X_{b+1}$ on $X(c_{b+1})$. The assertions now follow by induction from Lemma~\ref{lemma_cusps}.
\end{proof}

Under the integrality hypotheses of Section~\ref{section_notation}, the local quotients $X_b/A_i$ have integral expansions at every cusp. A polar term of index $n$ can survive only if $p^b\mid n$, so these expansions have no negative terms for $b>\beta_0$. Their constant terms are those of $F$ at the cusps in $\Sigma$, up to permutation and multiplication by units.

\subsection{A matrix estimate}

Let $i\in\{0,1\}$ and $j=1-i$. For $n\ge0$ and $b_n\in W_{i,n}$, write the Katz expansion
\[
S_i\left(\frac{b_n}{E^n}\right)=\sum_{r\ge0}\frac{c_r}{E^r},\qquad c_r\in W_{j,r}\otimes_R K.
\]
In bases of the $W_{i,n}$ and $W_{j,r}$, the maps $b_n\mapsto c_r$ give the blocks of the matrix of $S_i$. These blocks play the role of the coefficients $c^{(i)}_{r,n}$ in Section~\ref{section_method}.

As in Wan's matrix estimate \cite[p.~457]{wan1998dimension}, we use the fact that $U_p$ maps forms on $X(\alpha)$ to forms on the larger region $X(p\alpha)$. For $S_i$ we must also take into account the factor $\Phi_i$ and the pullback of differentials in weight $K_j$.

\begin{proposition}\label{proposition_matrix}
For all $r,n\ge0$, we have
\begin{equation}\label{equation_matrix}
\vv(c_r)\ge L_j(r,n) \coloneqq \max\left\{0,\ r-1-\left\lfloor\frac{r+n-\ell_j}{p+1}\right\rfloor\right\},
\end{equation}
where
\begin{equation}\label{equation_ell}
\ell_j = \min\{p+1,u_j+z_j-z_i\}.
\end{equation}
The same bound with $n=0$ holds for the Katz numerators of $S_i P-P'$, where $P$ and $P'$ are integral classical weakly holomorphic forms of weights $K_i$ and $K_j$, respectively,
provided that
\[
\ord_{\aaC}(S_i P-P')\ge D_{j,\aaC}
\]
at every cusp $\aaC$.
\end{proposition}

\begin{proof}
Let $f$ be either $S_i(b_n/E^n)$ or $S_i P-P'$, taking $n=0$ in the latter case. By Lemma~\ref{lemma_cusps} and the cusp conditions in the statement, $f$ is a section of $\Lc_j(0)$ on $X(p\alpha)$ with integral Fourier expansion at infinity. By Lemma~\ref{lemma_fourier-norm}, its Katz numerators $c_r$ satisfy $\vv(c_r)\ge0$ for all $r$.

Let $x$ be a point of Hodge height $0<h\le p\alpha$. For each noncanonical subgroup $D$, set $y=x/D$.
Then $\operatorname{Hdg}(y)=\deg D=h/p$ by Theorem~\ref{theorem_canonical}.
By Section~\ref{section_integral-models}, both $g^{24}$ and $\Delta$ have valuation zero at points of positive Hodge height. Clearing poles with a power of $\Delta$ therefore shows that $P$ and $P'$ are integral at such points. By Lemma~\ref{lemma_roots} and \eqref{equation_kernel},
\[
\vv(\Phi_i(y))+K_j\deg D=(z_j-z_i-p^jk+K_j)\frac hp=(u_j+z_j-z_i)\frac hp.
\]
Taking into account the denominator $E^n$ and the factor $1/p$ in \eqref{equation_trace}, we obtain
\[
\vv(f(x))\ge \min\left\{0,(u_j+z_j-z_i-n)\frac hp-1\right\} \ge(\ell_j-n)\frac hp-1.
\]

In integral frames of $\Lc_j(0)$, write
\[
m=\inf_{x\in X(p\alpha)}\vv(f(x))=\min_{r\ge0}\{\vv(c_r)-rp\alpha\},
\]
where the second equality follows from \eqref{equation_katz-norm}. If $m<0$, then for every rational $0<\varepsilon<p\alpha$, we see
\[
\inf_{x\in X(p\alpha-\varepsilon)}\vv(f(x)) \ge\min\{0,m+\varepsilon\}>m.
\]
Thus the infimum $m$ can only be approached as $h\to p\alpha$. The pointwise estimate then gives $m\ge(\ell_j-n)\alpha-1$, which also holds when $m\ge0$. Hence
\[
\vv(c_r)\ge (pr+\ell_j-n)\alpha-1.
\]
The traces agree under restriction, so from Proposition~\ref{proposition_katz} we know that the $c_r$ are independent of $\alpha$. Letting $\alpha$ tend to $1/(p+1)$ from below, we obtain $\vv(c_r)\ge r-1-(r+n-\ell_j)/(p+1)$. Since $K$ is unramified, \eqref{equation_matrix} follows.
\end{proof}

\subsection{The two lattices}\label{section_initial-weight}

We now construct lattices in the two spaces of sections on which $S$ acts. The poles of $F$, its initial weight and the power of $p$ dividing its level may delay the entry of $X_b$ into these lattices. We treat the contributions to $\beta$ in \eqref{equation_delay} separately.

We first remove the terms of negative exponent in the expansions of $X_b/A_i$ at the cusps.

\begin{lemma}\label{lemma_principal-parts}
For each $b\ge0$ with $b\equiv i\pmod2$, there exists an integral classical weakly holomorphic form $Z_b$ of weight $K_i$ on $\Gamma_0(M)$ such that
\[
Y_b= X_b-Z_b,\qquad
\ord_{\aaC}Y_b\ge D_{i,\aaC}
\]
at every cusp $\aaC$. We may take $Z_b=0$ for $b>\beta_0$.

For $j=1-i$, we have
\begin{equation}\label{equation_weak}
Y_{b+1}=S_iY_b+(S_iZ_b-Z_{b+1}),
\end{equation}
where the Katz numerators of $S_iZ_b-Z_{b+1}$ satisfy \eqref{equation_matrix} with $n=0$.
\end{lemma}

\begin{proof}
We first show that the cusp expansions of $X_b$ have coefficients in $R$. Choose lower bounds $m_{\aaC}\le D_{i,\aaC}$ for the orders of $X_b$ at the cusps. By Lemma~\ref{lemma_lift} and Proposition~\ref{proposition_katz}, $X_b$ admits a Katz expansion with these cusp bounds over a finite Galois extension of $K$. Since its Fourier expansion at infinity has coefficients in $R$ by \eqref{equation_orbit-sections}, Lemma~\ref{lemma_fourier-norm} applied to the differences between $X_b$ and its conjugates shows that the numerators are defined over $K$. Applying the same lemma to $X_b$ gives their integrality. The assertion now follows from Corollary~\ref{corollary_qexp}.

By Lemma~\ref{lemma_lift}, we may choose $Z_b$ to match the expansion of $X_b$ at each cusp $\aaC$ at all orders below $D_{i,\aaC}$. For $b>\beta_0$ we may take $Z_b=0$
by Proposition~\ref{proposition_orbit-sections}.

The identity \eqref{equation_weak} follows from $X_{b+1}=S_iX_b$. By Lemma~\ref{lemma_cusps}, both $Y_{b+1}$ and $S_iY_b$ have order at least $D_{j,\aaC}$
at every cusp $\aaC$. The required bound now follows from Proposition~\ref{proposition_matrix}.
\end{proof}

\begin{definition}\label{definition_trace-lattices}
For $i=0,1$ and each integer $m\ge0$, define the $R$-lattice
\begin{equation}\label{equation_lattice}
\Lambda_i(m) \coloneqq \left\{\sum_{n\ge0}p^{h_m(n)}\frac{b_n}{E^n}:
b_n\in W_{i,n}\right\},
\end{equation}
where $h_m(n) = \max\{0,\lfloor(n-m)/2\rfloor\}$.
We write $\Lambda = \Lambda_0(0)\oplus\Lambda_1(0)$.
\end{definition}

These series converge on $X(\alpha)$ by \eqref{equation_katz}.  Reduction modulo $p\Lambda_i(m)$ records all the scaled coordinates $b_n\bmod p$. In the Fourier expansion, the terms with $h_m(n)>0$ disappear modulo $p$.

The next lemma shows that $S$ preserves $\Lambda$ and describes how the parameter $m$ decreases before the orbit enters $\Lambda$.

\begin{lemma}\label{lemma_rows}
Let $m\ge0$, $m'=\lfloor m/p\rfloor$ and $j=1-i$. Then
\[
S_i\Lambda_i(m)\subseteq\Lambda_j(m').
\]
Moreover, for $b\equiv i\pmod2$ we have
\[
S_i\Lambda_i(0)\subseteq W_{j,0}+p\Lambda_j(0),\qquad S_i Z_b-Z_{b+1}\in W_{j,0}+p\Lambda_j(0).
\]
\end{lemma}
\begin{proof}
For $b_n\in W_{i,n}$, write
\[
S_i\left(p^{h_m(n)}\frac{b_n}{E^n}\right)=\sum_{r\ge0}p^{h_{m'}(r)}\frac{c_{r,n}}{E^r}, \qquad c_{r,n}\in W_{j,r}\otimes_R K.
\]
By \eqref{equation_matrix},
\[
\vv(c_{r,n})\ge L_j(r,n)+h_m(n)-h_{m'}(r).
\]
The right-hand side is nonnegative for $r\le m'$. For $r=m'+x$ with $x\ge1$,
$u=\lceil x/2\rceil-1+h_m(n)\ge0$. Since $n\le m+1+2h_m(n)$ and $\ell_j\ge4$, we have
\[
x+n-\ell_j\le m-1+2u\le m-1+(p+1)u .
\]
Consequently,
\begin{align*}
L_j(r,n)+h_m(n)-h_{m'}(r)
&\ge m'+u-\left\lfloor\frac{m'+x+n-\ell_j}{p+1}\right\rfloor\\
&\ge -\left\lfloor\frac{m-pm'-1}{p+1}\right\rfloor .
\end{align*}
This is nonnegative since $0\le m-pm'<p$, and equals one for $m=0$.

For fixed $r$, we have $\vv(c_{r,n})\to+\infty$ as $n\to\infty$, since $L_j(r,n)\ge0$ and $h_m(n)\to+\infty$. By continuity of the trace and the Katz coordinate maps, the $r$th scaled coordinate of the image is $\sum_{n\ge0}c_{r,n}\in W_{j,r}$. This proves the first inclusion.

For $m=0$, the above estimate implies $\vv(c_{r,n})\ge1$ whenever $r>0$. Taking $n=0$ also gives $L_j(r,0)\ge h_0(r)+1$ for $r>0$. The assertion for $S_i Z_b-Z_{b+1}$ now follows from Proposition~\ref{proposition_matrix}.
\end{proof}

\begin{lemma}\label{lemma_initial-shift}
For every $b\ge a$ with $b\equiv i\pmod2$, we have
\begin{equation}\label{equation_Y-lattice}
Y_b\in\Lambda_i\left(\left\lfloor
\frac{t+2ap^a}{p^b}\right\rfloor\right).
\end{equation}
\end{lemma}

\begin{proof}
By \eqref{equation_weak} and Lemma~\ref{lemma_rows}, it suffices to consider $b=a$. Let $f=gC^\epsilon F$, with $\iota$ denoting the natural inclusion when $a=0$. The cusp expansions of $f$ are integral by hypothesis, Proposition~\ref{proposition_cusp-orders} and the transformation law of $\eta$ at the cusp $0$ of $\Gamma_0(p)$.

The elementary symmetric functions of the translates of $f$ by representatives of $\Gamma_0(N)\backslash\Gamma_0(M)$ are weakly holomorphic forms of level $M$ with integral Fourier coefficients at infinity. As in the proof of Proposition~\ref{proposition_matrix}, they are integral at points of positive Hodge height. The same holds for $\iota^*f$ by the resulting monic equation.

Since $t=\max\{0,-\lfloor z_0\rfloor\}$ by \eqref{equation_weights} and \eqref{equation_frame}, the construction in Proposition~\ref{proposition_orbit-sections} gives $\vv(X_0(x))\ge-th$ at points of height $0<h\le c_0$. As in the proof of Proposition~\ref{proposition_matrix}, each trace at height $h$ evaluates its argument at height $h/p$ and loses at most one unit of valuation. Since $Z_a$ is integral at positive Hodge height, for every point $x$ of height $0<h\le1/2$ we obtain
\[
\vv(Y_a(x))\ge-a-\frac{th}{p^a}
\ge-a-\frac{t}{2p^a}.
\]

Write $Y_a=\sum_{r\ge0}y_r/E^r$. By Lemma~\ref{lemma_fourier-norm}, the $y_r$ are integral, so $Y_a$ is integral on $X(0)$ as well. The norm formula \eqref{equation_katz-norm} now yields the estimate
\[
\vv(y_r)\ge\frac12\left(r-\frac{t+2ap^a}{p^a}\right).
\]
Since $K$ is unramified, \eqref{equation_Y-lattice} follows for $b=a$.
\end{proof}
Since $\beta\ge a$ and $p^\beta>t+2ap^a$ by \eqref{equation_delay}, Lemma~\ref{lemma_initial-shift} gives $Y_b\in\Lambda_i(0)$ for $b\ge\beta$ with $b\equiv i\pmod2$. We now describe the reduction of the orbit after one further application of $S$.

Let $V_i$ be the reduction modulo $p$ of $M_{u_i}(\Gamma_0(M),\nu^{p^i};R)$. Thus $V_i$ contains the space $V_i^\circ$ of Section~\ref{section_main-results}. By \eqref{equation_split} and the $q$-expansion principle, division by $g^{p^i}$ identifies $W_{i,0}/pW_{i,0}$ with $V_i$. We therefore regard $V_i$ as the zeroth
summand of $\Lambda_i(0)/p\Lambda_i(0)$ and write a bar for reduction modulo $p\Lambda_i(0)$.

\begin{proposition}\label{proposition_entry}
For $b\ge\beta+1$ with $b\equiv i\pmod2$, we have
\begin{equation}\label{equation_entry}
X_b\in\Lambda_i(0),\qquad \overline X_b\in V_i.
\end{equation}
In particular, $U^bF$ is congruent modulo $p$ to a form in $M_{u_i}(\Gamma_0(M),\nu^{p^i};R)$.
\end{proposition}

\begin{proof}
Since $Y_{b-1}\in\Lambda_{1-i}(0)$ and $Z_b=0$, applying Lemma~\ref{lemma_rows} to \eqref{equation_weak} gives
\[
X_b=Y_b\in W_{i,0}+p\Lambda_i(0),
\]
which proves \eqref{equation_entry}.

Since $E^{z_i}\equiv1\pmod p$, the reduction of $\mathcal E_i$ restricts to the injective $q$-expansion map on $V_i$. The last assertion follows from \eqref{equation_orbit-sections}.
\end{proof}

For $j=1-i$, it follows from \eqref{equation_trace-infinity} that $\overline S_i:V_i\to V_j$ acts by $U$ on Fourier expansions. By Lemma~\ref{lemma_lift}, the map recording the constant terms at the cusps with $\rho_{\aaC}\in\Z$ is surjective over $R$. Its kernel therefore commutes with reduction modulo $p$. At the other cusps the constant terms vanish automatically. Thus $V_i^\circ$ consists precisely of the elements of $V_i$ whose constant terms vanish at every cusp, and $\dim_{\kk}V_i^\circ=d_i$. By Lemma~\ref{lemma_cusps}, $\overline S_i V_i^\circ\subseteq V_j^\circ$.

The reduction of the alternating trace admits a finite-dimensional description. Let
\[
V = V_0\oplus V_1\subseteq\Lambda/p\Lambda.
\]
By Lemma~\ref{lemma_rows} and \eqref{equation_trace-infinity}, for $(f_0,f_1)\in V$ we have
\begin{equation}\label{equation_trace-reduction}
\bar S(\Lambda/p\Lambda)\subseteq V,\qquad
\bar S(f_0,f_1)=(Uf_1,Uf_0).
\end{equation}
We denote this action on $V$ by $U$, extending the action on $V^\circ$ in Section~\ref{section_main-results}.

\subsection{Complete continuity}\label{section_trace-space}

To study the growth of $a_b(F)$ by means of the spectral theory of Section~\ref{section_spectral}, we seek a Banach space on which $S$ is completely continuous.

The scaled Katz coordinates of an element of $\Lambda$ are integral but need not tend to zero. By Proposition~\ref{proposition_matrix}, the valuations of the matrix entries of $S$ in these coordinates tend to infinity with either the row or the column index. Consequently, the scaled coordinates tend to zero after a single application of $S$.

For $i=0,1$, set
\[
\BB_i \coloneqq \left\{
x=\sum_{n\ge0}p^{\lfloor n/2\rfloor}\frac{b_n}{E^n}:
b_n\in W_{i,n}\otimes_R K,\quad
\vv(b_n)\longrightarrow+\infty
\right\}.
\]
We equip $\BB_i$ with the supremum norm on the scaled Katz coordinates,
\[
\|x\| = \sup_{n\ge0}p^{-\vv(b_n)}.
\]
A choice of an $R$-basis for each $W_{i,n}$ identifies $\BB_i$ isometrically with a $c_0$-space. We endow $\BB = \BB_0\oplus\BB_1$ with the maximum norm. By \eqref{equation_lattice}, its unit ball is $\BB\cap\Lambda$.

\begin{proposition}\label{proposition_compact-extraction}
The alternating trace $S$ in \eqref{equation_alternating-trace} maps $\Lambda$ into $\BB\cap\Lambda$ and is completely continuous on $\BB$. Its image on $\Lambda$ is finite modulo $p^s\Lambda$ for each $s\ge1$. The Fourier map $\mathcal E$ is bounded and injective on $\BB$ for the coefficient supremum norm on pairs of bounded power series in $q^{1/24}$. For every $b\ge0$ we have $X_{\beta+2+b}\in\BB\cap\Lambda$ and
\begin{equation}\label{equation_orbit-valuation}
a_{\beta+2+b}(F)=\vv\bigl(\mathcal E S^b X_{\beta+2}\bigr).
\end{equation}
\end{proposition}
\begin{proof}
For $m=0$ the coordinates $c_{r,n}$ in the proof of Lemma~\ref{lemma_rows} satisfy
\[
\vv(c_{r,n})\ge L_j(r,n)+\lfloor n/2\rfloor-\lfloor r/2\rfloor \ge \frac{p-1}{2(p+1)}(r+n)-2
\]
by \eqref{equation_matrix}. Thus $S_i$ maps $\Lambda_i(0)$ into $\BB_j$ for $j=1-i$, and $S$ preserves $\BB\cap\Lambda$. For fixed $s$ only finitely many pairs $(r,n)$ can contribute modulo $p^s$ in the scaled coordinates. The corresponding coordinate modules are finite modulo $p^s$, proving the finiteness assertion. The same estimate shows that the finite truncations converge to $S$ in operator norm.

For $x_i\in\BB_i$ the cusp conditions ensure that $x_{i,\infty}/A_i$ has no negative exponents. Since $A_i$ is a monomial times an integral unit, from Lemma~\ref{lemma_fourier-norm} we get
\[
\vv(x_{i,\infty}/A_i)=\min_n\bigl\{\lfloor n/2\rfloor+\vv(b_n)\bigr\}\ge\min_n\vv(b_n).
\]
Thus $\mathcal E$ is injective and $\|\mathcal E\|\le1$.

For $b\ge\beta+2$, $X_{b-1}\in\Lambda$ by Proposition~\ref{proposition_entry}, so $X_b=SX_{b-1}\in\BB\cap\Lambda$. Now \eqref{equation_orbit-valuation} follows from \eqref{equation_orbit-sections}.
\end{proof}

The two depths in Propositions~\ref{proposition_entry} and~\ref{proposition_compact-extraction} play different roles. The reduction of $X_{\beta+1}$ lies in $V$, which will be the starting point in Section~\ref{section_recurrences}. For the spectral argument we start with $X_{\beta+2}$ in $\BB$.

\subsection{Reduction of Theorem A}\label{section_linear-bound}

By Proposition~\ref{proposition_compact-extraction} we may apply Lemma~\ref{lemma_orbit} with $x=X_{\beta+2}$ and $J=\mathcal E$. If $x\in\NN_S$, then \eqref{equation_orbit-valuation} and the first part of the lemma show that $a_b(F)/b$ tends to infinity. The following estimate, proved in Section~\ref{section_reduction}, rules out this possibility when no iterate vanishes.

\begin{proposition}\label{proposition_linear}
Suppose $U^AF\ne0$. Then
\[
a_b(F)=O_F(b+1).
\]
\end{proposition}
\begin{proof}[Deduction of Theorem~\ref{theorem_period} from
Proposition~\ref{proposition_linear}]
The criterion for the vanishing of an iterate follows from Lemma~\ref{lemma_survive}, as explained at the end of Section~\ref{section_aux-level}. If $U^A F=0$, then $a_b(F)=+\infty$ for $b\ge A$. Since $\beta\ge A$, we have $X_{\beta+2}=0$ by Proposition~\ref{proposition_compact-extraction}.

Suppose now that $U^A F\ne0$. Proposition~\ref{proposition_linear} implies that $X_{\beta+2}\notin\NN_S$. Let $\alpha$ be the least slope for which $P_\alpha X_{\beta+2}\ne0$. By Lemma~\ref{lemma_orbit}\textup{(2)} and \eqref{equation_orbit-valuation}, we obtain \eqref{equation_period} with $D=L\alpha$. Since $a_b$ is nondecreasing, $D\ge0$.

Since $a_b-b\alpha$ is eventually periodic, $\lambda_p(F)=\alpha=D/L$. In either case,
\begin{equation}\label{equation_growth-slope}
\lambda_p(F)=\min\{\alpha:P_\alpha X_{\beta+2}\ne0\},
\end{equation}
where $\min\varnothing=+\infty$.
\end{proof}

The translation law \eqref{equation_period} for the divisibility exponents has a counterpart for the minimum depths.

\begin{corollary}\label{corollary_depth}
Suppose that $\lambda_p(F)<+\infty$ and let $B,L,D$ be as in Theorem~\ref{theorem_period}. If $D=0$, then $r(s)=+\infty$ for $s>a_B$. If $D>0$, every precision is attained and
\[
r(s+D)=r(s)+L\qquad(s>a_B).
\]
In this case, let $L_0$ be the least positive integer for which \eqref{equation_period} holds with some $B$ and $D$. Then the least eventual periods of
\[
a_b-b\lambda_p(F)
\qquad\text{and}\qquad
r(s)-s/\lambda_p(F)
\]
are $L_0$ and $\lambda_p(F)L_0$, respectively.
\end{corollary}

\begin{proof}
If $D=0$, then $a_b=a_B$ for all $b\ge B$ by monotonicity. If $D>0$, then $a_b\to+\infty$. For $s>a_B$, we have $s+D>a_{B+L}$, so by \eqref{equation_period},
\[
\begin{aligned}
r(s+D)
&=L+\min\{b\ge B:a_{b+L}\ge s+D\}\\
&=L+\min\{b\ge B:a_b\ge s\}\\
&=L+r(s).
\end{aligned}
\]

Conversely, suppose that $r(s+k)=r(s)+h$ for all sufficiently large $s$, where $h,k$ are positive integers. Since $r(a_b)\le b<r(a_b+1)$, we have
\[
r(a_b+k)\le b+h<r(a_b+k+1)
\]
for all sufficiently large $b$. Hence $a_{b+h}=a_b+k$.

Since $D=L\lambda_p(F)$, the least eventual period of $a_b-b\lambda_p(F)$ is $L_0$. As $a_b$ and $r(s)$ are integer-valued, the two translation laws above show that
the map $h\mapsto h\lambda_p(F)$
induces an order-preserving bijection between the positive eventual periods of $a_b-b\lambda_p(F)$ and those of $r(s)-s/\lambda_p(F)$. The result follows.
\end{proof}

If $\lambda_p(F)>0$, then $U^bF$ is eventually zero modulo each fixed power of $p$. For finite $\lambda_p(F)$ we now turn to the normalized series $p^{-a_b}U^bF$, which has a unit coefficient for every $b$.

\begin{proof}[Proof of Corollary~\ref{corollary_normalized-period}]
Let $B,L,D$ be as in Theorem~\ref{theorem_period} and set $\alpha=\lambda_p(F)$. For $b\ge\beta+2$, write
\[
\widehat X_b=p^{-a_b}P_\alpha X_b.
\]
Choose $h>\alpha$ so that $S$ has no slope in $(\alpha,h]$. By \eqref{equation_growth-slope},
\[
(1-P_\alpha)X_{\beta+2}\in\ker P_{\le h}.
\]
Since $a_b=\alpha b+O_F(1)$ and $\mathcal E$ is bounded, Lemma~\ref{lemma_spectral-decay} implies
\[
\vv\bigl(p^{-a_b}\mathcal E X_b-\mathcal E \widehat X_b\bigr)\ge (h-\alpha)b-O_F(1).
\]
Fix an integer $C\ge1/(h-\alpha)$. Increasing $B$ if necessary, we obtain for $s\ge1$ and $b\ge B+Cs$
\[
p^{-a_b}\mathcal E X_b\equiv\mathcal E \widehat X_b\pmod{p^s}.
\]
In particular, by \eqref{equation_orbit-valuation}, $\widehat X_b$ belongs to the $R$-lattice
\[
M=\{u\in P_\alpha\BB:\|\mathcal E u\|\le1\}.
\]

Doubling both $L$ and $D$ if necessary, we may take $L$ even. Since $D=L\alpha$, all eigenvalues of $p^{-D}S^L$ on $P_\alpha\BB$ are units. By Lemma~\ref{lemma_unit-isometry} some power of this operator preserves $M$. A further power acts trivially on $M/pM$. Thus, after multiplying $L$ and $D$ by the same positive integer, we have
\[
(T-1)M\subseteq pM,
\]
where $T=p^{-D}S^L$. By \eqref{equation_module-period} we obtain
\[
(T^{p^{s-1}}-1)M\subseteq p^sM\qquad(s\ge1).
\]

For $j=p^{s-1}$ and $b\ge B+Cs$, it follows that
\[
\mathcal E \widehat X_{b+Lj}=\mathcal E T^j\widehat X_b
\equiv\mathcal E \widehat X_b\pmod{p^s}.
\]
Since $L$ is even, taking the component indexed by $b\bmod2$ and using \eqref{equation_orbit-sections}, we obtain
\[
p^{-a_{b+Lj}}U^{b+Lj}F \equiv p^{-a_b}U^bF\pmod{p^s}.
\]
Multiplication by $p^{a_b+Dj}$ gives the asserted congruence since $a_{b+Lj}=a_b+Dj$.
\end{proof}

\section[Finite slopes and growth]{Finite slopes and the growth of the divisibility exponents}\label{section_reduction}

We now prove the linear bound $a_b(F)=O_F(b+1)$ of Proposition~\ref{proposition_linear} and thereby complete the proof of Theorem~\ref{theorem_period}. As the example at the end of
Section~\ref{section_spectral} illustrates, a nonvanishing orbit can still decay faster than any geometric sequence. By Lemma~\ref{lemma_orbit}, it suffices to show that the vector representing a sufficiently high iterate of $F$ has a nonzero finite-slope component.

We first give a criterion for a completely continuous operator to act nilpotently on the common kernel of its finite-slope projections. The criterion depends on the sharpness of an upper bound for the growth of its Fredholm determinant. To verify it, we pass to an auxiliary level where we approximate the Fredholm determinant of the trace operator by those of classical Hecke operators.

\subsection{Nilpotence on the common kernel}\label{section_kernel}

\begin{definition}\label{definition_area}
Let $D_S(Z)=\sum_{k\ge0}c_kZ^k$ be the Fredholm determinant of a completely continuous operator $S$. For real $s\ge0$, define
\[
\HH_S(s) \coloneqq \log_p\|D_S\|_{p^s}=\max_{k\ge0}\{ks-\vv(c_k)\},
\]
where $\|\cdot\|_{p^s}$ denotes the Gauss norm at radius $p^s$.
\end{definition}

By Theorem~\ref{theorem_serre} and the Newton polygon theorem,
\begin{equation}\label{equation_sum}
\HH_S(s)=\sum_{\lambda\ne0}(s-\vv(\lambda))_+,
\end{equation}
where $x_+=\max\{x,0\}$ and the sum runs over the nonzero eigenvalues of $S$, counted with algebraic multiplicity. Only finitely many terms are nonzero for each $s$.

By \eqref{equation_detone}, passing to the quotient by $\NN_S$ leaves the Fredholm determinant unchanged. In estimating its coefficients by minors, however, we can omit some columns of the original matrix. We shall see that if $\NN_S$ were infinite-dimensional, the resulting improvement in the bound for $\HH_S(s)$ would exceed any linear error.

In a Katz expansion we group the basis vectors into blocks according to the exponent of $E$ in the denominator. In the following criterion, $n_i$ denotes the block index of $e_i$, $\rho$ measures the average block size and $\gamma$ controls the decay of the matrix entries.

\begin{proposition}\label{proposition_kernel}
Let $S$ be a completely continuous operator on $\BB$ with matrix $(s_{ij})_{i,j\ge1}$ in an orthonormal basis $(e_i)_{i\ge1}$. Suppose that there are nonnegative integers $n_i$ and constants $\rho,\gamma>0$ and $C_0\ge0$ such that
\begin{equation}\label{equation_matrix-bound}
\#\{i:n_i\le n\}=\rho n+O(1),\qquad
\vv(s_{ij})\ge\gamma(n_i+n_j)-C_0.
\end{equation}
Then
\begin{equation}\label{equation_upper}
\HH_S(s)\le\frac{\rho}{4\gamma}s^2+O(s+1).
\end{equation}
If, moreover,
\[
\HH_S(s)=\frac{\rho}{4\gamma}s^2+O(s)
\]
along some sequence tending to infinity, then $\NN_S$ is finite-dimensional and $S|_{\NN_S}$ is nilpotent.
\end{proposition}
\begin{proof}
As in Section~\ref{section_spectral}, extend a basis of the reduction of the unit ball of $\NN_S$ to one of the reduction of the unit ball of $\BB$ by adjoining the reductions of coordinate vectors $e_j$, $j\in J$. Their closed span $Y$ in $\BB$ is an orthogonal complement of $\NN_S$. Let $Q$ be the projection onto $Y$ along $\NN_S$. Then $\|Q\|\le1$, and by \eqref{equation_detone} and \cite[Proposition~9]{serre1962endomorphismes},
\[
D_S(Z)=\det(1-ZT),\qquad T=QS|_Y.
\]

Fix $s\ge0$ and put $b_i=(s+C_0-2\gamma n_i)_+$. For finite index sets $A$ and $B$ of cardinality $k$, write $S_{A,B}=(s_{ij})_{i\in A,\,j\in B}$. By \eqref{equation_matrix-bound},
\[
\begin{aligned}
ks-\vv(\det S_{A,B})
&\le k(s+C_0)-\gamma\sum_{i\in A}n_i-\gamma\sum_{j\in B}n_j\\
&\le \frac12\sum_{i\in A}b_i+\frac12\sum_{j\in B}b_j.
\end{aligned}
\]
By the Cauchy--Binet theorem, each principal minor of $T$ indexed by $B\subseteq J$ is a convergent sum of minors $\det S_{A,B}$ with integral coefficients. Indeed, we may truncate the vectors $Se_j$, $j\in B$, before applying $Q$ and then pass to the limit. By the principal minor expansion of $D_T$ and the ultrametric inequality, we obtain
\[
\HH_S(s)\le \frac12\sum_i b_i+\frac12\sum_{j\in J}b_j=\sum_i b_i-\frac12\sum_{i\notin J}b_i.
\]
By \eqref{equation_matrix-bound},
\[
\sum_i b_i=2\gamma\int_0^{(s+C_0)/(2\gamma)}\#\{i:n_i\le t\}\,dt
=\frac{\rho}{4\gamma}s^2+O(s+1),
\]
which proves \eqref{equation_upper}.

Under the additional hypothesis, $\sum_{i\notin J}b_i=O(s)$ along the given sequence. Since $b_i\ge s/2$ whenever $n_i\le s/(4\gamma)$, we have
\[
\#\{i\notin J:n_i\le s/(4\gamma)\}=O(1).
\]
Thus $J^c$ is finite, so $Y$ has finite codimension and $\NN_S$ is finite-dimensional. By \eqref{equation_detone} and the Cayley--Hamilton theorem, $S|_{\NN_S}$ is nilpotent.
\end{proof}

\subsection{Change of level}\label{section_aux-level}
For the proof of Proposition~\ref{proposition_linear}, we may increase the level without affecting the conclusion. We therefore pass to modular forms with Dirichlet character and integral Fourier indices to make use of the classical Hecke theory. Let $L$ denote a level prime to $p$ with $4\mid L$ in integral weight and $2^5\mid L$ in half-integral weight. We write $M_v^!(L,\psi)$ for $M_v^!(\Gamma_0(L),\psi)$, and similarly for $M_v(L,\psi)$ and $S_v(L,\psi)$. In half-integral weight $v$, we use Shimura's factor of automorphy $j(\gamma,\tau)^{2v}$ \cite{shimura1973modular}. For $\gamma\in\Gamma_0(L)$ with bottom row $(c,d)$, we have
\[
j(\gamma,\tau)=\Leg{c}{d}\eps_d^{-1}(c\tau+d)^{1/2},
\qquad
\eps_d=\begin{cases}
1&d\equiv1\pmod4,\\
i&d\equiv3\pmod4.
\end{cases}
\]
The classical theta function used in \eqref{equation_theta-aux} below is the eta-quotient
\[
\theta(\tau)=\sum_{n\in\Z}q^{n^2} =\frac{\eta(2\tau)^5}{\eta(\tau)^2\eta(4\tau)^2}.
\]
In the notation of Section~\ref{section_notation}, its multiplier is $\nu_\theta(\gamma)=\Leg{c}{d}\eps_d^{-1}$.

For a positive squarefree integer $m$ with $4m\mid L$, the auxiliary characters we need are $\psi=\Leg{(-1)^v m}{\cdot}$ in integral weight $v$ and $\psi=\Leg{m}{\cdot}$ in half-integral weight. We view them as characters on the units of the indicated level.

For $F$ as in Theorem~\ref{theorem_period}, we may take $L=576M$. Then
\begin{equation}\label{equation_change}
F_{24}(\tau) = F(24\tau)=\sum_n a(n)q^n,\qquad a_b(F_{24})=a_b(F).
\end{equation}
Let $m$ be the positive squarefree representative of the square class of $\prod_{d\mid M}(3d)^{c(d)}$, and take $\psi$ as above with $v=u_0$. By the eta-quotient criterion
\cite[Theorem~1.64]{ono2004web}, the form $g(24\tau)\theta(\tau)^{2u_0}$ has even integral weight $k+u_0$ and character $\Leg{m}{\cdot}$ on $\Gamma_0(L)$.
Since $gF$ has character $\chi$, we obtain
\[
F_{24}\in M_w^!\left(Lp^a,\psi\chi\right)
\quad(w\in\Z),\qquad
F_{24}\in M_w^!\left(Lp^a,\psi\chi
\Leg{-1}{\cdot}^{u_0-w}\right)
\quad(w\in\tfrac12+\Z).
\]
In half-integral weight the extra factor comes from $\nu_\theta(\gamma)^{2(u_0-w)}=\Leg{-1}{d}^{u_0-w}$. In both cases the $p$-part of the conductor divides $p$. Since $p\nmid24$, the substitution $\tau\mapsto24\tau$ preserves $p$-integrality at all cusps.

\begin{lemma}\label{lemma_survive}
For every $j\ge1$ and every Dirichlet character $\xi$ modulo $Lp$, we have
\[
U_p M_w^!(Lp^{j+1},\xi)
\subseteq M_w^!\left(Lp^j,\xi\Leg{p}{\cdot}^{2w}\right).
\]
Moreover, $U_p$ is an injective endomorphism of $M_w^!(\Gamma_1(Lp))$ and restricts to an automorphism of $M_w(\Gamma_1(Lp))$.
\end{lemma}

\begin{proof}
Since $U_p$ commutes with extension of scalars, it suffices to work over $\mathbb C$. Let $f\in M_w^!(Lp^{j+1},\xi)$ and set $h=\Delta^r$ in integral weight and $h=\theta\Delta^r$ in half-integral weight. For $r$ sufficiently large, $fV_ph$ is a cusp form of integral weight whose character has conductor dividing $Lp$. By Ogg \cite[Lemma~2]{ogg1969eigenvalues}, the form $U_p(fV_ph)=hU_pf$ has level $Lp^j$ and the same character as $fV_ph$. The asserted inclusion follows since $h$ has no zeros in the upper half-plane and $V_ph/h$ has character $\Leg{p}{\cdot}^{2w}$. Taking $j=1$ and decomposing into character spaces, we see that $U_p$ preserves $M_w^!(\Gamma_1(Lp))$. If $f$ has level $Lp$, then so does $fV_ph$. Thus it remains to prove injectivity on $S_k(Lp,\xi)$ for integral $k$ and every character $\xi$ modulo $Lp$.

Suppose that $f\in S_k(Lp,\xi)$ and $U_pf=0$. If $\xi$ does not factor modulo $L$, then Ogg's identity \cite[Theorem~4]{ogg1969eigenvalues} reads
\[
U_pW_{Lp}U_p=p^{k-1}W_{Lp},
\]
where $W_{Lp}$ is the Fricke operator. Hence $f=0$. If $\xi$ factors modulo $L$, the same conclusion follows from Ogg \cite[Lemma~4(b)]{ogg1969eigenvalues}.

Finally, the defining average for $U_p$ preserves holomorphy at the cusps. Its restriction to $M_w(\Gamma_1(Lp))$ is therefore an automorphism by finite dimensionality.
\end{proof}

Set $H=U_p^A F_{24}$. Since $a\le A+1$ and the character of $F_{24}$ factors modulo $Lp$, repeated application of Lemma~\ref{lemma_survive} shows that $H\in M_w^!(\Gamma_1(Lp))$. As $p\nmid24$, we have $H(\tau)=(U^AF)(24\tau)$. Thus $H$ is holomorphic at every cusp if and only if $U^AF$ is. By the injectivity of $U_p$, some iterate of $F$ vanishes if and only if $U^AF=0$.

\subsection{The auxiliary trace}\label{section_det-reduction}

To apply the trace construction of Section~\ref{section_extraction} at level $L$, we express the multiplier in terms of an eta-quotient. For $m$ as in Section~\ref{section_aux-level}, we have $4m\mid L$. As in Section~\ref{section_multipliers}, choose $e$ sufficiently large that
\begin{equation}\label{equation_theta-aux}
\widetilde g(\tau)=
\theta(\tau)^{-2u_0-1}\theta(m\tau)\Delta(\tau)^e
\end{equation}
is a holomorphic eta-quotient of level $L$ and positive weight $12e-u_0$. Since $\theta(m\tau)$ has multiplier $\nu_\theta\Leg{m}{\cdot}$, the multiplier of $1/\widetilde g$ is $\widetilde\nu=\nu_\theta^{2u_0}\Leg{m}{\cdot}$. Thus $\widetilde gF_{24}$ has weight $w-u_0+12e$ and character $\chi$ at level $Lp^a$.

We keep $u_i$ and $z_i$ as in \eqref{equation_weights} and \eqref{equation_frame}. Since $u_i-p^iu_0\in(p-1)\Z$ and $\psi^2=1$, for $i=0,1$ and $j\ge0$ we have
\[
M_{u_i+j(p-1)}(L,\psi)= M_{u_i+j(p-1)}(\Gamma_0(L),\widetilde\nu^{p^i}).
\]

If necessary, we enlarge $K$ by a finite unramified extension so that it contains all $24L$th roots of unity. As in Section~\ref{section_katz}, let $E$ be any integral lift of the Hasse invariant at level $L$. For $i=0,1$ and $j\ge0$, let $C_{i,j}$ be the lattice of forms in $M_{u_i+j(p-1)}(L,\psi)$ with Fourier coefficients in $R$ at infinity. Multiplication by $\widetilde g^{p^i}$ identifies $C_{i,j}$ with $\Cc_i(j)$ of Section~\ref{section_interpolation}, with $M,g,\nu$ replaced by $L,\widetilde g,\widetilde\nu$. Since $4\mid L$, there are no elliptic points modulo the centre and the square of the Hodge bundle has degree $I(L)/6$ on $X_0(L)$. The cusp divisor in $\Lc_i(j)$ is independent of $j$, so by the Riemann--Roch theorem,
\[
\rank_R C_{i,j}=\frac{(p-1)I(L)}{12}j+O(1).
\]
We retain the notation $W_{i,j}$ and $\BB_i$ for the corresponding complements and spaces at level $L$. By Lemma~\ref{lemma_katz-splitting} we may choose integral splittings
\begin{equation}\label{equation_layers}
C_{i,0}=W_{i,0},\qquad C_{i,j}=EC_{i,j-1}\oplus W_{i,j}\quad(j>0).
\end{equation}

Fix an $R$-basis of each $W_{i,j}$ and work over a finite extension of $\operatorname{Frac}(R)$ containing $\pi$ with $\pi^2=p$. As in Section~\ref{section_method}, let $r$ denote the denominator of $w$ in lowest terms. For $0\le i<r$, let $\BB_i$ be the $c_0$-space on these bases and $\BB = \bigoplus_{i=0}^{r-1}\BB_i$. For a basis element $f$ of $W_{i,j}$, let $e_f$ be the corresponding vector in block $j$. Define $\iota_i$ with values in the space of bounded Fourier series by
\begin{equation}\label{equation_read}
\iota_i e_f = \frac{\pi^j f}{E^{z_i+j}}.
\end{equation}
At every cusp we take the square root of $E$ congruent to $1$ modulo $p$ whenever $z_i$ is half-integral. For $x\in\BB_i$, write $x_j$ for its coordinates in block $j$. Then
\begin{equation}\label{equation_aux-norm}
\vv(\iota_i x)=\min_{j\ge0}\bigl\{\vv(x_j)+j/2\bigr\}.
\end{equation}
Indeed, with $A_i=E^{z_i}\widetilde g^{p^i}$, the series $A_i\iota_i x$ is the Fourier expansion of the Katz series with basis terms $\pi^j \widetilde g^{p^i}f/E^j$. By Lemma~\ref{lemma_fourier-norm} its valuation is the right-hand side of \eqref{equation_aux-norm}, and $A_i$ is a monomial times an integral unit at infinity. In particular, $\iota_i$ is bounded and injective.

\begin{proposition}\label{proposition_analytic}
There is a completely continuous operator $\UU$ on $\BB$ such that, for $i'\equiv i+1\pmod{r}$ with $0\le i'<r$,
\[
\UU(\BB_i)\subseteq\BB_{i'},\qquad \iota_{i'}\UU|_{\BB_i}=U_p\iota_i.
\]
On each $\BB_i$, the $(\ell,j)$-block $\UU_{\ell j}$ satisfies the entrywise bound
\begin{equation}\label{equation_extraction}
\vv(\UU_{\ell j})\ge\gamma(\ell+j)-1,\qquad
\gamma=\frac{p-1}{2(p+1)}.
\end{equation}
Moreover, for every $f\in M_w^!(\Gamma_0(Lp^a),\widetilde\nu\chi)$ over the coefficient field, $U_p^b f\in \iota_0\BB_0$ for all sufficiently large multiples $b$ of $r$.
\end{proposition}
\begin{proof}
By Lemma~\ref{lemma_lift} and Proposition~\ref{proposition_katz}, the basis terms $\pi^j \widetilde g^{p^i}f/E^j$ identify $\BB_i$ with the space of sections of $\Lc_i(0)$ on $X(1/2)$.
We define $\UU$ on $\BB_i$ by restriction to $X(1/(2p))$ followed by the trace $S_i$ defined in \eqref{equation_trace}, whose image consists of sections on $X(1/2)$. In integral weight we identify the target of $S_0$ with $\BB_0$ using the same bases for $C_{0,j}=C_{1,j}$. The asserted intertwining relation follows from \eqref{equation_trace-infinity}, since $z_0=z_1$ in integral weight.

By \eqref{equation_matrix}, the entries in the scaled bases satisfy
\[
\vv(\UU_{\ell j})
\ge L_{1-i}(\ell,j)+\frac{j-\ell}{2}
\ge \frac{p\ell-j}{p+1}-1+\frac{j-\ell}{2}
=\gamma(\ell+j)-1.
\]
Thus the finite truncations converge to $\UU$ in operator norm.

Finally, apply Proposition~\ref{proposition_orbit-sections} to $f$ with $L,\widetilde g,\widetilde\nu$ in place of $M,g,\nu$. Its cusp expansion formula shows that $X_b/A_{b\bmod 2}$ has no negative terms at any cusp for all sufficiently large $b$. Hence $X_b$ is a section of $\Lc_{b\bmod 2}(0)$ on $X(1/2)$, and \eqref{equation_orbit-sections} implies that $U_p^bf\in\iota_0\BB_0$ whenever $r\mid b$ and $b$ is sufficiently large.
\end{proof}

\phantomsection\label{index_cm}%
By \eqref{equation_layers}, $\BB_i$ has $\rank_R C_{i,j}$ basis vectors in blocks $0,\ldots,j$. Summing over $i$ and using \eqref{equation_extraction}, we see that Proposition~\ref{proposition_kernel} applies to $\UU$ with $\rho=(p-1)rI(L)/12$. Thus
\[
\HH_{\UU}(s)\le r c_Ls^2+O(s+1),
\]
where $c_L=(p+1)I(L)/24$. To prove that $\UU$ acts nilpotently on $\NN_{\UU}$, it now suffices to establish the following.

\begin{proposition}\label{proposition_sharp}
There is a sequence $s\to\infty$ along which
\begin{equation}\label{equation_sharp}
\HH_{\UU}(s)=r c_Ls^2+O_{p,L,w}(s).
\end{equation}
\end{proposition}

\begin{proof}[Deduction of Proposition~\ref{proposition_linear} from Proposition~\ref{proposition_sharp}]
Let $F_{24}=F(24\tau)$ as in \eqref{equation_change} and suppose that $H\ne0$. By Proposition~\ref{proposition_analytic}, we may choose a multiple $b_0$ of $r$ and $x\in\BB_0$ such that $U_p^{b_0}F_{24}=\iota_0x$. With $\iota=\bigoplus_{i=0}^{r-1}\iota_i$, the intertwining relation and Lemma~\ref{lemma_survive} imply
\[
a_{b_0+b}(F)=\vv(U_p^{b_0+b}F_{24})=\vv(\iota\UU^bx)<\infty
\qquad(b\ge0).
\]
Since $\UU$ is nilpotent on $\NN_{\UU}$ by Propositions~\ref{proposition_kernel} and~\ref{proposition_sharp}, we have $x\notin\NN_{\UU}$. Now $a_b(F)=O_F(b+1)$ by Lemma~\ref{lemma_orbit}\textup{(2)}.
\end{proof}

\subsection[Classical Hecke operators]{Approximation by classical Hecke operators}\label{section_limit}

To prove Proposition~\ref{proposition_sharp}, we first approximate the Fredholm determinant of $\UU$ by those of classical Hecke operators in weights $v=w+(p-1)J$, where $J$ tends to infinity in $\mathbb R$ and to zero in $\Z_p$ through positive elements of $\Z+\epsilon/2$.
We write $\mathcal T(p)$ for the Hecke operator $T(p)$ in integral weight and $\widetilde T(p^2)$ in half-integral weight.
For every $f\in M_v(L,\psi)$ we have
\begin{equation}\label{equation_hecke-error}
\vv\bigl((\mathcal T(p)-U_p^r)f\bigr)\ge v-\frac32+\vv(f).
\end{equation}
In integral weight, $T(p)=U_p+\psi(p)p^{v-1}V_p$. In half-integral weight, write $v=\la+1/2$ and $f=\sum_{n\ge0}a(n)q^n$. Since $\psi^2=1$, Shimura's formula \cite[Theorem~1.7]{shimura1973modular} reads
\[
[q^n](\widetilde T(p^2)-U_p^2)f
=\psi(p)\Leg{(-1)^\la n}{p}p^{\la-1}a(n)
 +p^{2\la-1}a(n/p^2),
\]
where $a(x)=0$ for nonintegral $x$.

\begin{lemma}\label{lemma_limit}
We have
\begin{equation}\label{equation_limit}
 D_{\UU}(Z)=\lim_J\det(1-Z^r\mathcal T(p)),
\end{equation}
with convergence in the Gauss norm on every fixed closed disc centred at zero. In particular, for each fixed $s\ge0$,
\[
\HH_{\UU}(s/r)=\HH_{\mathcal T(p)}(s)
\]
for all sufficiently large $J$.
\end{lemma}

\begin{proof}
For $t\in\{w,v\}$, let $\Sc_t$ be the restriction of $\UU^r$ in weight $t$ to the summand indexed by $i=0$. We take the $p$-part of the character to be $\chi$ in weight $w$ and trivial in weight $v$. The auxiliary weights $u_i$ and the lattices $C_{i,j}$ are unchanged since $v-u_0\in(p-1)\Z$. We use the same lift $E$, splittings and bases at both weights.

First note that $\Sc_v\to\Sc_w$ in operator norm. The change of weight from $w$ to $v$ replaces $z_i$ by $z_i-J$ in \eqref{equation_read}, so the Fourier map becomes $E^J \iota_i$. By Proposition~\ref{proposition_analytic},
\[
\iota_0\Sc_v x=E^{-J}U_p^r(E^J \iota_0x),\qquad \iota_0\Sc_w x=U_p^r(\iota_0x).
\]
By the binomial expansion $E^J\equiv1\pmod{p^{1+\vv(J)}}$ for $J\in\Z_p$. Thus for each basis vector $e_f$ in block $j$ we have
$\vv(\iota_0(\Sc_v-\Sc_w)e_f)\ge1+\vv(J)+j/2$. By \eqref{equation_aux-norm},
\[
\vv\bigl((\Sc_v-\Sc_w)_{\ell j}\bigr) \ge 1+\vv(J)+\frac{j-\ell}{2}.
\]
Thus each fixed entry converges as $J\to0$ in $\Z_p$. By \eqref{equation_extraction}, each product of $r$ entries along a path from block $j$ to block $\ell$ has valuation at least $\gamma(\ell+j)-r$. Hence for $t\in\{w,v\}$ we have
\begin{equation}\label{equation_return-bound}
\vv\bigl((\Sc_t)_{\ell j}\bigr)\ge\gamma(\ell+j)-r.
\end{equation}
Each block is finite-dimensional, so \eqref{equation_return-bound} and entrywise convergence imply convergence in operator norm.

We next compare $\mathcal T(p)$ with $\Sc_v$. Write
\[
v=u_0+(p-1)n_J,\qquad n_J=J-z_0\in\Z.
\]
By \eqref{equation_layers}, the forms $E^{n_J-j}f$ with $j\le n_J$ form an integral basis of the space on which $\mathcal T(p)$ acts. Let $\widehat T_J$ be its matrix in the scaled basis
\[
\pi^j E^{n_J-j}f=E^J \iota_0e_f,
\]
extended by zero on blocks with $j>n_J$. For $j\le n_J$ we have
\[
E^J \iota_0(\widehat T_J-\Sc_v)e_f=(\mathcal T(p)-U_p^r)(E^J \iota_0e_f).
\]
For $0\le\ell,j\le n_J$, by \eqref{equation_hecke-error} and \eqref{equation_aux-norm} we have
\[
\vv\bigl((\widehat T_J-\Sc_v)_{\ell j}\bigr)\ge v-\frac32+\frac{j-\ell}{2}
\ge v-\frac{n_J+3}{2}.
\]
For $\max\{\ell,j\}>n_J$, we have $(\widehat T_J)_{\ell j}=0$, and \eqref{equation_return-bound} implies
\[
\vv\bigl((\widehat T_J-\Sc_v)_{\ell j}\bigr)\ge \gamma(n_J+1)-r.
\]
Both lower bounds tend to infinity since $v=u_0+(p-1)n_J$. Thus $\|\widehat T_J-\Sc_v\|\to0$, and hence $\widehat T_J\to\Sc_w$ in operator norm.

By \eqref{equation_extraction}, the truncations of $\UU$ at the same block index in all summands converge in operator norm. The determinant formula for cyclic block matrices and Theorem~\ref{theorem_serre} therefore imply
\[
D_{\UU}(Z)=D_{\Sc_w}(Z^r)=\lim_J D_{\widehat T_J}(Z^r).
\]
The Fredholm determinant is unchanged by a change of basis or extension by zero, proving \eqref{equation_limit}. At radius $p^{s/r}$ the limiting determinant has norm at least $1$, so the Gauss norms eventually agree.
\end{proof}

The operator $\mathcal T(p)$ preserves the lattice $C_{0,n_J}$ of forms with integral Fourier coefficients. Its restriction to cusp forms changes $\HH_{\mathcal T(p)}(s)$ by $O_{L}(s)$ for $s\ge0$, since the quotient has dimension at most the number of cusps and all its slopes are nonnegative.

\subsection{Slopes from modular symbols}\label{section_classical}

In this subsection we prove Proposition~\ref{proposition_sharp} in integral weight. For $\chi=1$, Lemma~\ref{lemma_limit} reduces the proof to the following estimate for $T(p)$ on cusp forms. In Section~\ref{section_half} we apply this estimate at the levels in Proposition~\ref{proposition_square-trace} to treat the half-integral weight case.

\begin{proposition}\label{proposition_classical}
Let $\psi$ be a character modulo $L$ with $\psi^2=1$, where $4\mid L$ and $p\nmid L$.
For $k\ge3$ with $(-1)^k=\psi(-1)$, let $T(p)$ act on $S_k(L,\psi)$. For $0\le s<k/2-1$ we have
\begin{equation}\label{equation_classupper}
\HH_{T(p)}(s)\le c_Ls^2+O_{p,L}(s+1).
\end{equation}
Fix $k_0\in\Z$ with $(-1)^{k_0}=\psi(-1)$ and write $k=k_0+(p-1)J$, where $J$ tends to infinity in $\mathbb R$ and to zero in $\Z_p$ through positive integers. For every sufficiently large power $P=p^j$ and all sufficiently large $J$ depending on $P$, we have
\begin{equation}\label{equation_classsharp}
\HH_{T(p)}(P)=c_L P^2+O_{p,L,k_0}(P).
\end{equation}
The implied constant is independent of $j$ and $J$.
\end{proposition}

As in Section~\ref{section_det-reduction}, we seek to bound the Gauss norm of a determinant in terms of the valuations of its matrix entries. To obtain estimates uniform in the weight $k$, we compare the action of $T(p)$ on cusp forms of level $L$ with that of a Hecke operator on partial modular symbols of level $Lp$.

The advantage of partial modular symbols is that we can choose a basis indexed by polynomial degree. Each degree contributes the same number of basis vectors, independently of $k$, and every row of degree $i$ in the Hecke matrix is divisible by $p^i$.

The main difficulty is to prove that the resulting upper bound is sharp up to a linear error. For $k_0\le1$, we use Lemma~\ref{lemma_local} to compute the exact difference between the two sides of \eqref{equation_rowupper} at $s=P+k_0-1$. For $k_0\ge2$, we reduce to the preceding case by differentiation, replacing $k_0$ by $2-k_0$.

\subsubsection{Symbols at level \texorpdfstring{$Lp$}{Lp}}\label{section_symbols}

Let $\Gamma=\Gamma_0(L)$ and $\Gamma'=\Gamma_0(Lp)$. Let $C$ consist of the cusps with even reduced denominator, including $\infty$. Then $C$ is $\Gamma$-stable and omits $0$. Since $4\mid L$, the group $\Gamma/\{\pm1\}$ is torsion-free. By Proposition~\ref{proposition_partial-free}, we may fix a $\Z[\Gamma/\{\pm1\}]$-basis $(D_\alpha)_{1\le\alpha\le r_L}$ of $\Delta_C^0$, where $r_L= I(L)/6$.

We identify $\Gamma/\Gamma'$ with $\mathbb P^1(\F_p)$ by $g\Gamma'\mapsto g\infty$. Take $g_\infty=1$ and, for $b\in\F_p$, choose $g_b\in\Gamma_1(L)$ with
\[
g_b\equiv\begin{pmatrix}b&-1\\1&0\end{pmatrix}\pmod p.
\]
Such representatives exist by surjectivity of reduction modulo $Lp$ for $\mathrm{SL}_2(\Z)$. Since
\[
\Z[\Gamma/\{\pm1\}]
=\bigoplus_{b\in\mathbb P^1(\F_p)}
g_b\Z[\Gamma'/\{\pm1\}],
\]
the divisors $D_\alpha|g_b$ form a $\Z[\Gamma'/\{\pm1\}]$-basis of $\Delta_C^0$. This basis has $d_L = (p+1)r_L=4c_L$ elements and is fixed as $k$ varies.

For $k\ge2$ with $(-1)^k=\psi(-1)$, set $\ka=k-2$. On the space $\Q_p[z]_{\le\ka}$ of polynomials over $\Q_p$ of degree at most $\ka$, we use the right action
\begin{equation}\label{equation_symbolaction}
(f|\sigma)(z) = \psi(d)^{-1}(cz+d)^\ka f(\sigma z),\qquad \sigma z=\frac{az+b}{cz+d},
\end{equation}
where $\sigma=\left(\begin{smallmatrix}a&b\\c&d\end{smallmatrix}\right)$ is an integral matrix of positive determinant, upper triangular and invertible modulo $L$. Since $(-1)^k=\psi(-1)$, the central element $-1$ acts trivially.

Let $\Symb_k$ be the space of partial modular symbols on $C$ for $\Gamma'$ with values in $\Q_p[z]_{\le\ka}$. Evaluation on the chosen basis defines an isomorphism
\[
\Symb_k \xrightarrow{\ \sim\ }
\bigl(\Q_p[z]_{\le\ka}\bigr)^{d_L},\qquad
\phi\longmapsto\bigl(\phi(D_\alpha|g_b)\bigr)_{\alpha,b}.
\]
The symbols with values in $\Z_p[z]$ correspond to the standard lattice in these coordinates. For $\sigma C\subseteq C$ and any homomorphism $\phi:\Delta_C^0\to\Q_p[z]_{\le\ka}$, we write $(\phi|\sigma)(D) = \phi(\sigma D)|\sigma$.

Let $d_p=\diag(p,1)$. By our choice of $g_0$, the matrix
\[
w_p=g_0d_p=
\begin{pmatrix}pa&b\\Lpc&pd\end{pmatrix},
\qquad pad-Lbc=1,
\]
is an Atkin--Lehner matrix at $p$ for $\Gamma_0(Lp)$ (cf.~\cite{atkin1978twists}), with $pd\equiv1\pmod L$ and $b\equiv-1\pmod p$. In particular, $w_p$ normalizes $\Gamma'$. Since $g_0\in\Gamma$ and $p$ is odd, we also have $w_pC=C$.

Under the identification $\Gamma'g^{-1}\mapsto g\infty$, the two $\Gamma'$-orbits on $\Gamma'\backslash\Gamma$ correspond to $\{\infty\}$ and $\F_p$. Thus $\Gamma'g_0^{-1}\Gamma' =\Gamma\setminus\Gamma'$. Since $d_p=g_0^{-1}w_p$ and $w_p$ normalizes $\Gamma'$, we have
\begin{equation}\label{equation_cosets}
\Gamma'd_p\Gamma'=(\Gamma\setminus\Gamma')w_p=\coprod_{u\in\F_p}\Gamma'g_u^{-1}w_p.
\end{equation}
Let $U_p'$ denote the corresponding Hecke operator on $\Symb_k$,
\[
U_p'\phi \coloneqq \sum_{u\in\F_p}\phi|g_u^{-1}w_p.
\]
In Lemma~\ref{lemma_twocopies} we relate $U_p'$ to the usual $U_p$ on cusp forms.

\begin{lemma}\label{lemma_symbol-matrix}
In the coordinates $\bigl(\phi(D_\alpha|g_b)\bigr)_{\alpha,b}$, each entry of the $d_L\times d_L$ matrix of operators representing $U_p'$ is an integral linear combination of the actions \eqref{equation_symbolaction} with
\begin{equation}\label{equation_symbolmatrices}
\sigma=\begin{pmatrix}a&b\\c&d\end{pmatrix},\qquad
\det \sigma=p,\qquad p\mid a,c,\qquad p\nmid d.
\end{equation}
The matrices $\sigma$ and the coefficients of these linear combinations can be chosen independently of $k$.
\end{lemma}
\begin{proof}
For each basis divisor $D$, expand $(g_u^{-1}w_p)D$ in the same basis over $\Z[\Gamma'/\{\pm1\}]$. By equivariance, a term $n(D'|\gamma)$ with $\gamma\in\Gamma'$ contributes
$n\,\phi(D')|\gamma g_u^{-1}w_p$ to $(U_p'\phi)(D)$. These expansions are independent of $k$. Since $g_u^{-1}w_p\equiv d_p\pmod p$ and $\gamma$ is upper triangular modulo $p$, the matrix $\sigma=\gamma g_u^{-1}w_p$ satisfies \eqref{equation_symbolmatrices}.
\end{proof}

\subsubsection{Cusp forms at level \texorpdfstring{$L$}{L}}

\begin{lemma}\label{lemma_twocopies}
For $0\le s<k/2-1$ we have
\begin{equation}\label{equation_twocopies}
0\le \HH_{U_p'\mid\Symb_k}(s)-2\HH_{T(p)\mid S_k(L,\psi)}(s)\ll_{p,L}s.
\end{equation}
\end{lemma}
\begin{proof}
We first compare partial modular symbols with cusp forms at level $Lp$. We shall prove that for every $s\ge0$,
\[
0\le \HH_{U_p'\mid\Symb_k}(s)-2\HH_{U_p'\mid S_k(Lp,\psi)}(s) \ll_{p,L}s.
\]

Let $V=\mathbb C[z]_{\le\ka}$ with the action \eqref{equation_symbolaction}. The natural map from full modular symbols to cohomology factors through restriction to $C$ \cite[\S2.3]{bellaiche2015padic},
\[
\Symb_{\Gamma'}(V)\xrightarrow{\mathrm{res}_C}\Symb_{\Gamma',C}(V)\xrightarrow{h_C}
H^1(\Gamma',V).
\]
The image of $h_C\circ\mathrm{res}_C$ consists of the classes that restrict trivially to all cusp stabilizers. Conjugation by $\diag(-1,1)$ preserves $\Gamma'$, fixes $d_p$ and leaves the character factor in \eqref{equation_symbolaction} unchanged. Thus the Eichler--Shimura isomorphism \cite[\S8]{shimura1971introduction}, with the conventions of Popa \cite[Theorem~3.1 and Remark~3.2]{popa2018trace}, yields a $U_p'$-equivariant identification
\[
\im(h_C\circ\mathrm{res}_C)=H^1_{\mathrm{par}}(\Gamma',V)
\simeq S_k(Lp,\psi)^{\oplus2}.
\]

In integral weight $k$, we use the slash operator $|_k\sigma$ with determinant factor $(\det\sigma)^{k/2}$. Since the representatives in \eqref{equation_cosets} have determinant $p$ and bottom right entry $1\bmod L$, the action on each copy of $S_k(Lp,\psi)$ is
\[
U_p'f=p^{k/2-1}\sum_{u\in\F_p}f|_k g_u^{-1}w_p.
\]

Thus $S_k(Lp,\psi)^{\oplus2}$ occurs as a subquotient of the complex analogue of $\Symb_k$. Since the spaces and operators are defined over a number field, $D_{U_p'\mid S_k(Lp,\psi)}(Z)^2$ divides $D_{U_p'\mid\Symb_k}(Z)$ over $\overline{\Q}_p$.
By the Riemann--Roch theorem,
\[
2\dim S_k(Lp,\psi)=d_L(k-1)+O_{p,L}(1)=\dim\Symb_k+O_{p,L}(1).
\]
By Lemma~\ref{lemma_symbol-matrix}, $U_p'$ preserves the integral lattice in $\Symb_k$. The remaining $O_{p,L}(1)$ eigenvalues, counted with multiplicity, therefore have nonnegative slopes. The first estimate follows from \eqref{equation_sum}.

We now reduce to level $L$. Let $W_p$ be the Atkin--Lehner operator on $S_k(Lp,\psi)$ defined by $W_pf = f|_k w_p$. With this normalization, $W_p^2=\psi(p)^{-1}$. Let $\Tr$ be the unnormalized trace to level $L$, with representatives $g_b^{-1}$ for $b\in\mathbb P^1(\F_p)$. For any integral lift of $u\in\F_p$, the congruence $w_pg_u^{-1}\equiv\left(\begin{smallmatrix}1&-u\\0&0\end{smallmatrix}\right) \pmod p$ implies that
\[
w_pg_u^{-1}=\gamma_u\begin{pmatrix}1&-u\\0&p\end{pmatrix},\qquad \gamma_u\in\Gamma'.
\]
Since the bottom right entry of $w_pg_u^{-1}$ is $1\bmod L$, that of $\gamma_u$ is $p^{-1}\bmod L$. By \eqref{equation_cosets} and this factorization, the two trace identities are
\begin{equation}\label{equation_old}
\begin{aligned}
U_p'f&=p^{k/2-1}W_p(\Tr f-f),\\
\psi(p)^{-1}U_pf&=p^{k/2-1}\bigl(\Tr(W_pf)-W_pf\bigr).
\end{aligned}
\end{equation}
In particular,
\[
U_p'W_p=\psi(p)^{-1}W_pU_p.
\]

By the Atkin--Lehner--Li decomposition \cite{li1975newforms}, the $p$-old subspace of $S_k(Lp,\psi)$ is
\[
S_k(L,\psi)\oplus V_pS_k(L,\psi).
\]
Since $W_pf=p^{k/2}V_pf$ for $f\in S_k(L,\psi)$ and $W_p^2=\psi(p)^{-1}$, this subspace is stable under $W_p$ and hence under $U_p'$ and $U_p$ by \eqref{equation_old}. As $\psi(p)$ is a unit, $U_p'$ and $U_p$ have the same slopes on this subspace. On the quotient, $U_p'=-p^{k/2-1}W_p$ has all slopes equal to $k/2-1$.

For $f\in S_k(L,\psi)$ we have
\[
U_pf=T(p)f-\psi(p)p^{k-1}V_pf,\qquad U_pV_pf=f.
\]
It follows that each eigenvalue $\beta$ of $T(p)$ on $S_k(L,\psi)$, counted with algebraic multiplicity, contributes the factor
\[
1-\beta Z+\psi(p)p^{k-1}Z^2
\]
to the determinant of $1-ZU_p$ on the $p$-old subspace. For $0\le s<k/2-1$, its logarithmic Gauss norm is
\[
\max\{0,s-\vv(\beta),2s-(k-1)\}=(s-\vv(\beta))_+.
\]
By multiplicativity of the Gauss norm and \eqref{equation_sum}, we obtain
\[
\HH_{U_p'\mid S_k(Lp,\psi)}(s)
=\HH_{T(p)\mid S_k(L,\psi)}(s).
\]
Together with the first estimate, this proves \eqref{equation_twocopies}.
\end{proof}

\subsubsection{The row bound}

For each $\sigma$ in \eqref{equation_symbolmatrices}, the coefficient of $z^i$ in $(az+b)^j(cz+d)^{\ka-j}$ is divisible by $p^i$ since $p\mid a,c$. By Lemma~\ref{lemma_symbol-matrix}, all $d_L$ rows of degree $i$ in the matrix of $U_p'$ are therefore divisible by $p^i$.

In the principal minor expansion of $D_{U_p'\mid\Symb_k}(Z)$, a minor with row degrees $i_1,\ldots,i_m$ occurs with the factor $(-Z)^m$. At radius $p^s$, the logarithmic Gauss norm of this term is at most $\sum_{j=1}^m(s-i_j)$. Since each degree occurs at most $d_L$ times, we have
\begin{equation}\label{equation_rowupper}
\HH_{U_p'\mid\Symb_k}(s)\le d_L\sum_{i\ge0}(s-i)_+.
\end{equation}
Since $d_L=4c_L$, it follows from Lemma~\ref{lemma_twocopies}
that for $0\le s<k/2-1$,
\[
\HH_{T(p)}(s)\le\frac{d_L}{2}\sum_{i\ge0}(s-i)_+=c_Ls^2+O_{p,L}(s+1).
\]
This proves \eqref{equation_classupper}.

We next consider the sharpness of \eqref{equation_rowupper}. Let $k=k_0+(p-1)J$ as in Proposition~\ref{proposition_classical}.

\begin{lemma}\label{lemma_local}
Suppose that $k_0\le1$. For every sufficiently large power $P=p^j$ and all sufficiently large $J$ depending on $P$, we have
\begin{equation}\label{equation_localarea}
\HH_{U_p'\mid\Symb_k}(n)=\frac{d_L}{2}n(n+1)-2r_Ln,
\end{equation}
where $n=P+k_0-1$.
\end{lemma}
The term $2r_Ln$ in \eqref{equation_localarea} comes entirely from the degrees below $n$.
In the bases chosen in Appendix~\ref{appendix_local}, we retain the rows and columns of degree below $n$ and divide each row of degree $i$ by $p^i$.
By Lemma~\ref{lemma_local-divisors}, the resulting block has exactly $2r_Ln$ nonunit elementary divisors, all of valuation one.

Since $P-n=1-k_0\ge0$, the monotonicity of $\HH_{U_p'\mid\Symb_k}$ and \eqref{equation_rowupper}--\eqref{equation_localarea} imply
\begin{equation}\label{equation_symbolsharp}
\HH_{U_p'\mid\Symb_k}(P)=\frac{d_L}{2}P^2+O_{p,L,k_0}(P)
\end{equation}
for $k_0\le1$.

\subsubsection{Weight reduction by differentiation}

It remains to prove \eqref{equation_symbolsharp} for $k_0\ge2$. Put $h=k_0-1$, so that
\[
k-2h=(2-k_0)+(p-1)J.
\]
At the limiting weight $k_0$, the divided derivative of order $h$
relates the action on the quotient by polynomials of degree
less than $h$ to the action in weight $2-k_0$. Its kernel has
fixed dimension and contributes only $O(s)$ to the logarithmic
Gauss norm.

\begin{lemma}\label{lemma_symbolshift}
For every fixed $s\ge h$ and all sufficiently large $J$, we have
\begin{equation}\label{equation_symbolshift}
\HH_{U_p'\mid\Symb_k}(s)=\HH_{U_p'\mid\Symb_{k_0}}(s)+\HH_{U_p'\mid\Symb_{k-2h}}(s-h).
\end{equation}
\end{lemma}
\begin{proof}
For integers $H\ge0$ and $t$ with $(-1)^t=\psi(-1)$, define $A_t^{[H]}$ by replacing the action of each $\sigma=\left(\begin{smallmatrix}a&b\\c&d\end{smallmatrix}\right)$ in the fixed linear combinations of Lemma~\ref{lemma_symbol-matrix} by the matrix
\[
\left(\psi(d)^{-1}[z^i](az+b)^j(cz+d)^{t-2-j}\right)_{0\le i,j\le H}.
\]
Here $[z^i]$ denotes the coefficient of $z^i$ in the Taylor expansion at zero. In particular, $A_t^{[t-2]}$ represents $U_p'$ on $\Symb_t$ for $t\ge2$.

Write $\partial^{[h]}=(d/dz)^h/h!$. By Bol's identity \cite{bol1949invarianten}, for every $\sigma$ in \eqref{equation_symbolmatrices} and every polynomial $f\in\Q_p[z]$, we have
\begin{equation}\label{equation_symbolderivative}
\partial^{[h]}\big((cz+d)^{k_0-2}f(\sigma z)\big)=p^h(cz+d)^{-k_0}(\partial^{[h]}f)(\sigma z).
\end{equation}

For $H\ge h$, the subspace of polynomials of degree below $h$ in each coordinate is stable under $A_{k_0}^{[H]}$. The restriction to this subspace is $U_p'$ on $\Symb_{k_0}$. On the quotient, $\partial^{[h]}$ identifies each coordinate with $\Q_p[z]_{\le H-h}$ and carries truncation at degree $H$ to truncation at degree $H-h$. By \eqref{equation_symbolderivative} the induced operator is therefore similar to $p^h A_{2-k_0}^{[H-h]}$, and
\[
\det(1-ZA_{k_0}^{[H]})=\det(1-ZU_p'\mid\Symb_{k_0})\det(1-p^h ZA_{2-k_0}^{[H-h]}).
\]
We use this similarity only for the finite truncations and pass to the limit in the determinant identity.

Since $p\mid a,c$ and $p\nmid d$, every row of degree $i$ in $A_t^{[H]}$ is divisible by $p^i$, even when $t-2-j<0$ in the coefficient formula above. Fix $s\ge0$. For $H'>H\ge s$, each principal minor omitted in the truncation from $H'$ to $H$ involves a row of degree at least $H+1$. As in
\eqref{equation_rowupper}, we obtain
\begin{equation}\label{equation_symboltail}
\big\|\det(1-ZA_t^{[H']})-\det(1-ZA_t^{[H]})\big\|_{p^s}\le p^{\,s-H-1+d_L\sum_{i\ge0}(s-i)_+}.
\end{equation}
The bound tends to zero uniformly in $t$. Hence the limit
\[
D_t(Z) = \lim_{H\to\infty}\det(1-ZA_t^{[H]})
\]
exists and defines an entire function. The finite determinant identity now implies
\begin{equation}\label{equation_symbolfactor}
D_{k_0}(Z)=\det(1-ZU_p'\mid\Symb_{k_0})\,D_{2-k_0}(p^hZ).
\end{equation}

For fixed $H$, the entries of $A_{t+(p-1)J}^{[H]}$ converge to those of $A_t^{[H]}$ as $J\to0$ in $\Z_p$, since $d^{p-1}\in1+p\Z_p$ and the binomial coefficients of each fixed degree depend continuously on $J$. Since $t+(p-1)J$ also tends to infinity in $\mathbb R$, the uniform estimate
\eqref{equation_symboltail} implies
\begin{equation}\label{equation_symbollimit}
D_t(Z)=\lim_J\det(1-ZU_p'\mid\Symb_{t+(p-1)J})
\end{equation}
in the Gauss norm on every fixed closed disc centred at zero. As $D_t(0)=1$, the Gauss norms eventually agree on each such disc.

For fixed $s\ge h$, apply \eqref{equation_symbollimit} at weights $k_0$ and $2-k_0$ on the discs of radii $p^s$ and $p^{s-h}$, respectively. Since $\|D_{2-k_0}(p^hZ)\|_{p^s}=\|D_{2-k_0}(Z)\|_{p^{s-h}}$, the assertion follows from \eqref{equation_symbolfactor} and multiplicativity of the Gauss norm.
\end{proof}

Now apply Lemma~\ref{lemma_symbolshift} with $s=P=p^j$. Since $\dim\Symb_{k_0}=d_Lh$ and $U_p'$ preserves the integral lattice, the first term on the right of \eqref{equation_symbolshift} satisfies
\[
0\le\HH_{U_p'\mid\Symb_{k_0}}(P)\le d_LhP.
\]
Since $P-h=P+(2-k_0)-1$, we may apply Lemma~\ref{lemma_local} to the second term with $2-k_0$ in place of $k_0$. For all sufficiently large $P$ and all sufficiently large $J$ depending on $P$, we obtain
\[
\begin{aligned}
\HH_{U_p'\mid\Symb_{k-2h}}(P-h)
&=\frac{d_L}{2}(P-h)(P-h+1)-2r_L(P-h)\\
&=\frac{d_L}{2}P^2+O_{p,L,k_0}(P).
\end{aligned}
\]
This proves \eqref{equation_symbolsharp} for $k_0\ge2$ as well.

\begin{proof}[Proof of Proposition~\ref{proposition_classical}]
We have already proved \eqref{equation_classupper}. For each sufficiently large $P=p^j$ we have $P<k/2-1$ once $J$ is sufficiently large. Now \eqref{equation_classsharp} follows from Lemma~\ref{lemma_twocopies} and \eqref{equation_symbolsharp}, since $d_L/4=c_L$.
\end{proof}

\begin{proof}[Proof of Proposition~\ref{proposition_sharp} in integral weight]
Suppose first that $\chi=1$. Then $J$ is integral and $\psi(-1)=(-1)^w$. Fix a sufficiently large power $P=p^j$. By Lemma~\ref{lemma_limit} and Proposition~\ref{proposition_classical} with $k_0=w$ and $k=v$, for all sufficiently large $J$ we have
\[
\HH_{\UU}(P)=\HH_{T(p)\mid S_v(L,\psi)}(P)+O_{L}(P)=c_L P^2+O_{p,L,w}(P).
\]
The first error term accounts for the quotient by cusp forms, as in Section~\ref{section_limit}.

If $\chi\ne1$, then $J\in\Z+\tfrac12$ and $d^{(p-1)J}\to\chi(d)$ for $d\in\Z_p^\times$.
We defer the proof of the corresponding estimate for this quadratic twist to Appendix~\ref{appendix_quadratic}. Combining Proposition~\ref{proposition_quadratic} with Lemma~\ref{lemma_limit}, we obtain, along a sequence $s\to\infty$,
\[
\HH_{\UU}(s)=\HH_{T(p)\mid S_v(L,\psi)}(s)+O_L(s)=c_Ls^2+O_{p,L,w}(s).
\]
\end{proof}

\subsection{Slopes from Hecke traces}\label{section_half}

We now prove Proposition~\ref{proposition_sharp} in half-integral weight. Write $v=w+(p-1)J=\la+1/2$ as in Section~\ref{section_limit}, with $\la\ge2$, and set $k=2\la$. For each prime $\ell\nmid L$, let $T(\ell)$ and $\widetilde T(\ell^2)$ denote the Hecke operators in weights $k$ and $v$, with characters $1$ and $\psi$, respectively. For $(n,L)=1$, we extend both families multiplicatively in $n$. Writing $\mathcal T(n)$ for either $T(n)$ or $\widetilde T(n^2)$, we take $\mathcal T(1)=1$ and
\[
\mathcal T(\ell^{j+1})=\mathcal T(\ell)\mathcal T(\ell^j)
-\ell^{k-1}\mathcal T(\ell^{j-1})\qquad(j\ge1).
\]
This agrees with Ueda's normalization \cite{ueda1988decomposition}.

By Lemma~\ref{lemma_limit} and the estimate for the quotient by cusp forms, it suffices to prove that
\[
\HH_{\widetilde T(p^2)\mid S_v(L,\psi)}(P)
=2c_L(P/2)^2+O_{p,L,w}(P)
\]
for every sufficiently large power $P=p^j$ and all sufficiently large $J$ depending on $P$.

The traces of the even powers of $\widetilde T(p^2)$ determine $\det(1-Z\widetilde T(p^2)^2)$ and hence the slopes of $\widetilde T(p^2)$. To apply Proposition~\ref{proposition_classical}, we express these traces in terms of Hecke traces in integral weight. This requires Ueda's trace formulas only at $n=p^{2j}$.

\subsubsection{A trace identity}

Write $L=2^\alpha D$ with $D$ odd and $\alpha\ge5$. For each positive integer $b$ with $b^2\mid D$, set
\[
L_b=\frac{b^2L}{4}\prod_{\ell\mid b}\ell^{-v_\ell(L)}.
\]
Then $L_1=L/4$ and $b^2$ is an exact divisor of $L_b$. Let $W_{b^2}$ denote the corresponding Atkin--Lehner involution, with $W_1=1$. Write $\psi_\ell$ for the $\ell$-component of $\psi$. We define $\Lambda_b$ multiplicatively by $\Lambda_1 = 1$ and, for $\ell^d\parallel D$ and $1\le e\le d/2$,
\[
\Lambda_{\ell^e} = 
\begin{cases}
1+\Leg{-1}{\ell}&2e<d,\\
\psi_\ell(-1)&2e=d.
\end{cases}
\]

\begin{proposition}\label{proposition_square-trace}
Let $\psi$ be an even character modulo $L$ with $\psi^2=1$, and let $v=\la+1/2$ and $k=2\la$ with $\la\in\Z$, $\la\ge2$. For every positive square $n$ prime to $L$ we have
\[
\tr\bigl(\widetilde T(n^2)\mid S_v(L,\psi)\bigr)
=2\sum_{b^2\mid D}\Lambda_b
\tr\bigl(W_{b^2}T(n)\mid S_k(L_b,1)\bigr).
\]
\end{proposition}

\begin{proof}
We apply Ueda's theorem \cite{ueda1991supplement} with his $k$ and $N$ equal to our $\la$ and $L$, respectively. Since $n$ is an odd square, $\xi(n)=(1-\Leg{-1}{n})/2=0$ in \cite[pp.~308--309]{ueda1991supplement}. Thus only the odd square divisors $b^2$ of $L/4$ contribute to $\Theta[k,L/4,\psi]$. The corresponding level is $L_b$, and the coefficient is $\Lambda_b$ since $\Leg{-n}{\ell}=\Leg{-1}{\ell}$ and $\psi_\ell(-n)=\psi_\ell(-1)$ for each odd prime $\ell\mid L$. Hence the right-hand side is $2\Theta[k,L/4,\psi]$.

For $\alpha\ge7$, parts~(2) and~(3) of the theorem show that the difference between the two sides is unchanged on passing to level $L/2$ with the following change of character. The odd components of $\psi$ are unchanged, and $\psi_2$ is replaced by $\Leg{2\psi_2(-1)}{\cdot}$ for $\alpha=7$ and by $\psi_2\Leg{2}{\cdot}$ for $\alpha\ge8$. The resulting character is again even and has trivial square. Part~(1) proves the identity for $\alpha=5$ and also for $\alpha=6$ if the conductor of $\psi_2$ divides $4$.

It remains to consider $\alpha=6$ with $\psi_2$ of conductor $8$. Since $\psi_2$ is either $\Leg{2}{\cdot}$ or $\Leg{-2}{\cdot}$, the $2$-component of $\psi'=\psi\Leg{2}{\cdot}$ has conductor dividing $4$. Replacing $\psi$ by $\psi'$ leaves every $\Lambda_b$ unchanged.

To compare the traces on the left, we use Ueda's trace formula \cite[Proposition~1(1)]{ueda1988decomposition}. For $\alpha=6$ and $n\equiv1\pmod4$, the scalar, parabolic and hyperbolic terms are independent of $\psi_2$ by (1.6), (1.9), (1.11) and Appendix~2, Case~(2), of that paper. In the elliptic sum (1.10), write $s^2-4n=t^2u$ with $u$ a fundamental discriminant. The only entry involving $\psi_2$ in Appendix~1, Case~(8), contains the factor $\psi_2(5)$ and requires $4\mid s$ and $u\equiv5\pmod8$. Then $t$ is even and
\[
(t/2)^2\equiv(s/2)^2-n\equiv-1\pmod4,
\]
which is impossible. Thus the two traces agree, and the identity for $\psi'$ proves the result for $\psi$.
\end{proof}

\subsubsection{From traces to slopes}

For $b^2\mid D$, let $T_b=T(p)|_{S_k(L_b,1)}$. Since $p\nmid L$, the operator $T_b$ commutes with $W_{b^2}$. Write $T_b^+$ and $T_b^-$ for the restrictions of $T_b$ to the eigenspaces of $W_{b^2}$ with eigenvalues $1$ and $-1$, respectively.

\begin{lemma}\label{lemma_halfsum}
For every $s\ge0$ we have
\begin{equation}\label{equation_halfsum}
\HH_{\widetilde T(p^2)\mid S_v(L,\psi)}(s) =2\sum_{b^2\mid D}\Lambda_b \bigl(\HH_{T_b^+}(s)-\HH_{T_b^-}(s)\bigr).
\end{equation}
\end{lemma}
\begin{proof}
Since the two families of Hecke operators satisfy the same recurrence, for every $m\ge0$ we have
\[
T(p)^{2m}=\sum_{j=0}^m a_{m,j}T(p^{2j}),\qquad\widetilde T(p^2)^{2m}=\sum_{j=0}^m a_{m,j}\widetilde T(p^{4j}),
\]
with the same coefficients $a_{m,j}$ at every level under consideration. Since $\Lambda_b$ is independent of $j$, Proposition~\ref{proposition_square-trace} at $n=p^{2j}$ implies
\[
\tr\bigl(\widetilde T(p^2)^{2m}\mid S_v(L,\psi)\bigr)
=2\sum_{b^2\mid D}\Lambda_b\tr\bigl(W_{b^2}T_b^{2m}\bigr).
\]

Each trace on the right is the difference of the traces on the two eigenspaces of $W_{b^2}$. By the formal identity $-\log\det(1-ZT)=\sum_{m\ge1}\tr(T^m)Z^m/m$,
\[
\det\bigl(1-Z\widetilde T(p^2)^2\mid S_v(L,\psi)\bigr)
=\prod_{b^2\mid D}
\left(\frac{\det(1-Z(T_b^+)^2)}
{\det(1-Z(T_b^-)^2)}\right)^{2\Lambda_b}.
\]
This identity holds over a number field and hence over $\overline{\Q}_p$. After clearing denominators, we take Gauss norms at radius $p^{2s}$. By \eqref{equation_sum}, $\HH_{T^2}(2s)=2\HH_T(s)$, so \eqref{equation_halfsum} follows from multiplicativity of the Gauss norm.
\end{proof}

\subsubsection{Atkin--Lehner eigenspaces}

We show that only $b=1$ contributes to the quadratic term in \eqref{equation_halfsum} at $s=P$. For $b>1$ the contributions of the two eigenspaces of $W_{b^2}$ cancel up to a linear error. We apply Proposition~\ref{proposition_classical} at level $L_b$ with trivial character and
\[
k_0=2w-1,\qquad k=2v-1=k_0+2(p-1)J.
\]
Here $4\mid L_b$ and $p\nmid L_b$. For either choice of $\chi$, $2J$ is a positive integer tending to zero in $\Z_p$.

\begin{lemma}\label{lemma_sign}
Suppose $b>1$. For every sufficiently large power $P=p^j$ and all sufficiently large $J$ depending on $P$, we have
\[
\HH_{T_b^\pm}(P)=\frac12 c_{L_b}P^2+O_{p,L,w}(P)
\]
for either sign.
\end{lemma}
\begin{proof}
By \eqref{equation_classsharp} with $2J$ in place of $J$,
\[
\HH_{T_b^+}(P)+\HH_{T_b^-}(P)=c_{L_b}P^2+O_{p,L,w}(P).
\]
It therefore suffices to prove the upper bound
\[
\HH_{T_b^\pm}(P)\le\frac12 c_{L_b}P^2+O_{p,L,w}(P)
\]
for each sign.

Let $\UU_b$ denote the operator of Proposition~\ref{proposition_analytic} at level $L_b$ with $k_0$ in place of $w$ and $\chi=\psi=1$. A representative of $W_{b^2}$ lies in $\mathrm{SL}_2(\Z)\diag(b^2,1)$, so the two projections of $E_{p-1}$ are
\[
E^\pm=\frac12(1\pm W_{b^2})E_{p-1}=\frac12\bigl(E_{p-1}(\tau)\pm b^{p-1}E_{p-1}(b^2\tau)\bigr).
\]
Since $p\nmid b$, we have $E^+\equiv1\pmod p$ and may take $E=E^+$ as our Hasse lift. The involution $W_{b^2}$ preserves the integral lattices since the defining isogeny has degree prime to $p$. As $W_{b^2}$ fixes $E^+$, we may choose the splittings \eqref{equation_layers} separately in the two eigenspaces.

Let $C_{0,j}^\pm$ denote the two eigenspaces of $W_{b^2}$ in $C_{0,j}$. Since $b>1$, the constant term of $E^-$ is nonzero. Multiplication by $E^+$ and $E^-$ defines injections
\[
E^+\colon C_{0,j}^\pm\hookrightarrow C_{0,j+1}^\pm,\qquad
E^-\colon C_{0,j}^\pm\hookrightarrow C_{0,j+1}^\mp.
\]
As the images lie in opposite eigenspaces,
\[
2\rank_R C_{0,j}^\pm\le\rank_R C_{0,j+1}=\frac{(p-1)I(L_b)}{12}j+O(1).
\]
For each $j$, the two ranks sum to $(p-1)I(L_b) j/12+O(1)$, so
\[
\rank_R C_{0,j}^\pm=\frac{(p-1)I(L_b)}{24}j+O(1).
\]

Let $\BB^\pm$ be the closed spans of the basis vectors of sign $\pm1$, respectively. By \eqref{equation_layers}, the number of such vectors in blocks $0,\ldots,j$ is $\rank_R C_{0,j}^\pm$. Since $T(p)$ commutes with $W_{b^2}$, the scaled matrices $\widehat T_{2J}$ in the proof of Lemma~\ref{lemma_limit} preserve $\BB^\pm$, as does their limit $\UU_b$.

For fixed $P$ and all sufficiently large $J$, the same proof applied to each sign identifies $\HH_{\UU_b|_{\BB^\pm}}(P)$ with the corresponding quantity for $T(p)$ on the $\pm1$ eigenspace in $M_k(L_b,1)$. Restriction to cusp forms can only decrease the sum in \eqref{equation_sum}. Hence
\[
\HH_{T_b^\pm}(P)\le \HH_{\UU_b|_{\BB^\pm}}(P).
\]
By \eqref{equation_extraction}, Proposition~\ref{proposition_kernel} applies to $\UU_b|_{\BB^\pm}$ with $\rho=(p-1)I(L_b)/24$. Thus
\[
\HH_{\UU_b|_{\BB^\pm}}(P)
\le \frac{\rho}{4\gamma}P^2+O_{p,L,w}(P)=\frac12 c_{L_b}P^2+O_{p,L,w}(P),
\]
as required.
\end{proof}

\begin{proof}[Proof of Proposition~\ref{proposition_sharp} in half-integral weight]
Fix a sufficiently large power $P=p^j$. By Lemma~\ref{lemma_sign}, the terms with $b>1$ in \eqref{equation_halfsum} contribute $O_{p,L,w}(P)$ in total for all sufficiently large $J$ depending on $P$. Since $W_1=1$, $\Lambda_1=1$ and $L_1=L/4$, we obtain from \eqref{equation_classsharp}
\[
\begin{aligned}
\HH_{\widetilde T(p^2)\mid S_v(L,\psi)}(P)
&=2\HH_{T_1}(P)+O_{p,L,w}(P)\\
&=2c_{L/4}P^2+O_{p,L,w}(P)\\
&=2c_L(P/2)^2+O_{p,L,w}(P),
\end{aligned}
\]
where $I(L/4)=I(L)/4$. The assertion follows from Lemma~\ref{lemma_limit} at $s=P$ and the estimate for the quotient by cusp forms.
\end{proof}

With Proposition~\ref{proposition_sharp} proved in both weights, Proposition~\ref{proposition_linear} follows by the argument in Section~\ref{section_det-reduction}. This completes the proof of Theorem~\ref{theorem_period} by Sections~\ref{section_linear-bound} and~\ref{section_aux-level}.

\subsection{Exact recurrences and growth}\label{section_exact-recurrences}

We conclude this section by extending the growth law in Theorem~\ref{theorem_period} to the recurrence errors $U^bP(U^2)F$, where $P\in K[T]$ is nonzero. We first determine when a nonzero polynomial in $U$ annihilates $F$.

\begin{proposition}\label{proposition_exact-recurrence}
Let $F$ be as in Theorem~\ref{theorem_period}. The following conditions are equivalent.
\begin{enumerate}
\item $U^AF$ is holomorphic at every cusp.
\item The $K$-span of the iterates $U^bF$, $b\ge0$, is finite-dimensional.
\item There is a nonzero polynomial $P\in K[T]$ such that $P(U)F=0$.
\end{enumerate}
\end{proposition}
\begin{proof}
The equivalence of \textup{(2)} and \textup{(3)} is immediate. By Section~\ref{section_aux-level}, conditions \textup{(1)} and \textup{(2)} are equivalent, respectively, to the holomorphy of $H$ at every cusp and the finite dimensionality of
\[
W=\operatorname{span}_K\{U_p^jH:j\ge0\}.
\]
Thus \textup{(1)} implies \textup{(2)} by Lemma~\ref{lemma_survive}. Conversely, suppose that $W$ is finite-dimensional. Then $U_pW=W$ by Lemma~\ref{lemma_survive}.

Let $B$ be the largest pole order of an element of $W$ at any cusp, measured in powers of $q$ before rescaling by the cusp width. Suppose that $B>0$. For $\gamma=\left(\begin{smallmatrix}x&y\\c&d\end{smallmatrix}\right)
\in\mathrm{SL}_2(\Z)$, write
\[
\begin{pmatrix}1&t\\0&p\end{pmatrix}\gamma=\sigma_t\begin{pmatrix}d_t&*\\0&p/d_t\end{pmatrix},\qquad d_t=\gcd(x+tc,pc)\in\{1,p\},
\]
with $\sigma_t\in\mathrm{SL}_2(\Z)$. In the expansion of $U_p\varphi$ at $\gamma\infty$, the $t$th summand scales the Fourier exponents of $\varphi$ at $\sigma_t\infty$ by $d_t^2/p$.

If $p\mid c$, then $d_t=1$ for every $t$. Since $U_pW=W$, the pole orders at such cusps
are at most $B/p$. Thus some $\varphi\in W$ has a pole of order $B$ at a cusp $x/c$ with $p\nmid c$. In the expansion of $U_p\varphi$ at $px/c$, the summand with $t=0$
has a pole of order $pB$, whereas all other summands have pole orders at most $B/p$. Hence $U_p\varphi$ has a pole of order $pB$, contrary to the maximality of $B$.
\end{proof}

\begin{proposition}\label{proposition_polynomial-growth}
Let $F$ be as in Theorem~\ref{theorem_period} and suppose that $U^AF$ has a pole at some cusp. For every nonzero $P\in K[T]$, the exponents
$\vv(U^bP(U^2)F)$
are finite for all $b\ge0$ and satisfy a relation of the form \eqref{equation_period}. Here $B,L,D$ may depend on $P$ and need not be those of Theorem~\ref{theorem_period}.
\end{proposition}
\begin{proof}
Finiteness follows from Proposition~\ref{proposition_exact-recurrence}. Retain the notation of the proof of Proposition~\ref{proposition_linear}. Since $\UU^2$ preserves $\BB_0$, the intertwining relation in Proposition~\ref{proposition_analytic} implies
\[
\vv\bigl(U^{b_0+b}P(U^2)F\bigr)=\vv\bigl(\iota\UU^bP(\UU^2)x\bigr)\qquad(b\ge0).
\]
Since $\UU$ acts nilpotently on $\NN_{\UU}$ by Propositions~\ref{proposition_kernel} and~\ref{proposition_sharp}, we have $P(\UU^2)x\notin\NN_{\UU}$. The assertion follows from Lemma~\ref{lemma_orbit}\textup{(2)} and the monotonicity of these exponents.
\end{proof}

\addtocontents{toc}{\protect\columnbreak}
\section[The ordinary lattice and congruences]{The ordinary lattice and congruences modulo prime powers}\label{section_recurrences}

We return to the alternating trace $S$ at level $M$. The proofs of Theorems~\ref{theorem_stop} and~\ref{theorem_recurrence} rest on the same estimate. For each $s\ge1$ we bound the depth beyond which the iterates of $F$ agree modulo $p^s$ with those of its ordinary part. We first identify the stable image of $\bar S$ and then apply the ordinary projector of Section~\ref{section_module-endomorphisms}.

\subsection{The ordinary projector}\label{section_periodicity}

The quotient $V/V^\circ$ records the constant terms at the cusps. By Lemma~\ref{lemma_cusps}, $U$ permutes these constants up to multiplication by units and hence acts invertibly on the quotient. Consequently,
\[
\ker(U^j|_V)=\ker(U^j|_{V^\circ}).
\]
Thus the images of the powers of $U$ on $V$ also stabilize at the index $\delta$ of \eqref{equation_delta-index}.

Write
\[
V_{\rm nil}=\ker(U^\delta|_V),\qquad
V_{\rm ord}=U^\delta V
\]
for the nilpotent part and the stable image. We have the decomposition
\[
V=V_{\rm nil}\oplus V_{\rm ord},\qquad
V^\circ=V_{\rm nil}\oplus V_{\rm ord}^\circ.
\]
Since $U$ maps each $V_i$ into $V_{1-i}$, both decompositions respect the two summands. By the surjectivity of the constant term map in Lemma~\ref{lemma_lift}, $\dim_{\kk}(V_i/V_i^\circ)=c_\nu$. Thus
\[
\dim_{\kk}(V_{\rm ord}\cap V_i)=m+c_\nu,\qquad
\dim_{\kk}(V_{\rm nil}\cap V_i^\circ)=d_i-m.
\]
The operator $U^2$ acts nilpotently on $V_{\rm nil}\cap V_i^\circ$, so $U^{2(d_i-m)+1}$ kills $V_{\rm nil}$. Hence
\[
\delta\le\min\{d_0+d_1-2m,\,2\min\{d_0-m,d_1-m\}+1\}.
\]
In particular, for fixed $N$, $\nu$ and $w\ge4$, the index $\delta$ is bounded independently of $p\nmid N$, since $u_0=w$ for all sufficiently large $p$.

Since $\bar S(\Lambda/p\Lambda)\subseteq V$ and $U$ is invertible on $V_{\rm ord}$,  we have
\begin{equation}\label{equation_stable-image}
\bar S^{\delta+1}(\Lambda/p\Lambda)=V_{\rm ord}.
\end{equation}
In the coordinates of \eqref{equation_lattice}, $\Lambda$ is a product of finite free $R$-modules. Since $\bar S$ has finite image by \eqref{equation_trace-reduction}, Lemma~\ref{lemma_ordinary-projector} applies to $S$. We use $S^2$ in the limit so that each power preserves the two summands.

\begin{definition}\label{definition_ordinary-lattice}
Let $e=e_S$ be the \emph{ordinary projector} on $\Lambda$. Then
\[
e=e_{S^2}=\lim_{n\to\infty}(S^2)^{n!}.
\]
We call its image $\Lambda_{\rm ord} = e\Lambda$ the \emph{ordinary lattice} and write $\Lambda' = (1-e)\Lambda$ for its kernel. For $i=0,1$, set
$\Lambda_{i,\rm ord} = e\Lambda_i(0)$ and
$\Lambda'_i = (1-e)\Lambda_i(0)$.
\end{definition}

\begin{lemma}\label{lemma_ordinary-lattice}
The projector $e$ commutes with $S$ and preserves both summands of $\Lambda$. Its reduction on $V$ is the projection onto $V_{\rm ord}$ along $V_{\rm nil}$. We have the $S$-stable decomposition
\[
\Lambda=\Lambda_{\rm ord}\oplus\Lambda'.
\]
The ordinary lattice $\Lambda_{\rm ord}$ is finite free over $R$ with reduction $V_{\rm ord}$. In particular, $\rank_R\Lambda_{i,\rm ord}=m+c_\nu$ for $i=0,1$. The operator $S$ acts invertibly on $\Lambda_{\rm ord}$, and
\begin{equation}\label{equation_ordinary-decay}
S^{\delta+1}\Lambda'\subseteq p\Lambda'.
\end{equation}
If $x\in\Lambda_{i,\rm ord}$ and $s\ge1$, then $x\in p^s\Lambda_{i,\rm ord}$ if and only if $\mathcal E_i x\equiv0\pmod{p^s}$.
\end{lemma}
\begin{proof}
By \eqref{equation_stable-image}, Lemma~\ref{lemma_ordinary-projector} applies with $d=\delta+1$ and stable image $V_{\rm ord}$. On $V$ the reduction of $e$ fixes $V_{\rm ord}$ and kills $V_{\rm nil}$. Finally, every primitive $x\in\Lambda_{i,\rm ord}$ reduces to a nonzero element of $V_i$. Hence $\mathcal E_i x$ has a unit coefficient by the $q$-expansion principle, and the last assertion follows by scaling.
\end{proof}
By Proposition~\ref{proposition_compact-extraction},
\[
\Lambda_{\rm ord}=S\Lambda_{\rm ord}\subseteq\BB.
\]
The operator $S$ is invertible on $\Lambda_{\rm ord}$ and its powers tend to zero on $\Lambda'$ by \eqref{equation_ordinary-decay}. By the uniqueness of the slope decomposition in Section~\ref{section_spectral}, $e$ agrees with $P_0$ on $\BB\cap\Lambda$. In particular, $\Lambda_{\rm ord}[1/p]=P_0\BB$.

By Lemma~\ref{lemma_ordinary-lattice} and \eqref{equation_trace-reduction},
\begin{equation}\label{equation_nonordinary-reduction}
(\Lambda'/p\Lambda')\cap V=V_{\rm nil},\qquad
\bar S(\Lambda'/p\Lambda')\subseteq V_{\rm nil}.
\end{equation}

\subsection{The ordinary part of \texorpdfstring{$F$}{F}}\label{section_ordinary}

\begin{lemma}\label{lemma_lift-period}
Fix a positive even integer $T_1$ such that $U^{T_1}|_{V_{\rm ord}}=1$, and set $T_s=T_1p^{s-1}$ for $s\ge1$. If $x\in\Lambda$ and $\bar x\in V$, then for $n\ge(\delta+1)s-1$,
\[
S^{n+T_s}x\equiv S^nx\equiv S^nex\pmod{p^s\Lambda}.
\]
In particular, for every $b\ge\beta+(\delta+1)s$,
\[
X_{b+T_s}\equiv X_b\pmod{p^s\Lambda},\qquad U^{b+T_s}F\equiv U^bF\pmod{p^s}.
\]
\end{lemma}
\begin{proof}
Since $\bar x\in V$, we have $\overline{(1-e)x}\in V_{\rm nil}$. Thus $S^\delta(1-e)x\in p\Lambda'$. By \eqref{equation_ordinary-decay} and \eqref{equation_module-decay},
\[
S^{(\delta+1)s-1}(1-e)x\in p^s\Lambda'.
\]
On $\Lambda_{\rm ord}$ we have $S^{T_1}\equiv1\pmod p$, so \eqref{equation_module-period} gives $S^{T_s}\equiv1\pmod{p^s}$. This proves the first assertion.

By Proposition~\ref{proposition_entry} we may take $x=X_{\beta+1}$ and $n=b-\beta-1$. Since $T_s$ is even, applying $\mathcal E_i$ with $i\equiv b\pmod2$ gives the Fourier congruence.
\end{proof}

For later use in Section~\ref{section_successive}, we restate the estimate on $\Lambda'$. If $x\in\Lambda$ and $\bar x\in V$, then for every $n\ge0$ we have
\begin{equation}\label{equation_ordinary-shift}
 S^n(1-e)x\in p^{\lfloor(n+1)/(\delta+1)\rfloor}\Lambda'.
\end{equation}

For each $s\ge1$, the integer $T_s$ divides $2(n!)$ for all sufficiently large $n$. By Lemma~\ref{lemma_lift-period}, the sequence $(U^{2(n!)}F)_{n\ge1}$ is therefore eventually constant modulo $p^s$. Hence it converges in the coefficient supremum norm.

\begin{definition}\label{definition_ordinary-part}
We call
\[
F_{\rm ord} \coloneqq \lim_{n\to\infty}(U^2)^{n!}F
\]
the \emph{ordinary part} of $F$. For $b\ge0$, define
\[
e_b(F) \coloneqq \vv\bigl(U^b(F-F_{\rm ord})\bigr).
\]
\end{definition}

The following corollary gives a quantitative form of Calegari's ordinary projection argument as presented by Ramsey \cite[\S A.2]{folsom2012elladic}.

\begin{corollary}\label{corollary_ordinary}
For $b\ge\beta+1$ with $b\equiv i\pmod2$, we have
\begin{equation}\label{equation_ordinary-expansion}
U^bF_{\rm ord}=\mathcal E_i(eX_b).
\end{equation}
Moreover, for every $s\ge1$, if $b\ge\beta+(\delta+1)s$, then
\[
U^bF\equiv U^bF_{\rm ord}\pmod{p^s}.
\]
For every $b\ge0$ and every $P\in R[T]$ with
$P(0)\in R^\times$, we have
\begin{equation}\label{equation_ordinary-valuation}
\vv\bigl(U^bP(U^2)F\bigr)
=\min\bigl\{\vv\bigl(P(U^2)F_{\rm ord}\bigr),e_b(F)\bigr\}.
\end{equation}
\end{corollary}
\begin{proof}
For $b\ge\beta+1$ with $b\equiv i\pmod2$, we have $X_b\in\Lambda_i(0)$ by Proposition~\ref{proposition_entry}. Thus
\[
\mathcal E_i(eX_b)=\lim_{n\to\infty}\mathcal E_i((S^2)^{n!}X_b)=\lim_{n\to\infty}U^{b+2(n!)}F=U^bF_{\rm ord}.
\]
The congruence now follows from Lemma~\ref{lemma_lift-period}.

Suppose that $U^bP(U^2)F\equiv0\pmod{p^s}$ for some $s\ge1$. We apply $U^{2(n!)-b}$ for large $n$ and pass to the limit to obtain $P(U^2)F_{\rm ord}\equiv0\pmod{p^s}$. Thus for $G=F-F_{\rm ord}$ and $j\ge b$, we have
\[
U^jP(U^2)G\equiv0\pmod{p^s}.
\]
Since $U^jG\to0$ and $P(0)$ is a unit, descending induction on $j$
yields $U^bG\equiv0\pmod{p^s}$. Conversely, the congruences for
$P(U^2)F_{\rm ord}$ and $U^bG$ imply $U^bP(U^2)F\equiv0\pmod{p^s}$.
\end{proof}

\phantomsection\label{index_first-periodic}%
For $s\ge1$ we call the least $b\ge0$ for which
\[
U^{b+L}F\equiv U^bF\pmod{p^s}\qquad\text{for some }L\ge1
\]
the \emph{first periodic depth} modulo $p^s$ and denote it by $r_{\rm per}(s)$. Since $U$ preserves congruences, $L$ is then a period from depth $b$ onwards. We have
\begin{equation}\label{equation_periodic-depth}
 r_{\rm per}(s)=\min\{b\ge0:e_b(F)\ge s\}\le\beta+(\delta+1)s.
\end{equation}
In fact, if $L$ is a period from depth $b$, so is $2L$, and \eqref{equation_ordinary-valuation} with $P(T)=T^L-1$ implies $e_b(F)\ge s$. Conversely, Lemma~\ref{lemma_lift-period} and the definition of $F_{\rm ord}$ imply $U^{T_s}F_{\rm ord}\equiv F_{\rm ord}\pmod{p^s}$. Hence $U^{b+T_s}F\equiv U^bF\pmod{p^s}$ whenever $e_b(F)\ge s$. In particular, we may use the same $T_s$ to test for periodicity at every depth.

For the special case $P=1$, \eqref{equation_ordinary-valuation} gives
\begin{equation}\label{equation_depth-comparison}
a_b(F)=\min\{\vv(F_{\rm ord}),e_b(F)\},\qquad
r(s)=
\begin{cases}
r_{\rm per}(s),&s\le\vv(F_{\rm ord}),\\
+\infty,&s>\vv(F_{\rm ord}).
\end{cases}
\end{equation}
Thus $F$ attains every precision if and only if $F_{\rm ord}=0$.

For instance, at $p=5$ the ordinary part of $j$ is the constant
$744$ by Example~\ref{example_modular-invariant}. Although $a_b(j)=0$
for every $b$, the exponents
\[
 e_b(j)=a_b(j-744)=b+1\qquad(b\ge1)
\]
measure the rate at which the iterates of $j$ approach $744$.

\subsection{Proofs of Theorems B and C}\label{section_cusp-lattice}

\begin{proof}[Proof of Theorem~\ref{theorem_stop}]
Whenever $r(s)$ is finite, we have $r(s)=r_{\rm per}(s)\le\beta+(\delta+1)s$ by \eqref{equation_periodic-depth}--\eqref{equation_depth-comparison}.
Hence
\begin{equation}\label{equation_fine-stop}
r(s)=\min\{0\le b\le\beta+(\delta+1)s:a_b\ge s\}.
\end{equation}

By the valence formula applied to $f^{24}$, each $f\in S_{u_i}(\Gamma_0(M),\nu^{p^i})$ is determined by its Fourier coefficients at exponents $0<x\le u_i I(M)/12$. Since these exponents lie in $\Z-p^i\rho_\infty$, we have $d_i\le\lceil u_i I(M)/12\rceil$. Since $u_i<p+3$, we obtain
\[
\delta+1\le 1+d_0+d_1
\le 1+2\left\lceil\frac{(p+3)I(M)}{12}\right\rceil=C(p,M).
\]
Together with \eqref{equation_fine-stop}, this proves \eqref{equation_stop}.
\end{proof}

\phantomsection\label{index_cusp-lattice}%
We next consider the constant terms on the ordinary lattice. For $i=0,1$, let $\Lambda_i^\circ$ consist of the $x\in\Lambda_i(0)$ for which $x/A_i$ vanishes at every cusp. By the choice of complements in \eqref{equation_split} and the fact that $E$ has constant term $1$ at every cusp, only the zeroth Katz coordinate contributes to the constant terms of $x/A_i$. By Lemma~\ref{lemma_lift}, the $c_\nu$ constant terms at the cusps with $\rho_{\aaC}\in\Z$ may be prescribed independently in $R$. All other constant terms vanish automatically. Thus $\Lambda_i^\circ$ is closed and saturated, and its reduction meets $V_i$ in $V_i^\circ$.

By Lemma~\ref{lemma_cusps}, $S$ preserves $\Lambda^\circ\coloneqq\Lambda_0^\circ\oplus\Lambda_1^\circ$, and hence so does $e$. We call
\[
 \Lambda_{i,\rm ord}^\circ\coloneqq e\Lambda_i^\circ
 =\Lambda_{i,\rm ord}\cap\Lambda_i^\circ
\]
the \emph{ordinary cusp lattice} in the $i$th summand. By \eqref{equation_trace-reduction},
$\bar S(\Lambda^\circ/p\Lambda^\circ)\subseteq V^\circ$, and $\bar S$ acts on $V^\circ$ by $U$. Thus the image of $\bar e$ on $\Lambda^\circ/p\Lambda^\circ$ is $V_{\rm ord}^\circ$, and
\begin{equation}\label{equation_ordinary-rank}
 \Lambda_{i,\rm ord}^\circ/p\Lambda_{i,\rm ord}^\circ=V_{i,\rm ord}^\circ,\qquad
 \rank_R\Lambda_{i,\rm ord}^\circ=m.
\end{equation}

For $x=(x_0,x_1)\in\Lambda'$, we have $S^nx\to0$ by \eqref{equation_ordinary-decay}. By Lemma~\ref{lemma_cusps}, $S$ merely permutes the constant terms of the local quotients $x_i/A_i$ up to multiplication by units. Thus all these terms vanish and $\Lambda'_i\subseteq\Lambda_i^\circ$. Since $x-ex\in\Lambda'_i$ for $x\in\Lambda_i(0)$, the constant term map remains surjective on $\Lambda_{i,\rm ord}$. We obtain
\[
 \Lambda_{i,\rm ord}/\Lambda_{i,\rm ord}^\circ
 \simeq \Lambda_i(0)/\Lambda_i^\circ
 \simeq R^{c_\nu}.
\]

By Lemma~\ref{lemma_ordinary-lattice}, $S$ interchanges the two components of the ordinary lattice isomorphically. The same holds for the ordinary cusp lattices, since by \eqref{equation_ordinary-rank} the restriction of $S$ is an isomorphism modulo $p$. In both cases the actions of $S^2$ are conjugate via $S$. Thus the characteristic polynomials
\begin{equation}\label{equation_recurrence-polynomial}
\begin{aligned}
 Q(T)&\coloneqq\det(TI-S^2\mid\Lambda_{i,\rm ord}),\\
 Q^\circ(T)&\coloneqq\det(TI-S^2\mid\Lambda_{i,\rm ord}^\circ)
\end{aligned}
\end{equation}
are independent of $i$. They have degrees $m+c_\nu$ and $m$, respectively, and both have unit constant terms. Since $\Lambda_{i,\rm ord}^\circ$ is stable under $S^2$ and the quotient is free, $Q^\circ$ divides $Q$, with $Q/Q^\circ$ the characteristic polynomial of $S^2$ on the quotient.

\begin{proof}[Proof of Theorem~\ref{theorem_recurrence}]
Let $s\ge1$ and $b\ge\beta+(\delta+1)s$, and take $i\equiv b\pmod2$. By Proposition~\ref{proposition_entry}, $X_b\in\Lambda_i(0)$, so $eX_b\in\Lambda_{i,\rm ord}$. Corollary~\ref{corollary_ordinary}, \eqref{equation_trace-infinity} and the Cayley--Hamilton theorem yield
\[
\begin{aligned}
U^bQ(U^2)F
&\equiv Q(U^2)U^bF_{\rm ord}\\
&=\mathcal E_i\bigl(Q(S^2)eX_b\bigr)=0\pmod{p^s}.
\end{aligned}
\]
If the constant term of $F$ vanishes at every cusp in $\Sigma$, then $X_b\in\Lambda_i^\circ$ by Propositions~\ref{proposition_orbit-sections} and~\ref{proposition_entry}. Thus $eX_b\in\Lambda_{i,\rm ord}^\circ$, and the same argument applies to $Q^\circ$.

It remains to check that both polynomials depend only on $p,M,w,\nu$ and $\chi$. As $f$ ranges over $M_{u_0}(\Gamma_0(M),\nu;R)$, the reductions of $e(gf)$ fill $V_{\rm ord}\cap V_0$ by Lemma~\ref{lemma_ordinary-lattice}. When $f$ ranges over the cusp forms, these reductions fill $V_{0,\rm ord}^\circ$. By Nakayama's lemma and \eqref{equation_ordinary-rank}, the sections $e(gf)$ therefore generate $\Lambda_{0,\rm ord}$ and $\Lambda_{0,\rm ord}^\circ$, respectively. Their Fourier expansions are
\[
 \mathcal E_0(e(gf))=\lim_{n\to\infty}(U^2)^{n!}(f/E^{z_0}).
\]
The map $\mathcal E_0$ is injective on $\Lambda_{0,\rm ord}$ by Lemma~\ref{lemma_ordinary-lattice} and intertwines $S^2$ with $U^2$ by \eqref{equation_trace-infinity}. Hence $Q$ and $Q^\circ$ are the characteristic polynomials of $U^2$ on the respective spans of these expansions. With $E=E_{p-1}$, the expansions depend neither on the choice of $g$ with multiplier $\nu^{-1}$ nor on the complements in \eqref{equation_split}. Lemma~\ref{lemma_lift} identifies the two classical lattices over any finite unramified extension of $K$ with the corresponding scalar extensions. By linearity the same holds for the spans of the displayed limits, so neither polynomial changes.
\end{proof}

Passing to the limit along $b=2(n!)$ in Theorem~\ref{theorem_recurrence}, we obtain
\begin{equation}\label{equation_ordinary-annihilator}
Q(U^2)F_{\rm ord}=0.
\end{equation}
If the constant term of $F$ vanishes at every cusp in $\Sigma$, then $Q^\circ(U^2)F_{\rm ord}=0$ as well. Thus the recurrence holds exactly for the ordinary part of $F$ even when $F$ itself admits no exact recurrence, as is the case if $U^AF$ has a pole at some cusp by Proposition~\ref{proposition_exact-recurrence}.

For example, take $F=j$ and $p=5$ as in Section~\ref{section_ordinary}. Here $M=1$, $\beta=\delta=m=0$ and $c_\nu=1$. Since $U$ fixes the constant term at infinity, we have $Q^\circ=1$ and $Q(T)=T-1$, so Theorem~\ref{theorem_recurrence} gives
\[
 U^{b+2}j\equiv U^bj\pmod{5^s}\qquad(b\ge s\ge1).
\]

\subsection{Optimality of the recurrence}\label{section_recurrence-optimality}

Throughout this subsection, let $Q\in R[T]$ be any monic polynomial with $Q(0)\in R^\times$ satisfying \eqref{equation_ordinary-annihilator}. By \eqref{equation_ordinary-valuation},
\[
 \vv\bigl(U^bQ(U^2)F\bigr)=e_b(F)\qquad(b\ge0).
\]

We first consider monic polynomials of fixed degree.

\begin{proposition}\label{proposition_monic-optimal}
Let $d=\deg Q>0$ and set $t_1=\beta+\delta+1$. If
\[
U^{t_1}F,\ U^{t_1+2}F,\ \ldots,\ U^{t_1+2d-2}F
\]
are linearly independent modulo $p$, then for every $b\ge0$ and every monic $P\in R[T]$ of degree $d$ we have
\[
\vv\bigl(U^bP(U^2)F\bigr)\le \vv\bigl(U^bQ(U^2)F\bigr).
\]
No monic polynomial of smaller degree yields a recurrence modulo $p$ at any depth.
\end{proposition}
\begin{proof}
Suppose that $U^bP(U^2)F\equiv0\pmod p$ for some $b\ge0$ and some monic $P\in R[T]$ of degree at most $d$. The congruence persists at all greater depths. By Lemma~\ref{lemma_lift-period}, the iterates of $F$ are periodic modulo $p$ from depth $t_1$ onwards. Taking a sufficiently large depth congruent to $t_1$ modulo the period, we see that the congruence holds at $t_1$ as well.

The independence hypothesis rules out $\deg P<d$ and makes the monic relation of degree $d$ unique modulo $p$. By Corollary~\ref{corollary_ordinary}, $e_{t_1}(F)\ge1$, so $Q$ gives such a relation. Hence $P\equiv Q\pmod p$ and $P(0)$ is a unit. Applying \eqref{equation_ordinary-valuation} to $P$, we obtain
\[
 \vv\bigl(U^bP(U^2)F\bigr)\le e_b(F)=\vv\bigl(U^bQ(U^2)F\bigr).
\]
If the congruence fails at the depth under consideration, the left-hand side is zero and the inequality is immediate.
\end{proof}

We now allow the degree to vary and impose only the normalization $P(0)=1$.

\begin{corollary}\label{corollary_recurrence-growth}
For every $b\ge0$ we have
\[
\vv\bigl(U^bQ(U^2)F\bigr)=e_b(F)=\max_{\substack{P\in R[T]\\P(0)=1}}\vv\bigl(U^bP(U^2)F\bigr).
\]
The polynomial $Q/Q(0)$ attains the maximum at every depth. If $\lambda_p(F)>0$, then $e_b(F)=a_b(F)$ for every $b\ge0$.

If $U^AF$ has a pole at some cusp, then $e_b(F)$ is finite for every $b\ge0$ and the limit
\[
\lambda_Q(F) \coloneqq \lim_{b\to\infty}\frac{e_b(F)}{b}
\]
exists and is a rational number at least $1/(\delta+1)$. Moreover, $e_b(F)-b\lambda_Q(F)$ is eventually periodic.
\end{corollary}
\begin{proof}
By \eqref{equation_ordinary-valuation}, the precision for every $P$ with $P(0)=1$ is at most $e_b(F)$. Since $Q(0)$ is a unit, $Q/Q(0)$ attains this bound. If $\lambda_p(F)>0$, then $F_{\rm ord}=0$ and hence $e_b(F)=a_b(F)$.

Suppose now that $U^AF$ has a pole at some cusp. By Proposition~\ref{proposition_polynomial-growth} with $P=Q$, each $e_b(F)$ is finite. The same proposition gives $e_{b+L}(F)=e_b(F)+D$ for all sufficiently large $b$. Thus $\lambda_Q(F)=D/L$ and the periodicity follows. For $s\ge1$, Corollary~\ref{corollary_ordinary} gives $e_{\beta+(\delta+1)s}(F)\ge s$, whence $\lambda_Q(F)\ge1/(\delta+1)$.
\end{proof}

For a fixed $F$, the ordinary part determines the least degree of a polynomial attaining the optimal precision at every depth.

\begin{proposition}\label{proposition_individual-recurrence}
The space $W_F\coloneqq K[U^2]F_{\rm ord}$ is finite-dimensional. Let $Q_F$ be the minimal polynomial of $U^2$ on $W_F$, with $Q_F=1$ if $F_{\rm ord}=0$. Then $Q_F\in R[T]$, $Q_F(0)\in R^\times$ and $Q_F\mid Q$. For every $P\in R[T]$ with $P(0)\in R^\times$, the following conditions are equivalent.
\begin{enumerate}
\item $\vv\bigl(U^bP(U^2)F\bigr)=e_b(F)$ for every $b\ge0$.
\item $P(U^2)F_{\rm ord}=0$.
\item $Q_F\mid P$ in $R[T]$.
\end{enumerate}
In particular, $Q_F/Q_F(0)$ is the unique polynomial of least degree with constant term $1$ attaining the maximum in Corollary~\ref{corollary_recurrence-growth} at every depth.
\end{proposition}

\begin{proof}
By \eqref{equation_ordinary-annihilator}, $W_F$ is finite-dimensional and $Q_F$ divides $Q$ in $K[T]$. Since both polynomials are monic, we have $Q_F,Q/Q_F\in R[T]$ and hence
$Q_F(0)\in R^\times$. As $F_{\rm ord}$ generates $W_F$ over $K[U^2]$, conditions \textup{(2)} and \textup{(3)} are equivalent.

By \eqref{equation_ordinary-valuation}, equality in \textup{(1)} at depth $b$ holds precisely when
\[
 \vv\bigl(P(U^2)F_{\rm ord}\bigr)\ge e_b(F).
\]
Since $e_b(F)\to+\infty$, conditions \textup{(1)} and \textup{(2)} are equivalent. The last assertion follows from \textup{(3)} by normalization.
\end{proof}

Returning to the polynomials of Theorem~\ref{theorem_recurrence}, we have $Q_F\mid Q$ for every $F$. If the constant term of $F$ vanishes at every cusp in $\Sigma$, then $Q_F\mid Q^\circ$ as well.

\section{Positive slopes and exact divisibility}\label{section_positive-slopes}

We now turn to the optimality of the exponents in the partition congruences of Section~\ref{section_main-results}. Let $F=1/\eta$. By Corollary~\ref{corollary_recurrence-growth}, the exponent $e_b(F)=\vv(U^b(F-F_{\rm ord}))$ coincides with $a_b(F)$ at $p=5,7,11$ and measures the error in the recurrence of Atkin and O'Brien at $p=13$. Thus, for all four primes and every $b\ge1$, these congruences give
\[
e_b(F)\ge 1+\left\lceil\frac{b-1}{\delta+1}\right\rceil.
\]
We shall see that in each case equality at depth $3$ implies equality at every depth $b\ge1$.

\phantomsection\label{index_positive-entry}%
More generally, we study the exact values of $e_b(F)$ for arbitrary $F$ as in Section~\ref{section_notation}. These exponents also determine the first periodic depths $r_{\rm per}(s)$ by \eqref{equation_periodic-depth}. Set
\[
x_F\coloneqq(1-e)X_{\beta+1}.
\]
By \eqref{equation_ordinary-expansion}, for every $n\ge0$ we have
\begin{equation}\label{equation_positive-orbit}
e_{\beta+1+n}(F)=\vv(\mathcal E S^nx_F).
\end{equation}

We first obtain successive lower bounds for the positive slopes of $S$ and compare the divisibility of the corresponding slope components with that of their Fourier coefficients. When the bounds reach the growth rate of $e_b(F)$ and this rate is at
most $1/2$, we show how to determine the exact divisibility exponents from a single precision. We then specialize to the initial slope bound $1/(\delta+1)$ and derive the dimension criterion underlying the test at depth $3$.

\subsection{Successive slope bounds}\label{section_successive}

The ordinary decomposition of Section~\ref{section_periodicity} separates the slope-zero subspace and gives a positive lower bound for the remaining slopes. To repeat this argument at a rational lower bound $h$, we apply the ordinary projector to a normalized power of $S$.

Let $L$ be an $S$-stable direct summand of $\Lambda$ preserved by the projections onto $\Lambda_0(0)$ and $\Lambda_1(0)$. We write $\bar L=L/pL$ and denote the image of a submodule $A\subseteq L$ in $\bar L$ by $\bar A$. Let $Z$ be a submodule with $SL\subseteq Z\subseteq L$. For $h=\mu/q\ge0$ in lowest terms, suppose that for every $m\ge1$,
\begin{equation}\label{equation_shifted-bound}
 S^{m-1}Z\subseteq p^{\lfloor mh\rfloor}L.
\end{equation}
For $Z=SL$ this is the usual estimate $S^mL\subseteq p^{\lfloor mh\rfloor}L$. We allow a larger $Z$ to retain the gain of one iteration in \eqref{equation_ordinary-shift}.

Since $SL\subseteq Z$, \eqref{equation_shifted-bound} at $m=q$ shows that the operator
\begin{equation}\label{equation_slope-operator}
 T\coloneqq p^{-\mu}S^q
\end{equation}
preserves $L$ and maps $Z$ into $SL$. By Proposition~\ref{proposition_compact-extraction}, $S^qL$ has finite image modulo $p^{\mu+1}\Lambda$. Since $L$ is saturated, $\bar T$ has finite image on $\bar L$. With $e_T$ as in Lemma~\ref{lemma_ordinary-projector}, set
\[
C_h= e_TL,\qquad L'=(1-e_T)L.
\]
For a nonzero eigenvalue $\lambda$ of $S$, the corresponding eigenvalue $p^{-\mu}\lambda^q$ of $T$ is a unit precisely when $\vv(\lambda)=h$.

Set $Z'= Z\cap L'$ and let $r,c$ be as in \eqref{equation_slope-residue}. To sharpen \eqref{equation_shifted-bound} on $Z'$, we consider the indices $m=r+kq$ with $k\ge0$, for which the gap between $mh$ and the next larger integer is minimal.
\phantomsection\label{index_slope-action}%
Since $\lfloor rh\rfloor=c$, we have $p^{-c}S^{r-1}Z\subseteq L$ by \eqref{equation_shifted-bound}. Its image in $\bar L$ is stable under $\bar T$ since $TZ\subseteq Z$. Define
\[
H_h\coloneqq\overline{p^{-c}S^{r-1}Z},\qquad \Theta_h\coloneqq\bar T|_{H_h}.
\]
For $z\in Z$ and $k\ge0$ we have
\begin{equation}\label{equation_successive-reduction}
\overline{p^{-c-k\mu}S^{r+kq-1}z}=\Theta_h^k\bigl(\overline{p^{-c}S^{r-1}z}\bigr).
\end{equation}
For $m=r+kq$ we have $\lfloor mh\rfloor=c+k\mu$. Hence the right-hand side vanishes precisely when
\[
S^{m-1}z\in p^{\lfloor mh\rfloor+1}L.
\]
For the given $L$ and $Z$, let $\delta(h)$ be the least $k\ge0$ for which $\Theta_h^kH_h=\Theta_h^{k+1}H_h$. This index exists since $\Theta_h$ has finite image, even if $H_h$ is infinite-dimensional.

\begin{theorem}\label{theorem_successive}
Under \eqref{equation_shifted-bound}, we have the decompositions
\[
L=C_h\oplus L',\qquad Z=SC_h\oplus Z'.
\]
The first is $S$-stable and respects the two summands of $\Lambda$. The lattice $C_h$ is finite free over $R$, and $C_h[1/p]$ is the slope-$h$ subspace of $S$ on $L[1/p]\cap\BB$. Moreover,
\begin{equation}\label{equation_slope-rank}
\rank_R C_h=q\dim_{\kk}\Theta_h^{\delta(h)}H_h .
\end{equation}
Let $h'=\mu'/q'$, where
\begin{equation}\label{equation_next-slope}
\mu'= c+1+\delta(h) \mu,\qquad q'= r+\delta(h) q.
\end{equation}
Then $q\mu'-\mu q'=1$, and for every $m\ge1$,
\begin{equation}\label{equation_next-bound}
S^{m-1}Z'\subseteq p^{\lfloor mh'\rfloor}L'.
\end{equation}
In particular, every slope of $S$ on $L'[1/p]\cap\BB$ is at least $h'>h$.
\end{theorem}

\begin{proof}
Since $e_T$ commutes with $S$ and $e_T=e_{T^2}$, the decomposition of $L$ is $S$-stable and respects both summands of $\Lambda$. By \eqref{equation_projector-entry}, $e_TZ=SC_h\subseteq Z$, whence $Z=SC_h\oplus Z'$.

Set $Y=L[1/p]\cap\BB$. By saturation, the unit ball of $Y$ is $L\cap\BB$, which is closed in $\BB$ since $L$ is a direct summand of $\Lambda$. Thus $Y$ is a closed $S$-stable subspace of $\BB$. By Lemma~\ref{lemma_ordinary-projector}, $C_h$ is finite free over $R$, $T$ acts invertibly on $C_h$ and some power of $T$ maps $L'$ into $pL'$. Since $SL\subseteq\BB$, we have $C_h=TC_h\subseteq Y$. It follows that $C_h[1/p]$ is the slope-zero subspace of $T$ on $Y$, hence the slope-$h$ subspace of $S$ by \eqref{equation_slope-operator}.

Applying $p^{-c}S^{r-1}$ to the decomposition of $Z$ and reducing modulo $pL$, we obtain from \eqref{equation_projector-restriction}
\begin{equation}\label{equation_slope-kernel}
\Theta_h^{\delta(h)}H_h=\overline{p^{-c}S^rC_h},\qquad\ker\Theta_h^{\delta(h)}=\overline{p^{-c}S^{r-1}Z'}.
\end{equation}
Since $TC_h=C_h$, we have $S^qC_h=p^\mu C_h$. The estimates on $S^nL$ restrict to $C_h$ by saturation. Thus Corollary~\ref{corollary_rational-filtration} applies to $C_h$, and \eqref{equation_rational-kernel} gives \eqref{equation_slope-rank}.

For $z\in Z'$, the second equality in \eqref{equation_slope-kernel} shows that the right-hand side of \eqref{equation_successive-reduction} vanishes at $k=\delta(h)$. By \eqref{equation_next-slope} and $SL'\subseteq Z'$, we obtain
\[
S^{q'}L'\subseteq S^{q'-1}Z'\subseteq p^{\mu'}L'.
\]
Now $q\mu'-\mu q'=q(c+1)-\mu r=1$. For $1\le m<q'$ we have
\[
0<mh'-mh=\frac{m}{qq'}<\frac1q,
\]
so $\lfloor mh'\rfloor=\lfloor mh\rfloor$. This proves \eqref{equation_next-bound} for $1\le m\le q'$. The inclusion $S^{q'}L'\subseteq p^{\mu'}L'$ extends the estimate from $m$ to $m+q'$ and gives the asserted lower bound for the slopes.
\end{proof}

Since $SL'\subseteq Z'\subseteq L'$ and \eqref{equation_next-bound} has the same form as \eqref{equation_shifted-bound}, we may iterate Theorem~\ref{theorem_successive} to obtain
\[
(L,Z,h)\longmapsto(L',Z',h')\longmapsto(L'',Z'',h'')\longmapsto\cdots.
\]
At each step we separate the slope-$h$ subspace and continue on the complementary summand with the improved lower bound
\[
h'=h+\frac1{qq'}.
\]
If $C_h=0$, both $L$ and $Z$ remain unchanged, but the lower bound still increases strictly.

For $x\in Z$, we retain $e_Tx\in SC_h$ and apply the next step to $(1-e_T)x\in Z'$.

We now start the iteration at slope zero. Take $L=\Lambda$ and
\[
Z=\{x\in\Lambda:\bar x\in V\}.
\]
By \eqref{equation_trace-reduction}, $S\Lambda\subseteq Z$, and \eqref{equation_shifted-bound} holds with $h=0$. In this case $T=S$, so Theorem~\ref{theorem_successive} recovers the ordinary decomposition of Lemma~\ref{lemma_ordinary-lattice}.

Since $r=1$ and $c=0$, we have $H_0=V$ and $\Theta_0=U$. Thus $\delta(0)=\delta$, and \eqref{equation_next-slope} gives the first step of the iteration
\[
(\Lambda,Z,0)\longmapsto\left(\Lambda',Z',\frac1{\delta+1}\right),
\]
where, by \eqref{equation_nonordinary-reduction},
\begin{equation}\label{equation_initial-positive}
 Z'=Z\cap\Lambda'=\{x\in\Lambda':\bar x\in V_{\rm nil}\}.
\end{equation}
Thus we recover the initial slope bound $1/(\delta+1)$. By Proposition~\ref{proposition_entry}, $X_{\beta+1}\in Z$. The component that remains after the first step is therefore
\[
x_F=(1-e)X_{\beta+1}\in Z'.
\]

\subsection{Fourier valuations}\label{section_slope-fourier}

We retain the notation of Theorem~\ref{theorem_successive} and suppose $h>0$. As in Corollary~\ref{corollary_rational-filtration}, let $D=p^{c+1-\mu}S^{q-r}$ on $C_h$. By \eqref{equation_rational-order}, the $D$-order of $y\in C_h$ determines $v_{C_h}(S^ny)$. The Fourier valuation can be larger, since the higher Katz coordinates carry additional powers of $p$ in the Fourier expansion.

\begin{lemma}\label{lemma_slope-isometry}
If $0<h\le1/2$, then for $o\in\Lambda_{\rm ord}$ and $y\in C_h$ we have
\[
\vv\bigl(\mathcal E(o+y)\bigr)=\min\{v_{\Lambda_{\rm ord}}(o),v_{C_h}(y)\}.
\]
\end{lemma}
\begin{proof}
If $\mathcal E y\equiv0\pmod p$, then $\mathcal E Sy\equiv0\pmod p$. As noted in the proof of Proposition~\ref{proposition_entry}, $\overline{\mathcal E}$ is injective on $V$. Since $Sy$ reduces into $V$, we have $\bar S\bar y=0$. Since $2\mu\le q$, it follows from Corollary~\ref{corollary_rational-filtration} and \eqref{equation_trace-reduction} that
\[
 \bar y\in\ker(\bar S|_{\bar C_h})\subseteq\bar S\bar C_h\subseteq V.
\]
Hence $\bar y=0$ by the injectivity of $\overline{\mathcal E}$ on $V$.

The reductions of $\mathcal E\Lambda_{\rm ord}$ and $\mathcal E C_h$ intersect trivially, since $U$ acts invertibly on the former and nilpotently on the latter ($S^qC_h=p^\mu C_h$). The result follows by scaling as in Lemma~\ref{lemma_ordinary-lattice}.
\end{proof}

We now apply the iteration of Section~\ref{section_successive} to $x_F$, starting with the submodule in \eqref{equation_initial-positive}. At a step with lower bound $h>0$ and $x_F\in Z$, write
$x_F=y+z$,
where $y=e_Tx_F\in SC_h$ and $z\in Z'$. For every $n\ge0$, we obtain from \eqref{equation_next-bound} the lower bound
\begin{equation}\label{equation_remainder-fourier}
\vv(\mathcal E S^nz)\ge\lfloor(n+1)h'\rfloor.
\end{equation}
If $y=0$, then $x_F=z\in Z'$ and we may proceed to the next step. Moreover, by \eqref{equation_positive-orbit} and \eqref{equation_remainder-fourier},
\[
\liminf_{b\to\infty}\frac{e_b(F)}b\ge h'>h.
\]
Suppose now that $y\ne0$. Since $\mathcal E$ is bounded and injective on $C_h[1/p]$ by Proposition~\ref{proposition_compact-extraction}, Lemma~\ref{lemma_orbit} implies that
\[
 \vv(\mathcal E S^ny)=nh+O_y(1).
\]
As $h'>h$, the Fourier valuation of $S^nz$ is strictly larger for all sufficiently large $n$. Thus, for $n=b-\beta-1$ sufficiently large,
\begin{equation}\label{equation_projection-fourier}
 e_b(F)=\vv(\mathcal E S^ny)=bh+O_F(1).
\end{equation}
Consequently, the first nonzero projection occurs precisely when the successive lower bounds reach the growth rate of $e_b(F)$. When $h\le1/2$, Lemma~\ref{lemma_slope-isometry} determines the Fourier valuation in \eqref{equation_projection-fourier} exactly.

\begin{corollary}\label{corollary_positive-floor}
Suppose that the first nonzero projection $y=e_Tx_F$ occurs at $0<h=\mu/q\le1/2$. Set $J=\ord_D(y)-\mu(\beta+1)$. Then for all sufficiently large $b$ and $s$ we have
\begin{equation}\label{equation_positive-exact}
e_b(F)=\left\lfloor\frac{\mu b+J}{q}\right\rfloor,\qquad
r_{\rm per}(s)=\left\lceil\frac{qs-J}{\mu}\right\rceil .
\end{equation}
The least eventual period of $e_b(F)-bh$ is $q$. If $F_{\rm ord}=0$, these conclusions hold with $a_b(F)$ and $r(s)$ in place of $e_b(F)$ and $r_{\rm per}(s)$.
\end{corollary}
\begin{proof}
For all sufficiently large $b$, Lemma~\ref{lemma_slope-isometry} identifies the Fourier valuation in \eqref{equation_projection-fourier} with $v_{C_h}(S^ny)$, where $n=b-\beta-1$. Thus \eqref{equation_rational-order} gives
\[
e_b(F)=\left\lfloor\frac{\mu n+\ord_D(y)}q\right\rfloor=\left\lfloor\frac{\mu b+J}q\right\rfloor.
\]
The second formula follows by taking the least $b$ for which $e_b(F)\ge s$.

The first formula gives $q$ as an eventual period of $e_b(F)-bh$. It is minimal since every eventual period $L$ satisfies $Lh\in\Z$. The last assertion follows from \eqref{equation_depth-comparison}.
\end{proof}

\subsection{Exact depths from a single precision}\label{section_sharpness}

The constant $J$ in \eqref{equation_positive-exact} is defined in terms of the projection $e_Tx_F$. We now show how to recover $J$ from $q$ consecutive iterates modulo a single power of $p$, without computing this projection. The same test gives an explicit depth and precision from which the two formulas hold.

Consider a step of Theorem~\ref{theorem_successive} with $0<h=\mu/q\le1/2$ and $x_F\in Z$. Retain the decomposition $x_F=y+z$ of Section~\ref{section_slope-fourier} and let $h'=\mu'/q'$ be the next lower bound.

Fix a precision $s\ge1$. By \eqref{equation_remainder-fourier}, the contribution of $z$ vanishes modulo $p^s$ as soon as $(b-\beta)h'\ge s$. We therefore set
\[
b_s=\beta+\left\lceil\frac{s}{h'}\right\rceil.
\]
For $b\ge b_s$, the Fourier expansion of $S^{b-\beta-1}x_F$ modulo $p^s$ is determined by $y$ alone. Thus Lemma~\ref{lemma_slope-isometry} and \eqref{equation_rational-order}
give
\begin{equation}\label{equation_step-test}
\min\{e_b(F),s\}
=\min\left\{
\left\lfloor\frac{\mu(b-\beta-1)+\ord_D(y)}{q}\right\rfloor,s
\right\},
\end{equation}
where the right-hand side is $s$ if $y=0$.

\begin{corollary}\label{corollary_one-precision}
If $e_{b_s+q-1}(F)<s$ for some $s$, then the formulas in \eqref{equation_positive-exact} hold from depth $b_s$ and precision $s$ onwards, respectively, with
\[
J=\max_{b_s\le b<b_s+q}\{q e_b(F)-\mu b\}.
\]
If $e_Tx_F\ne0$, the inequality $e_{b_s+q-1}(F)<s$ holds for all sufficiently large $s$.
\end{corollary}
\begin{proof}
For $b_s\le b<b_s+q$ we have $e_b(F)<s$ by monotonicity. Thus \eqref{equation_step-test} yields
\[
e_b(F)=\left\lfloor\frac{\mu b+J}{q}\right\rfloor,
\qquad J=\ord_D(y)-\mu(\beta+1).
\]
Since $\mu b+J$ runs through all residue classes modulo $q$, the maximum of $qe_b(F)-\mu b$ is $J$.

When $b$ increases by $q$, the valuation of the contribution of $y$ increases by exactly $\mu$, whereas the lower bound for the contribution of $z$ increases by at least $\mu$ since $qh'>\mu$. Thus in each residue class the contribution of $y$ continues to have strictly smaller valuation than that of $z$. This proves the formula for $e_b(F)$ for all $b\ge b_s$. Since $e_{b_s}(F)<s$, inversion gives the formula for $r_{\rm per}$ at every precision at least $s$. Finally, if $y\ne0$, then $e_{b_s+q-1}(F)=(h/h')s+O_F(1)$ by Corollary~\ref{corollary_positive-floor}, and $h/h'<1$.
\end{proof}

By \eqref{equation_positive-orbit} and \eqref{equation_shifted-bound},
we have
\[
r_{\rm per}(s)\le\beta+\lceil s/h\rceil.
\]
On the other hand, the proof of Corollary~\ref{corollary_rational-filtration} shows that
$y\in SC_h=D^\mu C_h$, so $\ord_D(y)\ge\mu$. The next corollary relates equality in these two bounds.

\begin{corollary}\label{corollary_recurrence-sharp}
Let $k\ge\delta(h)$ and set $s_0=c+1+k\mu$.
The following conditions are equivalent.
\begin{enumerate}
\item $\ord_D(y)=\mu$.
\item $r_{\rm per}(s)=\beta+\lceil s/h\rceil$
for every $s\ge1$.
\item Equality in \textup{(2)} holds at $s=s_0$.
\end{enumerate}
In particular, taking $k=\delta(h)$ gives $s_0=\mu'$.
\end{corollary}
\begin{proof}
Suppose $\ord_D(y)=\mu$. For $s\ge1$ set $m=\lceil s/h\rceil-1$. By \eqref{equation_rational-order},
\[
v_{C_h}(S^{m-1}y)=\lfloor mh\rfloor=s-1.
\]
By \eqref{equation_shifted-bound}, $p^{1-s}S^{m-1}x_F$ lies in $L$. Its projection onto $C_h$ has nonzero reduction by the equality above. If $m\ge2$, then $(m-1)h\ge s-1$ since $2h\le1$. Thus \eqref{equation_shifted-bound} places this vector in $SL$, so it reduces into $V$. If $m=1$, it is $x_F$ and the same conclusion holds. The injectivity of $\overline{\mathcal E}$ on $V$ now gives $e_{\beta+m}(F)=s-1$, proving \textup{(2)}.

Clearly \textup{(2)} implies \textup{(3)}. Conversely, for $m=r+kq$ we have $\mu m=qs_0-1$ and $m\ge q'$. Since $h'-h=1/(qq')$, we have $mh'\ge s_0$ and
$\lceil s_0/h\rceil=m+1$. By \textup{(3)}, $e_{\beta+m}(F)<s_0$. Hence \eqref{equation_step-test} implies
\[
\mu(m-1)+\ord_D(y)<qs_0=\mu m+1.
\]
Thus $\ord_D(y)\le\mu$, proving \textup{(1)}.
\end{proof}

\subsection{Attaining the initial slope bound}\label{section_initial-slope}

We now determine when $e_b(F)/b$ tends to the initial slope bound $1/(\delta+1)$ and describe the eventual behavior of $e_b(F)$ in this case.

\phantomsection\label{index_initial-projector}%
In Theorem~\ref{theorem_successive}, take $L=\Lambda'$ and let $Z$ be the submodule defined in \eqref{equation_initial-positive}. We write $\widetilde S$ for $T$ and $P_{\rm init}$ for its ordinary projector. Thus
\[
\widetilde S=p^{-1}S^{\delta+1}\big|_{\Lambda'},\qquad
P_{\rm init}=e_{\widetilde S}=\lim_{n\to\infty}(\widetilde S^2)^{n!}.
\]
\phantomsection\label{index_initial-lattice}%
Set $\Lambda_{\rm init}\coloneqq P_{\rm init}\Lambda'$. Together with Lemma~\ref{lemma_ordinary-lattice}, this splitting of $\Lambda'$ gives the $S$-stable direct sum
\[
\Lambda=\Lambda_{\rm ord}\oplus\Lambda_{\rm init}
\oplus(1-P_{\rm init})\Lambda'.
\]
By Theorem~\ref{theorem_successive}, $\Lambda_{\rm init}$ spans the slope-$1/(\delta+1)$ subspace of $S$. Since $\widetilde S$ acts invertibly on $\Lambda_{\rm init}$,
\[
S^{\delta+1}\Lambda_{\rm init}=p\Lambda_{\rm init}.
\]
\phantomsection\label{index_sorder}%
We use the order $\ord_S$ on this lattice as in Section~\ref{section_module-endomorphisms}. Set $y=P_{\rm init}x_F$. By Theorem~\ref{theorem_successive}, we have $y\in S\Lambda_{\rm init}$.

\begin{theorem}\label{theorem_initial-period}
We have
\[
\lim_{b\to\infty}\frac{e_b(F)}{b}=\frac1{\delta+1} \quad\text{if and only if}\quad y\ne0.
\]
Suppose $y\ne0$ and set $J=\ord_S(y)-\beta-1$.
If $\delta\ge1$ or $u_0\ne4$, then for all
sufficiently large $b$ and $s$ we have
\begin{align}
e_b(F)&=\left\lfloor\frac{b+J}{\delta+1}\right\rfloor,\label{equation_initial-exponent}\\
r_{\rm per}(s)&=(\delta+1)s-J.\notag
\end{align}
In this case the least eventual period of $e_b(F)-b/(\delta+1)$ is $\delta+1$.

If $\delta=0$ and $u_0=4$, then $e_b(F)-b$ is eventually periodic with values in $\{J,J+1\}$.
\end{theorem}

For $\delta\ge1$, the initial slope bound is at most $1/2$, so Corollary~\ref{corollary_positive-floor} applies when $y\ne0$. For $\delta=0$, Lemma~\ref{lemma_slope-isometry} does not apply at slope $1$. We return to the matrix estimate \eqref{equation_matrix} to determine the possible Fourier valuations. The next two lemmas will also be used in Section~\ref{section_dimension-test}.

\begin{lemma}\label{lemma_scaled-blocks}
Let $j=1-i$. In the scaled Katz coordinates of \eqref{equation_lattice}, block row $3$ of $S_i$ vanishes modulo $p^2$ if $\ell_j>4$. Among the blocks $(r,n)$ with $r\ge1$ and $n\ge2$, only
\[
(r,n)=(1,3),\ (2,2),\ (2,3)
\]
can be nonzero modulo $p^2$. The first two require $\ell_j=4$.
\end{lemma}
\begin{proof}
For $r\ge1$ set $k=\lceil r/2\rceil-1+\lfloor n/2\rfloor$. By \eqref{equation_matrix}, block $(r,n)$ has valuation at least
\[
k-\left\lfloor\frac{r+n-\ell_j}{p+1}\right\rfloor \ge k-\left\lfloor\frac{2k-1}{p+1}\right\rfloor ,
\]
since $r+n\le2k+3$ and $\ell_j\ge4$. The last expression is at least $2$ for $k\ge2$. For $k=1$, a nonzero block modulo $p^2$ requires $r+n\ge\ell_j$. In block row $3$ this leaves only $n=1$ with $\ell_j=4$. For $n\ge2$ it leaves precisely the three possibilities in the statement.
\end{proof}

\begin{lemma}\label{lemma_divided-trace}
Suppose $u_0\ne4$. Let $x\in\Lambda'_i$ satisfy $\mathcal E_i x\equiv0\pmod p$. If $\ell_i>4$, suppose also that the scaled Katz coordinate of $x$ at index $3$ vanishes modulo $p$. Then for $j=1-i$ we have
\[
u=Sx/p\in\Lambda'_j,\qquad\overline{\mathcal E_j u}\in V_{\rm nil}\cap V_j^\circ.
\]
Only the scaled Katz coordinates of $u$ at indices $0$ and $2$ can be nonzero modulo $p$. In particular, $\mathcal E\widetilde S x\equiv0\pmod p$.
\end{lemma}
\begin{proof}
By \eqref{equation_nonordinary-reduction}, $Sx$ reduces into $V_{\rm nil}$. Since $\mathcal E_j Sx=U\mathcal E_i x\equiv0\pmod p$ and $\overline{\mathcal E_j}$ is injective on $V_j$, we have $Sx\in p\Lambda'_j$. By Lemma~\ref{lemma_fourier-norm}, the coordinates of $x$ at indices $0$ and $1$ vanish modulo $p$. By Lemma~\ref{lemma_rows}, their contributions to $Sx$ at positive indices vanish modulo $p^2$. Lemma~\ref{lemma_scaled-blocks} shows that the remaining block columns contribute nothing to $u$ modulo $p$ at indices $r>2$. A contribution at index $1$ can only come from block $(1,3)$ with $\ell_j=4$.

In this case $\ell_i>4$ by \eqref{equation_ell}, since $\ell_0=\ell_1=4$ would force $u_0=u_1=4$. The assumption on the coordinate of $x$ at index $3$ therefore rules out this contribution.

Only the coordinate at index $0$ contributes to $\mathcal E_j u$ modulo $p$, so $\overline{\mathcal E_j u}\in V_j$. By \eqref{equation_ordinary-decay}, $U^{\delta+1}$ kills this reduction. Hence it lies in $V_{\rm nil}\cap V_j^\circ$ and is killed by $U^\delta$. Since $\widetilde S x=S^\delta u$, this proves the last assertion.
\end{proof}

\begin{lemma}\label{lemma_slope-one-norm}
Suppose $\delta=0$. For $i=0,1$, every primitive vector $u\in\Lambda_{i,\rm init}\coloneqq\Lambda_{\rm init}\cap\Lambda'_i$ satisfies
\[
\vv(\mathcal E_i u)\in\{0,1\}.
\]
If $u_0\ne4$, then the conclusion of Lemma~\ref{lemma_slope-isometry} also holds at slope $1$.
\end{lemma}
\begin{proof}
If $\vv(\mathcal E_i u)\ge2$, then $p^{-2}u\in\Lambda_i(4)$ by Lemma~\ref{lemma_fourier-norm} and \eqref{equation_lattice}. Since $p>4$, Lemma~\ref{lemma_rows} applied with $m=4$ gives $Su\in p^2\Lambda$. This contradicts the primitivity of $\widetilde S u=Su/p$ in $\Lambda_{\rm init}$.

Suppose now that $u_0\ne4$ and $\mathcal E_i u\equiv0\pmod p$. Since $\widetilde S$ maps $\Lambda_{1-i,\rm init}$ onto $\Lambda_{i,\rm init}$, we can write $u=Sv/p$ with $v\in\Lambda_{1-i,\rm init}$. Lemma~\ref{lemma_scaled-blocks} therefore gives the required vanishing at index $3$ when $\ell_i>4$. The same argument applies to every iterate of $u$ under $\widetilde S$.

By Lemma~\ref{lemma_divided-trace}, all these iterates have zero Fourier expansion modulo $p$. From the first iterate onwards, only the scaled Katz coordinate at index $2$ can be nonzero modulo $p$, since $V_{\rm nil}=0$. Each iterate is primitive, so the block $(2,2)$ of $S$ must be nonzero modulo $p^2$ in both directions. By Lemma~\ref{lemma_scaled-blocks}, this requires $\ell_0=\ell_1=4$, again contrary to the hypothesis on $u_0$.

Finally, $U$ kills the reduction of $\mathcal E\Lambda_{\rm init}$ and acts invertibly on that of $\mathcal E\Lambda_{\rm ord}$. As in Lemma~\ref{lemma_slope-isometry}, the assertion follows by scaling.
\end{proof}

\begin{proof}[Proof of Theorem~\ref{theorem_initial-period}]
The equivalence follows from \eqref{equation_remainder-fourier}--\eqref{equation_projection-fourier} with $h=1/(\delta+1)$. If $\delta\ge1$, then $r=\delta$ and $c=0$, so $D=S$. The remaining assertions in this case follow from Corollary~\ref{corollary_positive-floor}.

Suppose $\delta=0$ and $y\ne0$. Since $S\Lambda_{\rm init}=p\Lambda_{\rm init}$, the vector $u=p^{-\ord_S(y)}y$ is primitive. For $n=b-\beta-1$ sufficiently large, \eqref{equation_projection-fourier} gives
\[
e_b(F)-b=J+\vv(\mathcal E\widetilde S^nu).
\]
All iterates of $u$ are primitive. If $u_0\ne4$, their Fourier valuations vanish by Lemma~\ref{lemma_slope-one-norm}. Thus $e_b(F)=b+J$ for all sufficiently large $b$, and inversion gives $r_{\rm per}(s)=s-J$ for all sufficiently large $s$. If $u_0=4$, these valuations lie in $\{0,1\}$ and are determined by the reductions of $\widetilde S^nu$ modulo $p$. They are periodic since $\widetilde S$ acts invertibly on $\Lambda_{\rm init}/p\Lambda_{\rm init}$.
\end{proof}

\subsection{A dimension criterion}\label{section_dimension-test}

We give a finite test for \eqref{equation_initial-exponent} based on the dimensions of certain spaces of cusp forms.

For $i=0,1$, let $V_i^+$ be the reduction of the cusp space of weight $u_i+p-1$ and multiplier $\nu^{p^i}$, and set
\begin{equation}\label{equation_raised-dimension}
 d_i^+ = \dim_{\kk}V_i^+=\dim S_{u_i+p-1}(\Gamma_0(M),\nu^{p^i}).
\end{equation}
Multiplication by $E$ identifies $V_i^\circ$ with a subspace of $V_i^+$. For $x\in\Lambda_i^\circ$ with scaled Katz coordinates $f_n$, we have at infinity
\[
 \mathcal E_i x\equiv (Ef_0+f_1)/g^{p^i}\pmod p.
\]
By \eqref{equation_split} and the cusp conditions on $x$, the form on the right vanishes at every cusp. Since $\Lambda'_i\subseteq\Lambda_i^\circ$ by Section~\ref{section_cusp-lattice}, the reduction of $\mathcal E_i\Lambda'_i$ lies in $V_i^+$. Its dimension is at most $d_i^+-m$, since $U^{\delta+1}$ kills this reduction by \eqref{equation_ordinary-decay} and is injective on $V_{i,\rm ord}^\circ$.

Let $b_0\ge\beta+1$ satisfy $e_{b_0}(F)\ge1$, and let $i$ be its parity. By Proposition~\ref{proposition_entry} and \eqref{equation_nonordinary-reduction}, $(1-e)X_{b_0}$ reduces into $V_{\rm nil}$, where $\overline{\mathcal E}$ is injective. Set
\[
 x_0=p^{-1}(1-e)X_{b_0}=p^{-1}S^{b_0-\beta-1}x_F.
\]
It follows from \eqref{equation_ordinary-expansion} that $x_0\in\Lambda'_i$. For $j\ge0$ write $x_j=\widetilde S^j x_0$ and $v_j=\overline{\mathcal E x_j}$. In the summand of parity $b_0+j(\delta+1)$ we have
\[
\mathcal E x_j=p^{-1-j}U^{b_0+j(\delta+1)}(F-F_{\rm ord}).
\]
Hence $e_{b_0+j(\delta+1)}(F)\ge1+j$, with equality precisely when $v_j\ne0$.

\begin{proposition}\label{proposition_dimension-test}
Suppose $u_0\ne4$, and let $b_0$ and $i$ be as above. Set $n=d_i^+-m$ and let $\sigma$ be the least positive integer for which $\sigma(\delta+1)$ is even. The following conditions are equivalent.
\begin{enumerate}
\item $e_{b_0+n\sigma(\delta+1)}(F)=1+n\sigma$.
\item $e_{b_0+j(\delta+1)}(F)=1+j$ for every $j\ge0$.
\item $P_{\rm init}(1-e)X_{b_0}\in p\Lambda_{\rm init}\setminus p^2\Lambda_{\rm init}$.
\end{enumerate}
Under these conditions, $n\ge1$ and $e_b(F)/b$ tends to the initial slope bound $1/(\delta+1)$. More precisely, \eqref{equation_initial-exponent} holds for every $b\ge B$, where
\[
 B=b_0+(n-1)\sigma(\delta+1),\qquad
 J=\max_{B\le b\le B+\delta}\{(\delta+1)e_b(F)-b\}.
\]
If in addition $e_{b_0+1}(F)\ge2$, then for every $t\ge0$,
\begin{equation}\label{equation_dimension-exact}
 e_{b_0+t}(F)=1+\left\lceil\frac{t}{\delta+1}\right\rceil.
\end{equation}
\end{proposition}

\begin{proof}
Every linear relation among the $v_j$ in a given summand persists when each $v_j$ is replaced by $v_{j+1}$. To see this, we check the condition on the scaled Katz coordinate at index $3$ in Lemma~\ref{lemma_divided-trace}. For $j\ge1$ it follows from $x_j=S(S^\delta x_{j-1})/p$ and Lemma~\ref{lemma_scaled-blocks}.

For $j=0$ and $\ell_i>4$, use \eqref{equation_weak} with $Y_{b_0-1}\in\Lambda$ by \eqref{equation_Y-lattice} and $Z_{b_0}=0$. The correction term satisfies the estimate for block column~$0$ by Proposition~\ref{proposition_matrix}. Thus the scaled Katz coordinate at index~$3$ vanishes modulo $p^2$ in both $X_{b_0}$ and $eX_{b_0}\in S\Lambda_{\rm ord}$, as required.

Lifting the coefficients of a relation to $R$, we may now apply Lemma~\ref{lemma_divided-trace} to the corresponding linear combination of the $x_j$. In particular, once a $v_j$ vanishes, so do all subsequent terms.

All the $v_{k\sigma}$ lie in the $i$th summand, so their span has dimension at most $n$. The rule $v_{k\sigma}\mapsto v_{(k+1)\sigma}$ defines an endomorphism of this span. If \textup{(1)} holds, then $v_{n\sigma}$ is a nonzero vector in the stable image, where this endomorphism is invertible. Thus \textup{(1)} and \textup{(2)} are equivalent. Since $\widetilde S^{2(k!)}x_0\to P_{\rm init}x_0$, condition \textup{(2)} is equivalent to $\overline{\mathcal E P_{\rm init}x_0}\ne0$, hence to \textup{(3)} by Lemmas~\ref{lemma_slope-isometry} and~\ref{lemma_slope-one-norm}.

Assume \textup{(2)}. Since the stable image is nonzero, $n\ge1$ and the vectors $v_{k\sigma}$ with $k\ge n-1$ already span this image. For each $1\le t\le\delta$, monotonicity gives
\[
 1+j\le e_{b_0+j(\delta+1)+t}(F)\le 2+j.
\]
The upper value occurs precisely when $U^tv_j=0$. Since $S^tx_j$ reduces into $V_{\rm nil}$ by \eqref{equation_nonordinary-reduction}, this is equivalent to $S^tx_j\in p\Lambda'$, a condition that persists as $j$ increases because $S$ commutes with $\widetilde S$.

If $U^tv_j=0$ for some $j$, then $U^tv_{k\sigma}=0$ for all sufficiently large $k$. These $v_{k\sigma}$ still span the stable image, so $U^tv_{(n-1)\sigma}=0$ and hence $U^tv_j=0$ for every $j\ge(n-1)\sigma$. Thus for $b\ge B$ we have
\[
 e_{b+\delta+1}(F)=e_b(F)+1.
\]
For $\delta=0$ this follows directly from \textup{(2)}. Since $P_{\rm init}$ commutes with $S$, \textup{(3)} implies $P_{\rm init}x_F\ne0$. Thus Theorem~\ref{theorem_initial-period} gives \eqref{equation_initial-exponent} for large $b$. The recurrence extends it back to $B$, and the formula for $J$ follows as in Corollary~\ref{corollary_one-precision}. Finally, if $e_{b_0+1}(F)\ge2$, then $Sx_0\in p\Lambda'$, so $Sx_j\in p\Lambda'$ for all $j$. This proves \eqref{equation_dimension-exact}.
\end{proof}

Since $B+\delta<b_0+n\sigma(\delta+1)$, determining $J$ requires no further iterations. When $F_{\rm ord}=0$, a single Fourier coefficient of $U^{b_0+n\sigma(\delta+1)}F$ of valuation $1+n\sigma$ suffices to verify \textup{(1)}. More generally, by Corollary~\ref{corollary_recurrence-growth}, we may test $Q(U^2)F$ instead. If the test fails, the component of $(1-e)X_{b_0}$ at slope $1/(\delta+1)$ lies in $p^2\Lambda_{\rm init}$ but may still be nonzero.

\begin{corollary}\label{corollary_dimension-one}
Under the hypotheses of Proposition~\ref{proposition_dimension-test}, suppose $d_{1-i}=m$ and $d_i^+=m+1$. Then $\delta=d_i-m\in\{0,1\}$, and \eqref{equation_dimension-exact} holds if and only if
\[
e_{b_0+2}(F)=3-\delta.
\]
\end{corollary}
\begin{proof}
Since $m\le d_i\le m+1$, the space $V_{\rm nil}$ has dimension $d_i-m\le1$ and lies in the $i$th summand. Thus $U$ kills $V_{\rm nil}$ and $\delta=d_i-m$. Also $Sx_0$ reduces into $V_{\rm nil}\cap V_{1-i}=0$, so $e_{b_0+1}(F)\ge2$. Now $n=1$ and $\sigma=2-\delta$, so $\sigma(\delta+1)=2$. The assertion follows from Proposition~\ref{proposition_dimension-test}.
\end{proof}

For $F=1/\eta$ at $p=5,7,11$ and $13$, we have $d_0=m$ and $d_1^+=m+1$ by Section~\ref{section_main-results}. Taking $b_0=1$ in Corollary~\ref{corollary_dimension-one}, we need only test $U^3F$ at $5,7,11$ and $U^3Q(U^2)F$ at $13$.

\section{Further remarks}\label{section_further}

This is the first in a series of papers on the $p$-adic divisibility of Fourier coefficients of weakly holomorphic modular forms. The first four remarks illustrate results to be proved in subsequent papers. The last two draw on the proof of Theorem~\ref{theorem_period} and lead to two questions concerning the slopes of the trace operators.

\medskip
\furtherheading{remark_small-primes}{The primes $2$ and $3$.}
Several arguments in this paper rely on the assumption that $p\nmid24$ and therefore do not carry over directly to $p=2$ or $3$. Nevertheless, many of our results have analogues at both primes.

For example, let $\overline p(n)$ denote the number of overpartitions of $n$, so that
\[
F(\tau)=\sum_{n\ge0}\overline p(n)q^n=\frac{\eta(2\tau)}{\eta(\tau)^2}.
\]
Since $F$ has constant term $1$, we have $a_b(F)=0$ for every $b$.
Yet for every $j\ge0$ we find
\[
\min_{n\ge1}v_p\bigl(\overline p(p^{j+2}n)-\overline p(p^jn)\bigr)=
\begin{cases}
3j+\varepsilon_j, & p=2,\\
\lfloor 3j/2\rfloor, & p=3,
\end{cases}
\]
where $\varepsilon_0=2$ and $(\varepsilon_j)_{j\ge1}$ repeats the block $(2,5,3,4,2,4)$. In both cases the minimum is attained at $n=1$. At neither prime can we increase it by replacing $\overline p(p^{j+2}n)$ with any finite $\Z_p$-linear combination of $\overline p(p^{j+i}n)$, $i\ge1$.

In the next paper we prove analogues of Theorems~\ref{theorem_period}--\ref{theorem_recurrence} at both primes, allowing arbitrary powers of $p$ in the level $N=p^aM$, $p\nmid M$. As in the example above, the common recurrence is optimal at every depth even when both odd and even shifts are allowed.

\medskip
\furtherheading{remark_periodic-terms}{The structure of the periodic terms.}
By Theorem~\ref{theorem_period}, $a_b(F)-b\lambda_p(F)$ is eventually periodic whenever $\lambda_p(F)$ is finite. More generally, we consider $e_b(F)$, which coincides with $a_b(F)$ when $F_{\rm ord}=0$.

Suppose that a positive slope occurs in the orbit of $F$. Write the least such slope as $h=\mu/q$ in lowest terms. By \eqref{equation_positive-orbit} and the proof of Lemma~\ref{lemma_orbit}, we have $e_{\beta+1+n}(F)=\vv(\mathcal E S^nP_hx_F)$ for all sufficiently large $n$. On the cyclic space $K[S]P_hx_F$, all eigenvalues of $p^{-\mu}S^q$ are units. By Lemma~\ref{lemma_unit-isometry}, some power of this operator preserves the norm $z\mapsto\|\mathcal E z\|$ on $K[S]P_hx_F$. Thus $e_b(F)-bh$ is eventually periodic, with least eventual period divisible by $q$.

When the successive lower bounds of Section~\ref{section_successive} reach $h$ and $h\le1/2$, Corollary~\ref{corollary_positive-floor} shows that there is an integer $J$ such that
\[
e_b(F)=\left\lfloor\frac{\mu b+J}{q}\right\rfloor
\]
for all sufficiently large $b$. In particular, the least eventual period is exactly $q$. When the successive bounds do not reach $h$, however, it may be a proper multiple of $q$.

For example, let $d(n)$ denote the number of partitions of $n$ into distinct parts, so that
\[
F(\tau)=\frac{\eta(2\tau)}{\eta(\tau)}=\sum_{n\ge0}d(n)q^{(24n+1)/24}.
\]
At $p=5$ we find, for every $b\ge1$,
\[
a_b(F)=\min_{\substack{n\ge0\\5^b\mid24n+1}}v_5\bigl(d(n)\bigr)=\left\lfloor\frac{b-1}{2}\right\rfloor+\one_{10\mid b}.
\]
Here and below, $\one_C$ denotes the indicator of the condition $C$. The formula for $a_b(F)$ gives the optimal exponents in the congruences of R{\o}dseth~\cite{rodseth1969congruence}. In the notation of Lovejoy~\cite[Theorem~4]{lovejoy2003number}, we also find that for $r=3,4$ the optimal exponent is $a_{2j}(F)+1=j+\one_{5\mid j}$ for every $j\ge1$. 

Although $\lambda_5(F)=1/2$, the least eventual period of $a_b(F)-b/2$ is $10$. Consequently, the successive bounds on the original lattice cannot reach $1/2$. For this weight, level, multiplier and growth rate, there are exactly six possible periodic terms up to an additive constant. The extra factor of $5$ may be absent or may occur on any one of the five even residue classes modulo $10$.

In a subsequent paper we give a finite criterion for a prescribed periodic term to occur when the weight, level, multiplier, coefficient field and positive growth rate are fixed. We also determine the least eventual periods of $p^{-a_b}U^bF$ modulo $p^s$ from the leading slope component. When a second slope occurs, the first two slope components determine the earliest starting depths for all sufficiently large $s$.

\medskip
\furtherheading{remark_finite-families}{Optimal congruences for finite families.}
Let $F=1/\eta$. By Section~\ref{section_main-results} and Corollary~\ref{corollary_recurrence-growth}, the exponent $b$ in \eqref{equation_AOcon} remains optimal even if we approximate
$U_{13}^bF$ by arbitrary finite $\Z_{13}$-linear combinations of $U_{13}^{b+2j}F$, $j\ge1$.

Now consider the Hecke translates of $F$ at $5$ and $7$. We find that there are unique $\mu_5,\mu_7,\xi,\zeta\in\Z_{13}$ such that for all $b,n\ge1$ with $n\equiv6\pmod{35}$ and $13^b\mid24n-1$,
\[
\begin{aligned}
p(25n-1)&\equiv\mu_5p(n) &&\pmod{13^b},\\
p(49n-2)&\equiv\mu_7p(n) &&\pmod{13^b},\\
p(49n-2)&\equiv\zeta p(n)-\xi p(25n-1)
&&\pmod{13^{2b+\one_{24\mid b}}}.
\end{aligned}
\]
All three exponents are optimal, even if the coefficients are allowed to depend on $b$.
It is striking that the addition of a single term doubles the growth rate of the optimal exponent, whereas no number of additional even iterates of $U_{13}$ can improve the exponent in \eqref{equation_AOcon}.

More generally, given a finite family of forms $F_1,\ldots,F_d$ as in Section~\ref{section_notation}, we seek the best approximation to $U^bF_d$ by $R$-linear combinations of $U^bF_1,\ldots,U^bF_{d-1}$. For fixed coefficients, Theorem~\ref{theorem_period} applies directly to the error. In a subsequent paper we prove that even when the coefficients are chosen optimally at each depth, the successive differences of the optimal exponents are eventually periodic, provided these exponents are finite.

\medskip
\furtherheading{remark_algorithms}{Algorithms and applications.}
Many of the quantities introduced in this paper can be computed explicitly. Given bounds for the pole orders of $F$ at the cusps and its Fourier coefficients to arbitrary precision, we can determine $a_b(F)$ and $e_b(F)$ whenever they are finite. For any prescribed $s$, we can determine $r(s)$, $r_{\rm per}(s)$ and the least eventual period of $U^bF$ modulo $p^s$. We can also determine the ordinary cuspidal dimension $m$ and the stabilization index $\delta$, and compute the Fourier coefficients of $F_{\rm ord}$ and both polynomials $Q$ and $Q^\circ$ in Theorem~\ref{theorem_recurrence} to arbitrary $p$-adic precision.

A more difficult problem is to determine $r(s)$ for all $s\ge1$ in a single finite computation. Theorem~\ref{theorem_period} and Corollary~\ref{corollary_depth} show that the sequence $(r(s))_{s\ge1}$ admits a finite description, from which the growth rate
$\lambda_p(F)$ can be recovered. As we have seen, however, the successive lower bounds of Section~\ref{section_successive} on the original lattice need not reach $\lambda_p(F)$ even when $0<\lambda_p(F)\le1/2$.

In a subsequent paper, we extend these results and give algorithms for the problems discussed above. In particular, when $\lambda_p(F)$ is finite, we show that its exact value suffices to determine all the minimum depths
in a single finite computation. This holds for every prime $p$, including those dividing the level. We refine the criteria of Section~\ref{section_positive-slopes}
and develop methods for determining the growth rate in many cases where it exceeds the initial slope bound. We also give algorithms for computing the periods of the normalized
iterates and for finding simultaneous congruences among finite families of modular forms.

We have implemented many of these algorithms in a SageMath package, which we intend to make publicly available.

\medskip
We now return to the hypotheses of Section~\ref{section_notation}, allowing $p\mid N$, and discuss some further consequences of the proof of Theorem~\ref{theorem_period}.

\medskip
\furtherheading{remark_poles}{Poles and recurrences.}
By Theorem~\ref{theorem_period} and \eqref{equation_growth-slope}, at least one finite slope occurs in the orbit of $F$ if and only if $U^AF\ne0$. Moreover, infinitely many distinct slopes occur if and only if $U^AF$ has a pole at some cusp. When $p^2\nmid N$, the latter condition is equivalent to $F$ having a pole at some cusp.

Fix $b\ge\beta+2$, let $i$ be the parity of $b$ and set $T=S^2|_{\BB_i}$. By Theorem~\ref{theorem_serre}, the generating function
\[
G_{F,b}(Z)=\sum_{n\ge0}U^{b+2n}F\,Z^n=\mathcal E_i(1-ZT)^{-1}X_b
\]
is meromorphic. For each nonzero eigenvalue $\mu$ of $T$, let $x_\mu$ be the projection of $X_b$ onto the generalized $\mu$-eigenspace after scalar extension. Since $\mathcal E_i$ is injective by Proposition~\ref{proposition_compact-extraction}, $G_{F,b}$ has a pole at $\mu^{-1}$ if and only if $x_\mu\ne0$. Its order is then the least $d\ge1$ such that $(T-\mu)^d x_\mu=0$. Thus $G_{F,b}$ has a pole of absolute value $p^{2\alpha}$ if and only if $P_\alpha X_b\ne0$. The poles and their orders are independent of $b\ge\beta+2$, since $X_{b+1}=SX_b$ and $S$ is invertible on each finite-slope subspace.

For every nonzero $P\in K[X]$, applying Lemma~\ref{lemma_orbit} to $P(S^2)X_b$, we obtain
\[
\lambda_P(F)=\lim_{n\to\infty}\frac{\vv(U^nP(U^2)F)}{n}=\min\{\alpha:P(T)P_\alpha X_b\ne0\},
\]
with $\min\varnothing=+\infty$.

If $U^AF$ is holomorphic at every cusp, then $G_{F,b}$ is rational by Proposition~\ref{proposition_exact-recurrence}, so only finitely many slopes occur. Conversely, if only finitely many slopes occur, some nonzero $P\in K[X]$ satisfies $P(T)P_\alpha X_b=0$ for every $\alpha$, since each slope subspace is finite-dimensional. Hence $\lambda_P(F)=+\infty$, which by Proposition~\ref{proposition_polynomial-growth} implies that $U^AF$ is holomorphic at every cusp.

For $h\ge0$, the number of poles of $G_{F,b}$ in $|Z|_p\le p^{2h}$, counted with multiplicity, is
\[
\dim_K K[T]P_{\le h}X_b=\min\{\deg P:P\in R[X]\text{ monic},\,\lambda_P(F)>h\}.
\]
Indeed, $\lambda_P(F)>h$ if and only if $P(T)P_{\le h}X_b=0$. The minimal polynomial of $T$ on this cyclic subspace has integral coefficients since $\|T\|\le1$. Its roots are precisely the reciprocals of the poles in the disc, with the same multiplicities. For $h=0$, we have $\mathcal E_i(K[T]P_0X_b)=U^bW_F$ by \eqref{equation_ordinary-expansion}. Since $U^b$ is injective on $W_F$, the minimal polynomial in this case is $Q_F$ of Proposition~\ref{proposition_individual-recurrence}.

By \eqref{equation_recurrence-polynomial} and the identity $P_0\BB=\Lambda_{\rm ord}[1/p]$ of Section~\ref{section_periodicity}, we have $Q(T)P_0X_b=0$. Since $Q(0)$ is a unit, $Q(T)$ is invertible on every positive-slope subspace. Taking $P=Q$, we extend the definition of $\lambda_Q(F)$ to the case where $U^AF$ is holomorphic at every cusp. Thus
\[
\lambda_p(F)=\min\{\alpha\ge0:P_\alpha X_b\ne0\},\qquad
\lambda_Q(F)=\min\{\alpha>0:P_\alpha X_b\ne0\}.
\]
By Corollary~\ref{corollary_recurrence-growth}, the latter is the growth rate of the recurrence errors.

\medskip
\furtherheading{remark_spectral-expansions}
{Slope counts and spectral expansions.}
The poles of $G_{F,b}$ reflect only the slopes occurring in the orbit of $F$. We now consider all the slopes of the auxiliary trace $\UU$ at level $L=576M$.

Let $N_{\UU}(s)$ denote the number of slopes at most $s$, counted with multiplicity. With $r$ the denominator of $w$ in lowest terms, put
\[
s_j=\begin{cases}
2\cdot 5^j,&p=5,\ \chi\ne1,\ w\in\{0,1,2\},\\
p^j/r,&\text{otherwise}.
\end{cases}
\]
For every fixed $C>0$, uniformly for $|x|\le C$, we have
\[
 N_{\UU}(s_j+x)=\frac{r I(Lp)}{12}s_j+O_{p,L,w,C}(1)
 \qquad(j\to\infty).
\]
In particular, the number of slopes in $[s_j-C,s_j+C]$ is bounded independently of $j$.\footnote{For this refinement of Proposition~\ref{proposition_sharp}, one keeps track of the degrees attaining the Gauss norm in the normalized determinants of Appendices~\ref{appendix_local} and~\ref{appendix_quadratic}. In half-integral weight one also compares the two signs in \eqref{equation_halfsum} for $b>1$ after scaling degree $i$ by
$p^{\min(i,n)}$.} In even integral weight the leading term agrees with that for the ghost series of tame level $L$ in Bergdall and Pollack~\cite[\S2 and Theorem~3.1(c)]{bergdall2019slopes}.

It would be interesting to estimate the discrepancy $N_{\UU}(s)-rI(Lp)s/12$ for arbitrary $s$. Since $\HH_{\UU}(s)=\int_0^s N_{\UU}(t)\,dt$ by \eqref{equation_sum}, we ask in particular whether
\[
\HH_{\UU}(s)=rc_Ls^2+O_{p,L,w}(s)
\]
holds as $s$ tends to infinity through all real values.

The significance of this estimate for spectral expansions can be seen as follows. Returning to the alternating trace $S$ at level $M$, we have, for every fixed $h$,
\[
\lim_{b\to\infty}p^{bh}\|X_b-P_{\le h}X_b\|_{\BB}=0
\]
by Lemma~\ref{lemma_spectral-decay}. It is natural to fix $b$ instead and let $h$ tend to infinity.

Gouv\^ea and Mazur~\cite[\S3]{gouvea1995searching} asked whether the asymptotic spectral expansion of an overconvergent modular function converges to the function itself. Calegari~\cite[Conjecture~3.8.6 and Lemma~3.8.8]{calegari2013congruences} formulated a spectral conjecture for overconvergent modular forms which would imply convergence after sufficiently many applications of $U_p$.

For every sufficiently large fixed $b$, we obtain convergence along
the sequence $s_j$,
\[
\lim_{j\to\infty}\|X_b-P_{\le s_j}X_b\|_{\BB}=0.
\]
By \eqref{equation_sharp} and the minor estimates in the proof of Proposition~\ref{proposition_kernel}, the resolvent $(1-Z\UU)^{-1}$ has norm at most $p^{C_0s_j}$ on a thin annulus just outside $|Z|_p=p^{s_j}$. Thus its $m$th Laurent coefficient $\UU^m(1-P_{\le s_j}^{\UU})$ tends to zero in operator norm for every fixed $m>C_0$. To return to $S$, take $E(24\tau)$ as the Hasse lift at level $L$. On the even summands, the map $f\mapsto(f/g)(24\tau)$ is a topological embedding intertwining $S^2$ and $\UU^2$. The same estimate therefore holds for $S$ on $\BB_0$ for even $m>C_0$, and on both summands after one further application of $S$.

It follows that the finite-slope subspaces of $S$ have dense span in $\BB$. Indeed, their closed span contains $S^m\BB$ for all sufficiently large $m$, and $S$ has dense image. To see the latter, note that the trace $S_i$ from sections on $X(1/(2p))$ to those on $X(1/2)$ has the right inverse $f\mapsto V_pf/\Phi_i$, which respects the cusp conditions by the calculation in Lemma~\ref{lemma_cusps}. Finite Katz expansions are dense on $X(1/(2p))$. In particular, by varying the radius, we obtain in the $5$-adic setting of Gouv\^ea and Mazur~\cite[\S2]{gouvea1995searching}: $B^{[0,\infty]}=B(\Gamma_0(5))$.

Returning to the orbit of $F$, we ask whether, for every sufficiently large fixed $b$,
\[
\lim_{h\to\infty}\|X_b-P_{\le h}X_b\|_{\BB}=0
\]
in the Banach norm of Section~\ref{section_trace-space}. If \eqref{equation_sharp} holds for all sufficiently large real $s$, the same resolvent estimate would give an affirmative answer.

\appendix

\section[The truncated matrix]{The truncated matrix on modular symbols}\label{appendix_local}

We prove Lemma~\ref{lemma_local} in the notation of Section~\ref{section_classical}. Recall that each polynomial degree $i$ occurs $d_L=(p+1)r_L$ times in the matrix of $U_p'$ on $\Symb_k$, where $r_L=I(L)/6$. Each row of degree $i$ is divisible by $p^i$, so at a positive integer $n$ the bound \eqref{equation_rowupper} reads
\[
\HH_{U_p'\mid\Symb_k}(n)\le d_L\sum_{i=0}^{n-1}(n-i)=\frac{d_L}{2}n(n+1).
\]

Suppose $k_0\le1$. Set $t=2-k_0$ and choose a power $P$ of $p$ with $P\ge p^2$ and $P/p\ge t$. For $n=P+k_0-1$, formula~\eqref{equation_localarea} asserts that
\[
\frac{d_L}{2}n(n+1)-\HH_{U_p'\mid\Symb_k}(n)=2r_Ln.
\]
For this fixed $P$ we take $k=k_0+(p-1)J$ with $J$ a positive integer
such that
\begin{equation}\label{equation_weights-congruence}
k\equiv k_0\pmod{(p-1)p^2P},\qquad \ka\ge P+1.
\end{equation}
Here $\ka=k-2$ as before. Both conditions hold eventually along the sequence in Proposition~\ref{proposition_classical}.

We use different bases in the source and target and divide each row of degree $i$ by $p^i$. We first show that the block of degrees below $n$ in the resulting matrix has exactly $2r_Ln$ nonunit elementary divisors, all of valuation one. We then show that the remaining degrees contribute no further loss in \eqref{equation_rowupper}.

\subsection{The local matrix}

Recall that $\Gamma'=\Gamma_0(Lp)$ and that $C$ consists of the cusps with even reduced denominator, including $\infty$. The divisors $D_\alpha|g_b$, with $1\le\alpha\le r_L$ and $b\in\mathbb P^1(\F_p)$, form a $\Z[\Gamma'/\{\pm1\}]$-basis of $\Delta_C^0$. We identify $\phi\in\Symb_k$ with the tuple
\[
\bigl(\phi(D_\alpha|g_b)\bigr)_{\alpha,b}\in\bigl(\Q_p[z]_{\le\ka}\bigr)^{d_L}.
\]
As in the proof of Lemma~\ref{lemma_symbolshift}, the $(i,j)$-entry of the action \eqref{equation_symbolaction} of $\sigma=\left(\begin{smallmatrix}a&b\\c&d\end{smallmatrix}\right)$ in the monomial basis is
\[
\psi(d)^{-1}[z^i]\bigl((az+b)^j(cz+d)^{\ka-j}\bigr).
\]

We group the rows and columns by polynomial degree, with row index $i$ and column index $j$. Set $m=n-1$, so that $m=P-t$. We use the index sets
\[
I_-=\{0,\ldots,m\},\qquad I_+=\{n,\ldots,\ka\}
\]
and abbreviate $I_-$ and $I_+$ to $-$ and $+$ in block subscripts.

We choose a second basis so that each value of $U_p'\phi$ involves only one index $\alpha$. Take $g_\infty=1$. Throughout this appendix we use the symmetric integer representatives $0,\pm1,\ldots,\pm(p-1)/2$ for the elements of $\F_p$. In expressions over $\Z_p$, $b-c$ denotes the difference of the chosen representatives. By surjectivity of reduction modulo $Lp^2$, for each $b\in\F_p$ we may choose $g_b\in\Gamma_1(L)$ so that
\[
g_b\equiv\begin{pmatrix}b&-1\\1&0\end{pmatrix}\pmod{p^2}.
\]
This choice does not change the double coset in \eqref{equation_cosets}.

With $d_p=\diag(p,1)$, the matrix $w_p=g_0d_p$ normalizes $\Gamma'$ and preserves $C$. Thus the divisors $D_\alpha|g_cw_p$ form a second basis of $\Delta_C^0$ over $\Z[\Gamma'/\{\pm1\}]$. Let $B$ carry the values of a symbol on the original basis to its values on this second basis. The change of basis and its inverse have coefficients in the group ring, so $B$ is invertible over $\Z_p$. Moreover,
\begin{equation}\label{equation_changeB}
B_{ij}\equiv0\pmod p\quad(i>j),\qquad
B_{+-}\equiv0\pmod{p^2}.
\end{equation}
Indeed, for $\left(\begin{smallmatrix}a&b\\c&d\end{smallmatrix}\right) \in\Gamma'$ and $i>j$, each term in the coefficient of $z^i$ in $(az+b)^j(cz+d)^{\ka-j}$ contains at least $i-j$ factors of $c$, with $p\mid c$. In $B_{+-}$ the only case with $i-j=1$ is $(i,j)=(n,m)$. The terms with just one factor of $c$ then also contain $\ka-m=k-k_0-P$, which is divisible by $p$.

Since $D|\sigma=\sigma^{-1}D$ on divisors and $(\phi|\sigma)(D)=\phi(\sigma D)|\sigma$, we obtain from \eqref{equation_cosets}
\begin{align}
(U_p'\phi)(D_\alpha|g_cw_p)&=\sum_{u\in\F_p}\phi(D_\alpha|g_cg_u)|g_u^{-1}w_p \notag\\
&=\sum_{b\ne c}\phi(D_\alpha|g_b)|g_b^{-1}g_cg_0d_p.\label{equation_values}
\end{align}
Here $b=g_c\cdot u$ runs through $\mathbb P^1(\F_p)\setminus\{c\}$. For the second equality, $g_b^{-1}g_cg_u$ fixes $\infty$ modulo $p$, so it lies in $\Gamma'$ and we may use equivariance. The character factor is trivial since $g_b,g_c,g_0\in\Gamma_1(L)$.

Let $V$ denote the matrix in \eqref{equation_values} before the action of $d_p$. Since $d_p$ multiplies the coefficient of $z^i$ by $p^i$, we have
\[
 U_p'=B^{-1}\mathcal D V,\qquad
 \mathcal D=\diag(p^i I_{d_L})_{0\le i\le\ka}.
\]
We multiply the rows of degree $i$ in both $B$ and $V$ by $(-1)^{\ka+i}$ and retain the notation $B,V$. This preserves \eqref{equation_changeB} and $B^{-1}\mathcal D V$. By \eqref{equation_values}, $V$ acts in the same way on each of the $r_L$ summands indexed by $\alpha$.

In rows $i\le P+1$ and columns $j\le n$, the matrix on each summand is congruent modulo $p^2$ to the matrix $T$ whose entry in row $(c,i)$ and column $(b,j)$ is the coefficient of $z^i$ in
\begin{equation}\label{equation_local}
\begin{cases}
(b-c+z)^{-t-j}& b,c\in\F_p,\ b\ne c,\\
(c-z)^j& b=\infty,\ c\ne\infty,\\
z^j(bz-1)^{-t-j}& c=\infty,\ b\ne\infty,\\
0& b=c .
\end{cases}
\end{equation}
To verify \eqref{equation_local}, note that the row signs replace a polynomial $f(z)$ by $(-1)^\ka f(-z)$. In the polynomial part of \eqref{equation_values} this amounts to replacing $g_0$ by $g_0\diag(1,-1)\equiv \left(\begin{smallmatrix}0&1\\1&0\end{smallmatrix}\right)\pmod{p^2}$. For $b\ne c$ the resulting denominator $Q(z)$ has unit constant term. By \eqref{equation_weights-congruence},
\[
Q(z)^{\ka+t}\equiv1\pmod{p^2,z^{P+2}},
\]
since $(p-1)p^2P\mid\ka+t$ and $\vv\binom{\ka+t}{i}\ge \vv(P)+2-\vv(i)\ge2$ for $1\le i\le P+1$. We may therefore replace $\ka$ by $-t$ in the indicated rows. The three nonzero cases of \eqref{equation_local} now follow by matrix multiplication.

We now express the difference in \eqref{equation_rowupper} as the valuation of
a determinant. For an indeterminate $u$, consider
\[
 B(U_p'-p^nuI)=\mathcal D V-p^nuB.
\]
The two terms on the right have row factors $p^i$ and $p^n$ in degree $i$. Divide each such row by $p^{\min(i,n)}$ and denote the resulting matrix by $\mathcal M(u)$. Its blocks are
\begin{equation}\label{equation_normalized-rows}
\mathcal M(u)_{ij}=
\begin{cases}
V_{ij}-up^{n-i}B_{ij} & i<n,\\
p^{i-n}V_{ij}-uB_{ij} & i\ge n.
\end{cases}
\end{equation}
Write $v_{\rm G}$ for the minimum valuation of the coefficients of a polynomial in $u$. By multiplicativity of the Gauss norm, each eigenvalue $\la$ of $U_p'$ contributes $\min(\vv(\la),n)$ to $v_{\rm G}\det(U_p'-p^nuI)$. Since $\det B$ is a unit and each degree occurs $d_L$ times, \eqref{equation_sum} gives
\begin{equation}\label{equation_local-loss}
\frac{d_L}{2}n(n+1)-\HH_{U_p'\mid\Symb_k}(n)=v_{\rm G}\det\mathcal M(u).
\end{equation}

Let $A=V_{--}$ be the block of rows and columns of degree below $n$. It remains to prove that
\[
 v_{\rm G}\det\mathcal M(u)=\vv(\det A)=2r_Ln.
\]
We establish the second equality first.

\subsection{Reduction modulo \texorpdfstring{$p$}{p}}\label{appendix_local-reduction}

A bar denotes reduction modulo $p$. We first determine $\ker\bar A$ and $\operatorname{coker}\bar A$.
By \eqref{equation_local} it suffices to work with one copy of $T_{--}$.
For a column $v=(v_{b,j})$ let
\[
H_b(X)=\sum_{j=0}^m v_{b,j}(b-X)^{m-j},\qquad
H_\infty(X)=\sum_{j=0}^m v_{\infty,j}X^j.
\]
For a vector $y=(y_{c,i})$ in the target let
\[
G_c(X)=\sum_{i=0}^m y_{c,i}(c-X)^i,\qquad
G_\infty(X)=\sum_{i=0}^m y_{\infty,i}X^{m-i}.
\]
Both changes of coordinates are invertible over $\Z_p$. For a polynomial $W$ of degree at most $m$ write $W^\vee(x)=x^mW(1/x)$. Thus $G_\infty^\vee(x)=\sum_i y_{\infty,i}x^i$. Let $\tau_{c,d}$ denote Taylor truncation at $c$ through degree $d$.

Substituting $z=c-X$ at $c$ and $z=x$ at infinity in \eqref{equation_local},
and using $m+t=P$, we can write $y=T_{--}v$ as
\begin{equation}\label{equation_tay}
\begin{aligned}
G_c&=\tau_{c,m}\Bigl(H_\infty+\sum_{b\ne c}(b-X)^{-P}H_b\Bigr),\\
G_\infty^\vee&=\tau_{0,m}\Bigl(\sum_b(bx-1)^{-P}H_b^\vee\Bigr).
\end{aligned}
\end{equation}
Here $H_b^\vee(x)=\sum_{j=0}^m v_{b,j}x^j(bx-1)^{m-j}$.
In \eqref{equation_tay} and below, sums over $b$ and $c$ run over finite points.

\begin{lemma}\label{lemma_local-kernel}
In these coordinates the kernel of $\overline{T}_{--}$ consists of the vectors
\begin{equation}\label{equation_local-kernel}
H_b=f+bg,\qquad H_\infty=g,
\end{equation}
where $f,g\in\F_p[X]_{\le m}$. The map
\begin{equation}\label{equation_local-cokernel}
 G\longmapsto\left(\sum_c G_c,\ \sum_c cG_c+G_\infty\right)
\end{equation}
identifies the cokernel of $\overline{T}_{--}$ with $(\F_p[X]_{\le m})^{\oplus2}$.
In particular, $\dim\ker\bar A=2r_Ln$.
\end{lemma}
\begin{proof}
Since $P$ is a power of $p$ and $m<P$, the factors with exponent $-P$ in \eqref{equation_tay} are constant modulo $p$ through degree $m$ in the local parameters $X-c$ and $x$.
After reversal at infinity, the same skew-symmetric matrix acts on each coefficient of $X$. Its finite off-diagonal entries are $(b-c)^{-1}$, and its last column and row have off-diagonal entries $1$ and $-1$, respectively.

Let $\Phi(Y)\in\F_p[X][Y]$ have degree less than $p$ in $Y$ and satisfy $\Phi(b)=H_b$ for every $b\in\F_p$. Expanding at $c$, we obtain
\[
\sum_{b\ne c}\frac{H_b}{b-c}=\sum_{x\in\F_p^\times}\frac{\Phi(c+x)}{x}=-\Phi'(c).
\]
The finite rows vanish precisely when $\Phi'(c)=H_\infty$ for all $c$, or equivalently $\Phi'=H_\infty$.
Thus $\Phi(Y)=f+Yg$ with $g=H_\infty$, and the last row vanishes since $\sum_b(f+bg)=0$.

By skew-symmetry the choices $(f,g)=(1,0)$ and $(0,1)$ also yield a basis of the left kernel on each coefficient. Pairing with these vectors gives \eqref{equation_local-cokernel}. Each of the $r_L$ copies contributes two kernel vectors for each of the $n$ degrees.
\end{proof}

Lemma~\ref{lemma_local-kernel} counts the diagonal entries divisible by $p$ in a Smith form of $A$. To determine their valuations, consider
\begin{equation}\label{equation_local-connecting}
 \partial\colon\ker\bar A\longrightarrow\operatorname{coker}\bar A,
 \qquad \bar v\longmapsto\pi(Av/p),
\end{equation}
where $v$ is any integral lift of $\bar v$ and $\pi$ denotes reduction modulo $p$ followed by projection onto the cokernel.
Changing the lift by $pw$ adds $Aw$ to $Av/p$, so $\partial$ is well defined and depends only on $A\bmod p^2$.

In Smith coordinates, a diagonal entry $p^e$ with $e\ge1$ contributes multiplication by $p^{e-1}\bmod p$, and a zero entry contributes the zero map.
Thus $\partial$ is an isomorphism precisely when all the entries divisible by $p$ have valuation one. In this case $pA^{-1}$ is integral, and taking $v=pA^{-1}y$ in \eqref{equation_local-connecting} yields
\begin{equation}\label{equation_local-inverse}
\overline{pA^{-1}y}=\partial^{-1}(\pi(y))
\qquad\text{for every integral }y.
\end{equation}

\subsection{Elementary divisors}\label{appendix_local-divisors}

Since $\partial$ depends only on $A\bmod p^2$, we may compute it on one copy of $T_{--}$ using \eqref{equation_local}.
Set $q_0=P/p$. For $b\ne c$ and $\xi=X-c$ we have
\begin{equation}\label{equation_taydenominator}
(b-c-\xi)^{-P}
\equiv (b-c)^{-P}
\left(1+p\sum_{r=1}^{p-1}
\frac{\xi^{rq_0}}{r(b-c)^r}\right)
\pmod{p^2,\xi^P}.
\end{equation}
Indeed, for $0<\ell<P$ we have
\[
\binom{P+\ell-1}{\ell}=\frac{P}{\ell}\prod_{i=1}^{\ell-1}(1+P/i).
\]
Each factor in the product is $1$ modulo $p$. Thus the valuation
of the binomial coefficient is $\vv(P)-\vv(\ell)$.
Only $\ell=rq_0$ with $1\le r<p$ can contribute modulo $p^2$,
and then $(b-c)^{-\ell}=(b-c)^{-r}$ in $\F_p$.
Similarly,
\[
(bx-1)^{-P}\equiv -1-p\sum_{r=1}^{p-1}\frac{b^r x^{rq_0}}r\pmod{p^2,x^P}.
\]

All the shifts in these expansions are multiples of $q_0$. We therefore filter $\F_p[X]_{\le m}$ by the residues of the degrees modulo $q_0$. Set $F_{-1}=0$ and, for $0\le j<q_0$, define
\[
 F_j=\operatorname{span}_{\F_p}\{X^\ell:0\le\ell\le m,\ \ell\bmod q_0\le j\}.
\]
Write $Z=X^{q_0}$. We identify $F_j/F_{j-1}$ with $\F_p[Z]_{\le d}$ by sending the class of $X^jf(Z)$ to $f(Z)$, where
\[
 d=\left\lfloor\frac{m-j}{q_0}\right\rfloor=
\begin{cases}
p-1&0\le j\le q_0-t,\\
p-2&q_0-t<j<q_0.
\end{cases}
\]

\begin{lemma}\label{lemma_local-graded}
On each copy, $\partial$ preserves $F_j\oplus F_j$.
If $(f_1,g_1)$ is the image of $(f,g)$ on $(F_j/F_{j-1})^{\oplus2}$, then
\begin{equation}\label{equation_graded-map}
2(f_1,g_1)=
\begin{cases}
(g,-f),&d=p-1,\\
(g,-f)+(h'+g)(1,Z),&d=p-2,
\end{cases}
\end{equation}
where $h=f+Zg$.
\end{lemma}
\begin{proof}
We first describe how truncation acts on each quotient. For any $W\in\F_p[Z]$ and $c\in\F_p$,
\begin{equation}\label{equation_graded-truncation}
 \tau_{c,m}\bigl(X^jW(Z)\bigr)
 \equiv X^j\tau_{c,d}W(Z)\pmod{F_{j-1}}.
\end{equation}
Indeed, expand $W$ in powers of $Z-c=(X-c)^{q_0}$ and $X^j$ in powers of $X-c$. A term $(X-c)^{a q_0+i}$ with $i<j$ that survives truncation belongs to $F_{j-1}$, since it equals $(Z-c)^a(X-c)^i$. For $i=j$ the term survives precisely when $a\le d$, and $(X-c)^j$ may then be replaced by $X^j$ on the quotient.

At infinity, multiplication of $H_b^\vee$ by $x^{rq_0}$ followed by truncation and reversal sends $H_b$ to $(X^{-rq_0}H_b)_{\ge0}$, where the subscript denotes the polynomial part. In particular,
\begin{equation}\label{equation_graded-infinity}
 (X^{-rq_0}X^jW(Z))_{\ge0}=X^j(Z^{-r}W(Z))_{\ge0}
\end{equation}
since $0\le j<q_0$.

Lift $f,g$ to integral polynomials of degree at most $d$ and take $H_b=X^j(f+bg)$ and $H_\infty=X^jg$ in \eqref{equation_tay}. To compute $\partial$ we may form the two sums in \eqref{equation_local-cokernel} before dividing by $p$ and reducing.

Consider first the constant terms of the factors with exponent $-P$. The finite matrix with off-diagonal entries $(b-c)^{-P}$ and zero diagonal has row and column sums zero modulo $p^2$. Indeed, $x^{-P}\bmod p^2$ depends only on $x\bmod p$ for units $x$, and opposite residues cancel since $P$ is odd. The only remaining finite sum, $\sum_{b\ne c}bc(b-c)^{-P}$ over all ordered pairs, vanishes by skew-symmetry. The last column and row contribute $pX^j(g,-f)$ since $\sum_c c=0$.

For the nonconstant terms we divide by $p$ and work over $\F_p$. By \eqref{equation_graded-truncation} and \eqref{equation_graded-infinity}, $\partial$ maps $X^j(f,g)$ into $F_j\oplus F_j$ for each $j$. Thus $\partial$ preserves the filtration, and on the quotient we may omit $X^j$ and work in $Z$. In \eqref{equation_taydenominator} write $f+bg=f+cg+(b-c)g$. The power sums over $b\ne c$ vanish except for $r=p-2$ in the term involving $f+cg$ and $r=p-1$ in the term involving $g$. In both cases the sum is $-1$. Twice the contribution at $c$ is therefore $\tau_{c,d}W_c$, where
\[
W_c=(Z-c)^{p-2}(f+cg)+2(Z-c)^{p-1}g=(Z-c)^{p-2}h+(Z-c)^{p-1}g.
\]
At infinity the sums of $b^r$ and $b^{r+1}$ leave $r=p-1$ and $r=p-2$, respectively.
Twice the contribution there is $W_\infty=-(Z^{-p}(2Zf+Z^2g))_{\ge0}$. Hence
\[
 2(f_1,g_1)=2(g,-f)+\sum_c(1,c)\tau_{c,d}W_c+(0,W_\infty).
\]

We first truncate through degree $p-1$. This amounts to taking the remainder modulo $(Z-c)^p=Z^p-c$. Thus for $\deg w<2p$,
\[
\tau_{c,p-1}w=w-(Z^p-c)(Z^{-p}w)_{\ge0}.
\]
Since $p\ge5$, for $p-2\le e\le p+1$ the sum $\sum_c(Z-c)^e$ vanishes unless $e=p-1$,
in which case it equals $-1$. Writing $c=Z-(Z-c)$, we obtain
\[
\sum_c W_c=-g,\qquad
\sum_c cW_c=f,\qquad
\sum_c c^2W_c=2Zf+Z^2g.
\]
Only the third sum has a possibly nonzero quotient upon division by $Z^p$, namely $-W_\infty$. Thus
\[
\sum_c\tau_{c,p-1}W_c=-g,\qquad \sum_c c\,\tau_{c,p-1}W_c=f-W_\infty.
\]
This proves \eqref{equation_graded-map} for $d=p-1$.

If $d=p-2$, we must remove the term $(Z-c)^{p-1}(h'(c)+g(c))$ from each truncation. The polynomial $h'+g=f'+Zg'+2g$ has degree at most $p-3$, since the coefficient of $Z^{p-2}$ cancels. For every polynomial $w$ of degree at most $p-2$ we have
\[
\sum_c(Z-c)^{p-1}w(c)=-w(Z).
\]
Indeed, both sides have degree less than $p$ and agree at each point of $\F_p$ since $\sum_c w(c)=0$. Applying this identity to $h'+g$ and $Z(h'+g)$ shows that the shorter truncation adds $(h'+g)(1,Z)$ to $2(f_1,g_1)$.
\end{proof}

\begin{lemma}\label{lemma_local-divisors}
The block $A$ has exactly $2r_Ln$ nonunit elementary divisors, all of valuation one. In particular,
\[
\vv(\det A)=2r_Ln,\qquad pA^{-1}\ \text{is integral}.
\]
In the coordinates of \eqref{equation_local-kernel} and \eqref{equation_local-cokernel}, the map $\partial$ on each copy carries $F_j\oplus F_j$ isomorphically onto itself for every $j$.
\end{lemma}
\begin{proof}
By Lemma~\ref{lemma_local-graded}, in both cases $2(g_1-Zf_1)=-h$.
If $f_1=g_1=0$, then $h=0$, and the first coordinate of \eqref{equation_graded-map} forces $g=0$, hence $f=0$.
Thus $\partial$ is invertible on every successive quotient and therefore on each $F_j\oplus F_j$.
The assertion on elementary divisors follows from Lemma~\ref{lemma_local-kernel} and the Smith form criterion following \eqref{equation_local-connecting}.
\end{proof}

\subsection{The truncated determinant}

The following criterion for $v_{\rm G}\det\mathcal M(u)=\vv(\det A)$
will also be used in Section~\ref{section_quadratic-power}.

\begin{lemma}\label{lemma_local-determinant}
Let $B,V$ be integral matrices with the block structure of \eqref{equation_normalized-rows}, and define $\mathcal M(u)$ by that formula.
Suppose that $B$ is invertible over $\Z_p$ and satisfies \eqref{equation_changeB}.
Let $A=V_{--}$ be invertible over $\Q_p$ and set $Y_i=V_{i,-}A^{-1}$ for $i\ge n$.
Assume that $pA^{-1}$, $Y_n$ and $Y_{n+1}$ are integral and that at least one of the following conditions holds.
\begin{enumerate}
\item $A^{-1}V_{-,n}$ is integral.
\item $\bar Y_n$ vanishes on vectors supported in degree $m$.
\end{enumerate}
Then $\mathcal M(u)\diag(A^{-1},I)$ has entries in $\Z_p[u]$ and its determinant is nonzero modulo $p$. In particular,
\[
v_{\rm G}\det\mathcal M(u)=\vv(\det A).
\]
\end{lemma}
\begin{proof}
The upper left block reduces to $I-u\mathcal R$, since the coefficient of $u$ in block row $i<n$ is $-p^{n-i}B_{i,-}A^{-1}$ and $pA^{-1}$ is integral. Thus $\mathcal R$ is supported in block row $m=n-1$, with $\mathcal R_{m,-}=\overline{pB_{m,-}A^{-1}}$. In the lower left block, row $i\ge n$ is $p^{i-n}Y_i-uB_{i,-}A^{-1}$. The coefficient of $u$ vanishes modulo $p$ by \eqref{equation_changeB}. The constant term is integral and vanishes modulo $p$ for $i>n$ by the assumptions on $Y_n,Y_{n+1}$ and the integrality of $pY_i$ for $i\ge n+2$.

In the order $I_-,\{n\},H'$, where $H'=\{n+1,\ldots,\ka\}$, the product reduces to
\[
\begin{pmatrix}
I-u\mathcal R&\bar V_{-,n}&*\\
\bar Y_n&\bar V_{nn}-u\bar B_{nn}&*\\
0&0&-u\bar B_{H'H'}
\end{pmatrix}.
\]
Under \textup{(1)} we have $\mathcal R\bar V_{-,n}=0$, so subtracting the first block column times $\bar V_{-,n}$ from the second clears the $(1,2)$ block. Under \textup{(2)} we have $\bar Y_n\mathcal R=0$, so subtracting $\bar Y_n$ times the first block row from the second clears the $(2,1)$ block. In either case the determinant of the product reduces to
\[
\det(I-u\mathcal R)\,
\det(\bar V_{nn}-\bar Y_n\bar V_{-,n}-u\bar B_{nn})\,
\det(-u\bar B_{H'H'}).
\]
The first factor has constant term $1$ and the others have nonzero leading coefficients since $\bar B$ is invertible and block upper triangular. The determinant therefore has Gauss valuation zero.
\end{proof}

\begin{proof}[Proof of Lemma~\ref{lemma_local}]
We verify the hypotheses of Lemma~\ref{lemma_local-determinant}. By \eqref{equation_local-inverse}, the image of $\overline{pA^{-1}}$ is $\ker\bar A$. Since $pY_i=V_{i,-}(pA^{-1})$, integrality of $Y_n$ and $Y_{n+1}$ follows if $\bar V_{i,-}$ annihilates this kernel for $i=n,n+1$. By \eqref{equation_local} we may work on one copy. Before truncation in \eqref{equation_tay}, we have over $\F_p$
\begin{align*}
(b-c-\xi)^{-P}&\equiv (b-c)^{-1}+(b-c)^{-2}\xi^P\pmod{\xi^{2P}},\\
(bx-1)^{-P}&\equiv-1-bx^P\pmod{x^{2P}},
\end{align*}
where $\xi=X-c$. The constant terms contribute only through degree $m$. The terms of degree $P$ cancel on the kernel, since $p\ge5$ and
\[
\sum_{b\ne c}\frac{f+bg}{(b-c)^2}=0,\qquad
\sum_b b(f^\vee+bg^\vee)=0.
\]
This proves the claim since $n+1\le P+1<2P$.

For $t=1$ we have $n=P$, and \eqref{equation_local} is skew-symmetric through degree $n$. Indeed, for finite $b\ne c$ its entry is $(-1)^i\binom{i+j}{i}(b-c)^{-1-i-j}$. For $b=\infty$ and $c$ finite it is $(-1)^i\binom ji c^{j-i}$ for $i\le j$ and zero otherwise, with the opposite sign in the transposed position. Since $\bar V_{n,-}$ annihilates $\ker\bar A$, skew-symmetry gives $\im\bar V_{-,n}\subseteq(\ker\bar A)^\perp=\im\bar A$. Thus $A^{-1}V_{-,n}$ is integral by \eqref{equation_local-inverse}, as required in \textup{(1)}.

For $t\ge2$ set $r=q_0-t$. Then $0\le r\le q_0-2$ and $m=(p-1)q_0+r$, so $n=m+1$ has residue $r+1$ modulo $q_0$. Let $y$ be an integral vector supported in degree $m$. On each copy the finite components of $\bar y$ in the target coordinates of \eqref{equation_tay} are multiples of $(c-X)^m$, and the component at infinity is constant. Thus both coordinates in \eqref{equation_local-cokernel} belong to $F_r$. By \eqref{equation_local-inverse} and Lemma~\ref{lemma_local-divisors}, the kernel coordinates $f,g$ of $\overline{pA^{-1}y}$ also belong to $F_r$. Reversal preserves $F_r$, since it sends a degree of residue $s\le r$ to one of residue $r-s$.

Since $m<n<P$, the untruncated expansions in \eqref{equation_tay} show that $V_{n,-}\equiv0\pmod p$. We can thus compute $Y_ny=(V_{n,-}/p)(pA^{-1}y)$ modulo $p$ using
\eqref{equation_taydenominator} and its analogue at infinity. The constant terms do not reach degree $n$. Translation preserves the bound $r$ on residues since $(X-c)^{q_0}=X^{q_0}-c$, and the shifts are multiples of $q_0$. Hence no term reaches degree $n$, whose residue is $r+1$. This proves \textup{(2)}.

In both cases Lemmas~\ref{lemma_local-divisors} and~\ref{lemma_local-determinant} give $v_{\rm G}\det\mathcal M(u)=\vv(\det A)=2r_Ln$. The claimed formula~\eqref{equation_localarea} now follows from~\eqref{equation_local-loss}.
\end{proof}

\section{The quadratic character at \texorpdfstring{$p$}{p}}\label{appendix_quadratic}

We complete the proof of Proposition~\ref{proposition_sharp} in integral weight by treating the case $\chi=\Leg{\cdot}{p}$. We retain the notation of Section~\ref{section_classical}.
The classical weights in Section~\ref{section_limit} now have the form $k=w+(p-1)J$ with $J\in\Z+\tfrac12$, so that $(-1)^k=\psi(-1)$. By Lemma~\ref{lemma_limit}, it suffices to show that the upper bound in \eqref{equation_classupper} is sharp up to a linear error along a single sequence of radii.

\begin{proposition}\label{proposition_quadratic}
Let $J$ tend to infinity in $\mathbb R$ and to zero in $\Z_p$. There is a sequence $s\to\infty$ such that for each $s$ and all sufficiently large $J$ depending on $s$ we have
\[
\HH_{T(p)\mid S_k(L,\psi)}(s)=c_Ls^2+O_{p,L,w}(s).
\]
\end{proposition}

The proof follows the argument of Appendix~\ref{appendix_local} with a quadratic twist in the local matrix. We describe this twist in Section~\ref{section_quadratic-matrix} and treat the general case in Section~\ref{section_quadratic-power}. When $p=5$ and $w\in\{0,1,2\}$, a power sum used to control the rows at the cutoff no longer vanishes modulo $p$. We treat these cases separately in Section~\ref{section_quadratic-five}.

\subsection{The twisted matrix}\label{section_quadratic-matrix}

For each $p$-adic unit $u$ we have $u^{(p-1)J}\to\chi(u)$. Thus in the limiting Taylor matrices of Lemma~\ref{lemma_symbolshift} the action of $\sigma$ in~\eqref{equation_symbolmatrices} acquires the factor $\chi(\sigma_{22})$. This factor occurs on both sides of~\eqref{equation_symbolderivative}. For $h=\max(0,w-1)$ the block in degrees below $h$ is integral of fixed size and contributes $O(s)$. By~\eqref{equation_symboltail} and the same determinant argument,
\[
\HH_{U_p'\mid\Symb_k}(s+h)=\HH_{U_p'\mid\Symb_{k-2h}}(s)+O(s+1)
\]
for fixed $s$ and sufficiently large $J$. We may also assume $s+h<k/2-1$. By Lemma~\ref{lemma_twocopies} and $d_L=4c_L$, it suffices to obtain the main term $d_Ls^2/2$ on the right with error $O(s)$. We henceforth write $k_0=w-2h\le1$ and use $k$ for the reduced weight.

Set $t=2-k_0=1+|w-1|$ and let $P$ be a sufficiently large power of $p$. We take
\[
(D,e)=
\begin{cases}
(2P,4)&\text{if }p=5\text{ and }t\in\{1,2\},\\
(P,2)&\text{otherwise}.
\end{cases}
\]
Set $m=D-t$ and $n=m+1$. As in Appendix~\ref{appendix_local}, write $U_p'=B^{-1}\mathcal D V$ with $\mathcal D_{ii}=p^i I$ and let $A=V_{--}$ be the block of rows and columns of degree below $n$.

Throughout this appendix we use Teichm\"uller representatives modulo $p^e$ for the elements of $\F_p$. Thus $b^p\equiv b\pmod{p^e}$ for each representative $b$. As in Appendix~\ref{appendix_local}, $b-c$ denotes the difference of the chosen representatives. We take $g_\infty=1$. For each $b\in\F_p$, choose $g_b\in\Gamma_1(L)$ so that
\[
g_b\equiv\begin{pmatrix}b&-1\\1&0\end{pmatrix}\pmod{p^e}.
\]
For fixed $D$ and sufficiently large $J$ we have
\begin{equation}\label{equation_model}
B_{+-}\equiv0\pmod{p^e},\qquad
V\equiv\bigoplus_{\alpha=1}^{r_L} T^\chi\pmod{p^e}
\end{equation}
where the second congruence holds through degree $D+5$ in both indices. Here $T^\chi$ is obtained from \eqref{equation_local} by multiplying the first and third cases by $\chi(b-c)$ and $\chi(-1)$, respectively.

Indeed, for $i>m\ge j$, a term with $\ell<e$ factors of $c$ in the proof of \eqref{equation_changeB} contains $\binom{k-2-j}{\ell}$ with $\ell\ge i-j$. Its numerator contains $k-2-m=k-k_0-D$, which is divisible by $p^{e-1}$, and $\ell!$ is a unit.
For the denominator in \eqref{equation_local}, the bound
$\vv\binom{k-k_0}{\ell}\ge\vv(k-k_0)-\vv(\ell)$ for $\ell>0$ implies
\[
Q(z)^{k-k_0}\equiv\chi(Q(0))\pmod{p^e,z^{D+6}}.
\]

For $s=n$ or $n+1$, let $\mathcal M_s(u)$ be the matrix obtained from $\mathcal D V-p^suB$ by dividing each row of degree $i<n$ by $p^i$ and all remaining rows by $p^s$. As in~\eqref{equation_local-loss}, we have
\begin{equation}\label{equation_target}
v_{\rm G}\det\mathcal M_s(u)=d_L\sum_{i<n}(s-i)-\HH_{U_p'\mid\Symb_k}(s).
\end{equation}
Since the sum is $s^2/2+O(s)$, it suffices to prove that
\[
v_{\rm G}\det\mathcal M_s(u)=\vv(\det A)=O(n).
\]
We take $s=n$ when $D=P$ and $s=n+1$ when $D=2P$. The corresponding radii in the original weight are $s+h$.

\subsection{The case \texorpdfstring{$D=P$}{D=P}}\label{section_quadratic-power}

Assume $D=P$ and write $d=(p+1)/2$. In the coordinates of~\eqref{equation_tay}, multiplication by $\chi(b-c)$ changes the finite off-diagonal entries on each coefficient modulo $p$ to $(b-c)^{-d}$. The last column and row have off-diagonal entries $1$ and $(-1)^d$. For $0\le j<p$, the sum $\sum_{x\ne0}x^{j-d}$ vanishes unless $j=d$, in which case it equals $-1$. Thus interpolation in $b$ as in the proof of Lemma~\ref{lemma_local-kernel} identifies the finite sum with the negative of the $d$th Hasse derivative at $c$. Hence the kernel and cokernel coordinates are
\begin{equation}\label{equation_coordinates}
\begin{aligned}
H_b&=\sum_{j=0}^d b^j f_j,\qquad H_\infty=f_d,\\
G&\longmapsto
\left(\sum_c G_c,\ \sum_c cG_c,\ \ldots,\
\sum_c c^dG_c+G_\infty\right).
\end{aligned}
\end{equation}
Here $f_j\in\F_p[X]_{\le m}$. The last row vanishes on these vectors since $d<p-1$, and transposition multiplies the point matrix by $(-1)^d$.

We now compute the map $\partial$ in \eqref{equation_local-connecting} for the twisted matrix. The shifts in \eqref{equation_taydenominator} are multiples of $q_0=P/p\ge t$, and $\chi(b-c)(b-c)^{-P}$ agrees with its value at $P=p$ modulo $p^2$. On lifting \eqref{equation_coordinates}, the constant terms sum to multiples of $p$ before division and act coefficientwise. Thus the filtration of Lemma~\ref{lemma_local-graded} applies to all $d+1$ coordinates. By \eqref{equation_graded-truncation} and \eqref{equation_graded-infinity}, on the quotient of residue $a$ we may omit $X^a$ and use $X^{q_0}$ as variable. The degree bound $\lfloor(m-a)/q_0\rfloor$ is $p-1$ or $p-2$, and the new exponent is $p$.

\begin{lemma}\label{lemma_anti}
For the degree bound $p-1$, the $k$th coordinate of the induced map is
\begin{equation}\label{equation_anti-formula}
\frac{d}{d+1}\,\frac{(-1)^k}{\binom dk}f_{d-k}.
\end{equation}
The induced map is also invertible for the degree bound $p-2$.
\end{lemma}
\begin{proof}
By linearity we may take $f_j=f$ and all other components zero. The constant terms of the denominators, including the row and column at infinity, contribute $M_{kj}f$. Equivalently $M_{kj}$ is the pairing of the $k$th and $j$th point vectors in~\eqref{equation_coordinates} under the constant matrix, divided by $p$ and reduced modulo $p$. Simultaneous scaling of $b,c$ by Teichm\"uller units gives $M_{kj}=0$ unless $k+j=d$ since $0\le k+j\le2d<d+p-1$. The finite column sums vanish modulo $p^2$ by the power sum of exponent $-d$, so $M_{0d}=1$. Simultaneous translation of the finite points preserves the pairing defining $M$ since $\chi(x)x^{-p}\bmod p^2$ depends only on $x\bmod p$ and both vectors lie in the respective kernels modulo $p$. Translating by $1$ for $k+j=d+1$, we obtain
\[
k M_{k-1,j}+j M_{k,j-1}=0,\qquad M_{k,d-k}=(-1)^k/\binom dk .
\]

After division by $p$, the nonconstant terms of~\eqref{equation_taydenominator} contribute $\tau_{c,p-1}(R_cf)$ at each finite point $c$ and $(-1)^d(X^{j+1-p}f)_{\ge0}/(j+1)$ at infinity, where
\[
R_c=-\sum_{a=0}^j\binom ja c^{j-a}\frac{(X-c)^{p-1-d+a}}{p-1-d+a}.
\]
Indeed, in the expansion of $b^j=(c+(b-c))^j$ the term with $(b-c)^a$ survives summation only for the shift $p-1-d+a$.

Since $(X-c)^p=X^p-c$, for $0\le k\le d$ we have
\[
\sum_c c^k\tau_{c,p-1}(R_cf)
=S_kf-X^p(X^{-p}S_kf)_{\ge0}+(X^{-p}S_{k+1}f)_{\ge0},
\]
where $S_k=\sum_c c^kR_c$ for $0\le k\le d+1$.
Differentiating $R_c$ and using the binomial theorem, we obtain $R_c'=-X^j(X-c)^{p-2-d}$. Hence
\[
S_k'=-X^j\sum_c c^k(X-c)^{p-2-d}
=\begin{cases}
0,&0\le k\le d,\\
(-1)^{d+1}X^j,&k=d+1.
\end{cases}
\]
Since $\deg S_k<p$, the polynomials $S_0,\ldots,S_d$ are constant and $S_{d+1}=(-1)^{d+1}X^{j+1}/(j+1)$ up to a constant. Moreover,
\[
R_c(0)=(-1)^dc^{p-1-d+j}\sum_{a=0}^j\frac{(-1)^a\binom ja}{d+1-a}
=\frac{(-1)^{d-j}c^{p-1-d+j}}{(d+1)\binom dj},
\]
where the last equality follows by partial fractions.
Thus $S_k=-M_{kj}/(d+1)$ for $0\le k\le d$. The only possible correction from truncation occurs at $k=d$ and cancels the contribution at infinity. This proves~\eqref{equation_anti-formula}.

Suppose that the input has degree at most $p-2$ and lies in the kernel of the induced map for this bound. Let $\eta_c$ be the coefficient of $(X-c)^{p-1}$ omitted at $c$ after division by $p$. At infinity there is no term of degree $p-1$. Applying~\eqref{equation_anti-formula} to the full output gives
\[
H_b=\frac{d+1}{d}\sum_c\eta_c(b-c)^d(X-c)^{p-1},\qquad \sum_c\eta_c=0,
\]
where the last equality follows from the degree of $f_d$. At $x$ the constant terms of the denominators contribute nothing in degree $p-1$. For the summand $(b-c)^d(X-c)^{p-1}$ the omitted coefficient is
\[
(x-c)^{p-1}\sum_{a=0}^d\frac{(-1)^a\binom da}{a+1}=\frac{(x-c)^{p-1}}{d+1},
\]
by expanding $b-c=(b-x)+(x-c)$ and $X-c=(X-x)+(x-c)$ in~\eqref{equation_taydenominator}. Indeed, the term of degree $d-a$ in $b-x$ selects the shift $p-1-a$, with coefficient $-1/(p-1-a)=1/(a+1)$ after summation. Thus $\eta_x=d^{-1}\sum_{c\ne x}\eta_c=-\eta_x/d$, so every $\eta_x$ vanishes. The full map is invertible by \eqref{equation_anti-formula}, hence the input is zero.
\end{proof}

By Lemma~\ref{lemma_anti}, $\partial$ is invertible on every successive quotient. Hence its inverse preserves the filtration, $pA^{-1}$ is integral and $\vv(\det A)=r_L(d+1)n$ by \eqref{equation_coordinates} and the Smith form criterion following \eqref{equation_local-connecting}.

We now verify the hypotheses of Lemma~\ref{lemma_local-determinant} at $s=n$. The triangularity argument in Appendix~\ref{appendix_local} and \eqref{equation_model} imply \eqref{equation_changeB}. For $i=n,n+1$ the rows $\bar V_{i,-}$ annihilate $\ker\bar A$. Indeed, if $n+1<P$, the first shift $P$ exceeds both degrees. Otherwise $t\le2$ and $p\ge7$ by the choice of $D$. Thus $d+1<p-1$, so both $\sum_{b\ne c} b^j(b-c)^{-d-1}$ and $\sum_b b^{j+1}$ vanish for $0\le j\le d$. It follows from \eqref{equation_local-inverse} that $Y_n$ and $Y_{n+1}$ are integral.

For $t=1$, transposition through degree $n$ multiplies $T^\chi$ by $(-1)^d$, so $\im\bar V_{-,n}\subseteq\im\bar A$. This verifies \textup{(1)} by \eqref{equation_local-inverse}. For $t\ge2$, the argument in the proof of Lemma~\ref{lemma_local} applies to all $d+1$ coordinates in \eqref{equation_coordinates}. The inverse of $\partial$ preserves the bound $q_0-t$ on residues, whereas $n$ has residue $q_0-t+1$. Thus $\bar Y_n$ vanishes on degree $m$, verifying \textup{(2)}. In either case Lemma~\ref{lemma_local-determinant} yields
\[
v_{\rm G}\det\mathcal M_n(u)=\vv(\det A)=r_L(d+1)n.
\]
This proves Proposition~\ref{proposition_quadratic} when $D=P$.

\subsection{The exceptional cases at five}\label{section_quadratic-five}

For $p=5$ and $t\in\{1,2\}$ the cancellation in degree $P$ used in Section~\ref{section_quadratic-power} fails since $\sum_{x\in\F_5^\times}x^{-4}=-1$ in $\F_5$. We take $D=2P=250Q$, where $Q\ge625$ is a power of $5$. The choice $s=n+1$ compensates for the extra factor of $5$ in the bound on the denominators of $A^{-1}$.

\begin{lemma}\label{lemma_five-large}
The block $A$ is invertible over $\Q_5$ and $25A^{-1}$ is integral. Set $Y=V_{+-}A^{-1}$ and $W=V_{++}-YV_{-+}$. For $n\le j\le n+4$ the block row $Y_{j,-}$ is integral and
\[
Y_{j,n-2}\equiv Y_{j,n-1}\equiv0\pmod{25},\qquad W_{j,n}\equiv0\pmod5.
\]
\end{lemma}
\begin{proof}
Work over $S=\Z/625\Z$. For one copy of $T^\chi$ write $(g,y)=(A_0x+Cz,Rx+Ez)$ for the action of its first $n+5$ block rows and $n+1$ block columns, with $A_0$ of size $6n\times6n$. Let $H_0$ consist of the last twelve columns of $I_{6n}$. We claim that
\begin{equation}\label{equation_small}
25S^{6n}\subseteq\im A_0,\qquad y=Y_0g+5W_0z,\qquad
Y_0H_0\equiv0\pmod{25}
\end{equation}
for fixed matrices $Y_0,W_0$ and all $x,z$. By \eqref{equation_model} the same relations then hold for $V$ by direct sum, with $A$ in place of $A_0$ and $6n$ replaced by $d_Ln$. The inclusion implies that $25A^{-1}$ is integral by Smith normal form. For the corresponding blocks of $V$ we have $R\equiv Y_0A\pmod{625}$, whence $RA^{-1}\equiv Y_0\pmod{25}$. The assertion for $W$ follows from $E\equiv Y_0C\pmod5$.

For the two fixed truncations $D=250$, $t=1,2$ (so $n=250,249$, respectively), we leave the verification of \eqref{equation_small} to the reader. With the representatives $b^{125}\bmod625$ for $0\le b\le4$ in \eqref{equation_model}, Smith reduction over $S$ verifies the inclusion and shows that the rows of $(R,125E,0)$ lie in the row span of $(A_0,125C,25H_0)$. The coefficients expressing these rows form $Y_0$.

For $D=250Q$ write $g$ as $(g_c,g_\infty)$ in the coordinates of \eqref{equation_tay}. The extra block column adds $z_b/(b-X)$ to $H_b$ and $z_\infty X^n$ to $H_\infty$. Before truncation the outputs are
\[
H_\infty+\sum_{b\ne c}\frac{\chi(b-c)H_b}{(b-X)^D}
\quad\text{at }c,\qquad\sum_b(1-b/X)^{-D}H_b\quad\text{at infinity}.
\]
Set $Z=X^Q$ and write polynomials as $\sum_{r=0}^{Q-1}X^rf_r(Z)$. Since $b^Q=b$ and $125\mid250$, we have
\[
(b-X)^D=(b-Z)^{250},\qquad(1-b/X)^D=(1-b/Z)^{250},\qquad\frac1{b-X}=\frac{\sum_{r=0}^{Q-1}b^{Q-1-r}X^r}{b-Z}.
\]
Thus reduction modulo $(c-X)^D=(c-Z)^{250}$ at $c$ and taking the polynomial part at infinity act componentwise. Each component has degree bound $249$ in $Z$, except $r=Q-1$ for $t=2$, with bound $248$. Since $X^D=Z^{250}$ and $X^{D-1}=X^{Q-1}Z^{249}$, these are the systems for $D=250$ with $t=1$ and $t=2$, respectively.

For $t=2$ the shorter component has the $r=Q-1$ component of $g$ as its retained output. If its first omitted term at $c$ is $u_c(c-Z)^{249}$, add $u_c(c-X)^{D-1}$ to the prescribed $g_c$. This supplies exactly that term in component $Q-1$, since $(c-Z)/(c-X)$ is monic of degree $Q-1$. There is no term of degree $D-1$ at infinity. By the finite case of \eqref{equation_small}, $u_c$ depends linearly on $g$ and $5z$.
Thus for $z=0$ and $25\mid g$ we can solve first the shorter system, when present, and then all full systems, since the completed data are still divisible by $25$. This proves the inclusion.

Since $625\mid\binom Qi$ for $1\le i\le4$, we have $(c-X)^5\mid c-Z$. Hence only the completion above and terms $X^r(c-Z)^{250}$ contribute to the five omitted rows at $c$. At infinity they come from $Z^{-1}$ in components $Q-1,\ldots,Q-5$. By \eqref{equation_small} for the component systems, $y$ therefore depends linearly on $g$ and $5z$. Finally, if $z=0$ and $g$ is supported in the last two degrees, then $(c-Z)^{249}\mid(c-X)^{D-5}\mid g_c$ and $g_\infty\in\langle1,X\rangle$. The shorter component, if present, has zero retained data, so $u_c=0$. In each full component only the last degree remains. Thus $y\equiv0\pmod{25}$ by the finite checks.
\end{proof}

\begin{proof}[Completion of the proof of Proposition~\ref{proposition_quadratic}]
For $s=n+1$ set $H=\diag(I_{d_L},5I)$ on $I_+$, $E_-=5^s\mathcal D_-^{-1}$ and $E_+=5^{-s}H^{-1}\mathcal D_+$. In the first five block rows, Lemma~\ref{lemma_five-large} implies $5^4\mid YE_-$ and $5\mid WH$, since the last two blocks of $E_-$ are $5^3I$ and $5^2I$. In the remaining rows $5^3\mid E_+$. Thus $5^3\mid E_+YE_-$ and $E_+WH$ is integral, since $5E_+$, $YE_-$ and $25W$ are integral. By \eqref{equation_changeB} and \eqref{equation_model}, $H^{-1}B_{++}H$ is invertible over $\Z_5$ and $5^3\mid H^{-1}B_{+-}$. Hence
\[
\begin{pmatrix}I&0\\-E_+Y&H^{-1}\end{pmatrix}
\mathcal M_s(u)\diag(A^{-1},H)\equiv
\begin{pmatrix}
I-uE_-B_{--}A^{-1}&V_{-+}H\\
0&E_+WH-uH^{-1}B_{++}H
\end{pmatrix}\pmod5.
\]
The first diagonal block has determinant with constant term $1$ and the second has determinant with unit leading coefficient. Thus $v_{\rm G}\det\mathcal M_s(u)=\vv(\det A)\le2d_Ln$, as required by \eqref{equation_target}.
\end{proof}

\section*{Funding}
This work was supported by National Natural Science Foundation of China 12601018.

\section*{AI Declaration}
The author led the research and wrote this paper with the assistance of ChatGPT Astra 6.3 and Astra 6.2 (OpenAI). The author used this tool to discuss mathematical questions, explore proof strategies, check examples and improve the exposition. All mathematical content was independently verified by the author, who takes full responsibility for it.

\textsc{.\\ Department of Mathematics, Shaoxing University, Shaoxing 312000, China.}\\
E-mail: \texttt{weiwang\_math@163.com}

\ifearlynotation\else\printnotation\fi

\end{document}